\documentclass[pdflatex,sn-mathphys-num]{sn-jnl}
\usepackage[T1]{fontenc}
\usepackage[utf8]{inputenc}
\usepackage{lmodern}
\usepackage{amsmath,amssymb,amsthm}
\usepackage{mathtools}
\usepackage{array}
\usepackage{longtable}
\usepackage{enumitem}
\setlist[enumerate,1]{label=\textup{(\roman*)}}
\theoremstyle{thmstyleone}
\newtheorem{theorem}{Theorem}[section]
\newtheorem{proposition}[theorem]{Proposition}
\newtheorem{lemma}[theorem]{Lemma}
\newtheorem{corollary}[theorem]{Corollary}

\theoremstyle{thmstylethree}
\newtheorem{definition}[theorem]{Definition}

\newcommand{\ZZ}{\mathbb{Z}}
\newcommand{\NN}{\mathbb{N}}
\newcommand{\QQ}{\mathbb{Q}}
\newcommand{\A}{\mathrm{A}}

\newcommand{\D}{\mathrm{D}}
\newcommand{\PP}{\mathbb{P}}
\newcommand{\LL}{\mathbb{L}}
\newcommand{\V}{\mathbb{V}}
\newcommand{\Spec}{\operatorname{Spec}}
\newcommand{\Hom}{\operatorname{Hom}}

\newcommand{\mon}[1]{[#1\rangle}
\newcommand{\units}[1]{#1^{\times}}
\newcommand{\gp}{\mathrm{gp}}
\newcommand{\cC}{\mathcal{C}}

\newcommand{\cE}{\mathcal{E}}
\newcommand{\cI}{\mathcal{I}}
\newcommand{\CC}{\mathbb{C}}
\newcommand{\W}{\mathbb{W}}
\newcommand{\g}{\mathfrak{g}}
\newcommand{\m}{\mathfrak{m}}
\newcommand{\fM}{\mathfrak{M}}
\newcommand{\cR}{\mathcal{R}}
\newcommand{\Hilb}{\operatorname{Hilb}}
\newcommand{\Cl}{\operatorname{Cl}}
\newcommand{\Gr}{\operatorname{Gr}}

\begin{document}

\title[Algebraic magnetism: the poset of pure magnets]{Algebraic magnetism: on the poset of pure magnets of some diagonalizable actions}

\author*[1]{\fnm{Arnaud} \sur{Mayeux}}\email{mayeux@wisc.edu}

\affil*[1]{\orgname{University of Wisconsin--Madison}, \orgaddress{\city{Madison}, \state{WI}, \country{USA}}}

\abstract{Algebraic magnetism attaches to an action of a diagonalizable group scheme $\D(M)_S$ on an algebraic space $X$, and to every submonoid $N$ of $M$, called a magnet, an attractor $X^N$. The pure magnets, those smallest among the magnets with a given attractor, form a poset under inclusion. We compute this poset in many cases: flag varieties, Schubert varieties, reductive groups and monoids, symmetric spaces, wonderful varieties, twisted actions over finite fields, Hilbert schemes of points of the plane, cotangent bundles of Grassmannians, toric varieties, Pl\"ucker cones, deformation spaces and the Cremona group; for the rook monoid it contains the Bruhat--Chevalley order. Along the way, we study related questions, such as the closure order on the components of an attractor. This leads us to develop general tools for computing the poset: tangent weights at fixed points, closed orbits with their slice weights, and a functorial characterization of attractors.}



\maketitle

\setcounter{tocdepth}{1}
\tableofcontents

\section{Introduction}

\subsection{The poset of pure magnets}

Let $S$ be a scheme, $M$ a finitely generated abelian group and $T=\D(M)_S$ the diagonalizable group scheme with character group $M$, acting on a separated algebraic space $X$ over $S$. Algebraic magnetism \cite{AM}, \cite{Su}, \cite{LT15}, \cite{Ob} attaches to every submonoid $N\subseteq M$, called a \emph{magnet}, the \emph{attractor} $X^N$: the functor of $T$-equivariant morphisms from the diagonalizable monoid scheme $\A(N)_S=\Spec_S\mathcal O_S[N]$ to $X$. Several magnets can have the same attractor. A magnet $N$ is \emph{pure} if it is contained in every magnet with the same attractor. If $X$ is locally of finite presentation over $S$, or if $X$ is affine over $S$, every attractor $X^N$ is the attractor of a unique pure magnet $E(N)$ \cite[Fact~3.34, p.~150; Thm.~15.3, p.~185]{AM}, \cite[Lemma~13.2, p.~39; Thm.~13.4, p.~40]{Su}. The pure magnets, ordered by inclusion, form the \emph{poset of pure magnets} of the action; in this case, $N\mapsto X^N$ is a bijection from this poset onto the set of attractors of $X$.

This paper computes the poset of pure magnets for the actions listed in Table~\ref{tab:posets}, in Sections~\ref{ia-sec:flag}--\ref{ia-sec:cremona}, and proves in Section~\ref{sec:general} the general results on algebraic magnetism which these computations require. For $X$ of finite type over a field, sums of pure magnets are pure \cite[Prop.~14.3, p.~43]{Su}; a pure magnet is \emph{join-irreducible} if it is nonzero and is not the sum of the pure magnets strictly contained in it, and a family of magnets is \emph{join-dense} if the pure magnets are exactly the sums of its members \cite[\S14, pp.~42--44]{Su}. The action is \emph{mono-join-dense} by a subset $\Omega\subseteq M$ if $X^N=X^L$ is equivalent to $N\cap\Omega=L\cap\Omega$ (Subsection~\ref{ia-sec:mjd}). Then a magnet is pure if and only if it is generated by the elements of $\Omega$ which it contains, and $N\mapsto N\cap\Omega$ is an isomorphism from the poset of pure magnets onto the poset of the \emph{stable} subsets of $\Omega$, the $E\subseteq\Omega$ with $\mon E\cap\Omega=E$. Flag varieties and Schubert varieties, the Lie algebra of a split reductive group, reductive monoids, wonderful varieties, Hilbert schemes of points of the plane, cotangent bundles of Grassmannians, toric varieties, Pl\"ucker cones and deformation spaces are mono-join-dense by explicit sets. For reductive groups, symmetric spaces and twisted actions over finite fields, with roots $\Phi\subseteq M$, every pure magnet is generated by root rays $\NN\alpha$ or root lines $\ZZ\alpha$, $\alpha\in\Phi$, together with subgroups of a specific form: Weyl magnets $(1-w)M$, the graphs $\Gamma_w\subseteq M\times M$ for $G$ under $T\times T$ (with the root rays $\NN(\alpha,0)$), twisted Weyl magnets $(w-\theta^*)M$ and the subgroups $(q-w)M$.

\subsection{The examples}\label{ss:intro-examples}

{\small\setlength{\tabcolsep}{4pt}
\begin{longtable}{>{\raggedright\arraybackslash}p{0.05\textwidth}>{\raggedright\arraybackslash}p{0.22\textwidth}>{\raggedright\arraybackslash}p{0.44\textwidth}>{\raggedright\arraybackslash}p{0.18\textwidth}}
\caption{The poset of pure magnets of the examples.}\label{tab:posets}\\
\hline
\S & space & poset of pure magnets & reference \\
\hline
\endfirsthead
\hline
\S & space & poset of pure magnets & reference \\
\hline
\endhead
\ref{ia-ss:conj} & $G$ under conjugation (recalled) & the $\mon{P\cap\Phi}+\sum_{v\in W_P}(1-v)M$, $P$ a magnet, with $W_P=\{v\in W:(1-v)M\subseteq P\}$; the nonzero pure magnets generated by one element are the $\NN\alpha$, $\alpha\in\Phi$ & \cite[Thm.~15.13, p.~49; Cor.~15.15, p.~50]{Su} \\
\ref{ia-ss:TT} & $G$ under $T\times T$ & the nonzero pure magnets are the $\delta_w^{-1}(P)$, $w\in W$, $P$ pure for conjugation; join-irreducibles $\Gamma_w$, $\Gamma_w+\NN(\alpha,0)$ & Thm.~\ref{ia-thm:TT} \\
\ref{ia-ss:lie} & $\g$ under the adjoint action & $N\mapsto N\cap\Phi$ is a bijection onto the stable subsets of $\Phi$; join-irreducibles $\NN\alpha$ & Prop.~\ref{ia-prop:lie} \\
\ref{ia-sec:flag} & $G/B$, $G/P$, Schubert varieties & $N\mapsto N\cap\Phi$ is a bijection onto the stable subsets of $\Phi$ (of $\Phi_P$ for $G/P$); join-irreducibles $\NN\alpha$, $\alpha\in\Phi$; for a closed stable $Z$, the magnets generated by the elements of $\Omega_Z$ they contain & Thms.~\ref{ia-thm:GB}, \ref{ia-thm:GP}, \ref{ia-thm:Z} \\
\ref{ia-ss:monoid} & reductive monoids $\fM$ under $T\times T$ & the magnets generated by the elements of $\Omega_{\fM}$ they contain, $\Omega_{\fM}$ the weights on $\m_0/\m_0^2$ & Thm.~\ref{ia-thm:monoid} \\
\ref{ia-ss:rook} & the rook monoid & pure magnets of $\mathbb E$ $\leftrightarrow$ sets of coordinates; $\sigma\mapsto N_\sigma$ embeds the Bruhat--Chevalley order of $R_n$ & Prop.~\ref{ia-prop:rook} \\
\ref{ia-ss:sym} & symmetric spaces $G/K$ & sums of root rays $\NN\alpha$ and of twisted Weyl magnets & Thm.~\ref{ia-thm:sym} \\
\ref{ia-ss:lang} & twisted actions of reductive groups over finite fields & the subgroups $Z=\ZZ(Z\cap\Phi)+\sum_{w\in W^F_Z}(q-w)M$ with $W^F_Z\neq\emptyset$, and $0$ & Thm.~\ref{ia-thm:lang} \\
\ref{ia-ss:wonderful} & wonderful varieties & the magnets generated by the elements of $\Omega_X$ they contain; for minimal rank, Weyl translates of positive roots which are not roots of the Levi subgroup $L$ and of spherical roots & Thm.~\ref{ia-thm:wonderful}, Prop.~\ref{ia-prop:minrank} \\
\ref{ia-ss:hilb} & $\Hilb^n(\mathbb{A}^2)$ & the magnets generated by the elements of $\Omega_n$ they contain, $|\Omega_n|=n(n+1)$ & Thm.~\ref{ia-thm:hilb} \\
\ref{ia-ss:quiver} & $T^*\Gr(r,n)$ & $E(N)=\mon{N\cap\Omega}$, $\Omega=\{e_i-e_j,\ e_i-e_j+\hbar\}$ & Thm.~\ref{ia-thm:TGr} \\
\ref{ia-ss:toric} & toric varieties and their Cox presentation & the magnets generated by the elements of $\Omega=\bigcup_\sigma H_\sigma$ they contain; for the Cox presentation, the join-dense family $Z_\sigma$, $Z_\sigma+\NN[D_\rho]$ & Thms.~\ref{ia-thm:toric}, \ref{ia-thm:cox} \\
\ref{ia-ss:plucker} & Pl\"ucker cones & the $\mon{e_J:J\in\mathcal B}$, $2^{\binom nd}$ pairwise distinct & Prop.~\ref{ia-prop:plucker} \\
\ref{ia-ss:deformation} & deformation spaces & under a codimension condition, the $\mon E$, $E\subseteq\Omega=\{e_i,-f_l\}$ with $-f_l,e_l\in E\Rightarrow-f_{l+1}\in E$ & Thm.~\ref{ia-thm:deformation-pure} \\
\ref{ia-sec:cremona} & the Cremona group $\mathrm{Cr}_n$, $n\geq2$ & every magnet is pure: the poset of all magnets & Cor.~\ref{ia-cor:cremona-pure} \\
\hline
\end{longtable}}

\subsubsection{Reductive groups and their Lie algebras}
Let $G$ be a split reductive group over a field $k$, with split maximal torus $T=\D(M)_k$, roots $\Phi\subseteq M$ and Weyl group $W$. For the conjugation action of $T$, the pure magnets are the $\mon{P\cap\Phi}+\sum_{v\in W_P}(1-v)M$, $P$ a magnet, $W_P$ the set of the $v\in W$ whose \emph{Weyl magnet} $(1-v)M$ is contained in $P$ \cite[\S15]{Su}. For $T\times T$ acting on $G$ by left and right translations, the nonzero pure magnets are the preimages of the pure magnets of the conjugation action under the maps $\delta_w(\chi_1,\chi_2)=\chi_1+w\chi_2$, $w\in W$, and the join-irreducible ones are the graphs $\Gamma_w=\ker\delta_w$ and the $\Gamma_w+\NN(\alpha,0)$, $|W|(1+|\Phi|)$ in number (Theorem~\ref{ia-thm:TT}). The Lie algebra $\g$ under the adjoint action is mono-join-dense by $\Phi$, and its poset of pure magnets is the poset of the stable subsets of $\Phi$ (Proposition~\ref{ia-prop:lie}).

\subsubsection{Flag varieties}
Over an arbitrary nonempty base,
\[
(G/B)^N=\bigcup_{w\in W}U_{N\cap w(\Phi^-)}\,n_wB,
\]
and $G/B$ has the same poset of pure magnets as $\g$ (Theorem~\ref{ia-thm:GB}); so has $G/P$, with $\Phi$ replaced by the union $\Phi_P$ of the irreducible components of $\Phi$ not contained in the root system of the Levi subgroup of $P$ (Theorem~\ref{ia-thm:GP}). A closed stable subscheme, for instance a Schubert variety, is mono-join-dense by its tangent weights at the fixed points (Theorem~\ref{ia-thm:Z}). Here $U_{N\cap w(\Phi^-)}$ is the product of the root subgroups $U_\alpha$, $\alpha\in N\cap w(\Phi^-)$, and $n_w\in\operatorname{Norm}_G(T)$ represents $w$. Over a field, the attractor of $N$ is the disjoint union of the orbits through the fixed points of the subgroup $H_E$ of $G$ generated by $T$ and the root subgroups $U_\alpha$, $\alpha\in E=N\cap\Phi$ (Theorem~\ref{ia-thm:orbits}): a Bruhat decomposition for every stable set of roots. The closure order on these orbits is described by charts (Theorem~\ref{ia-thm:closureorder}); for $E=\Phi^+\cup\Phi_I$ it is the Bruhat--Chevalley order on $W_I\backslash W$, and on $W_I\backslash W/W_J$ for $G/P_J$, which contains the posets of \cite{CL} (Corollary~\ref{ia-cor:CL}). The connected components of this closure order are indexed by $W_\Psi\backslash W$, $\Psi=\ZZ E\cap\Phi$, if $\operatorname{char}k\neq2$, and not in general if $\operatorname{char}k=2$ (Theorem~\ref{ia-thm:connected}). The fixed locus of a subgroup scheme $\mu_q$ of $T$ is a disjoint union of flag varieties of a reductive subgroup in every characteristic (Theorem~\ref{ia-thm:mup}).

\subsubsection{Reductive monoids and the rook monoid}
A reductive monoid is mono-join-dense by the weights of its cotangent space at $0$. The $T\times T$-orbits in the closure of $N_G(T)$ form the Renner monoid; their orbit monoids, the smallest magnets whose attractors contain them, are the pure magnets $\Gamma_w(F)$, graphs of $w$ restricted to the faces $F$ of the weight cone of the torus closure, and the Renner monoid is the monoid of these pure magnets under composition of partial graphs (Theorem~\ref{ia-thm:monoid}). For the monoid $\mathrm M_n$ of $n\times n$ matrices, the Bruhat--Chevalley order on the rook monoid \cite{CR} is the inclusion order of a set of pure magnets of $\bigoplus_r\operatorname{End}(\textstyle\bigwedge^rk^n)$ (Proposition~\ref{ia-prop:rook}).

\subsubsection{Symmetric spaces, twisted actions over finite fields and wonderful varieties}
Let $\theta$ be an involution of $G$ stabilizing $T$, $K=G^\theta$, $\theta^*$ the induced automorphism of $M$, and $\tau\colon G\to G$, $g\mapsto g\theta(g)^{-1}$. Every pure magnet of the symmetric space $G/K$, $\operatorname{char}k\neq2$, is a sum of root rays and of twisted Weyl magnets $(w-\theta^*)M$; the orbits through $\tau(G)\cap N_G(T)$, the set used by Richardson and Springer \cite{RS}, are closed, and their orbit lattices $Z$, stabilizers $\D(M/Z)$, are twisted Weyl magnets, which are pure (Theorem~\ref{ia-thm:sym}). For the action of $T$ by right translation on $G(\mathbb F_q)\backslash G$, the nonzero pure magnets are the subgroups $Z=\ZZ(Z\cap\Phi)+\sum_w(q-w)M$, the sum over the $w$ with $(q-w)M\subseteq Z$, of which there is at least one: they are generated by roots and by the pure magnets $(q-w)M$, dual to the groups of rational points of the maximal tori (Theorem~\ref{ia-thm:lang}). A wonderful variety is mono-join-dense by the roots which are not roots of the stabilizers of the fixed points and the characters of the normal lines of the boundary divisors (Theorem~\ref{ia-thm:wonderful}); for the wonderful compactification of a symmetric space of minimal rank, these are the Weyl translates of the positive roots which are not roots of the Levi subgroup $L=P\cap\theta(P)$, $P$ a minimal $\theta$-split parabolic subgroup, and of the spherical roots (Proposition~\ref{ia-prop:minrank}).

\subsubsection{Hilbert schemes, cotangent bundles, toric varieties and Pl\"ucker cones}
$\Hilb^n(\mathbb{A}^2)$ is mono-join-dense by the $n(n+1)$ weights $(i,-j)$, $(-j,i)$, $i\geq1$, $j\geq0$, $i+j\leq n$, the arm and leg weights of the monomial ideals, in every characteristic (Theorem~\ref{ia-thm:hilb}); $T^*\Gr(r,n)$, under the torus of $\mathrm{GL}_n$ and the scaling of the fibres with character $\hbar$, is mono-join-dense by the $e_i-e_j$ and $e_i-e_j+\hbar$ (Theorem~\ref{ia-thm:TGr}). A toric variety whose maximal cones are full-dimensional is mono-join-dense by the irreducible elements of the dual cones (Theorem~\ref{ia-thm:toric}); for its Cox presentation every pure magnet is a sum of groups $Z_\sigma$ and of magnets $Z_\sigma+\NN[D_\rho]$, $\sigma$ a maximal cone, $\rho$ a ray of $\sigma$, $Z_\sigma$ the subgroup of the class group generated by the classes of the divisors $D_{\rho'}$, $\rho'$ not a ray of $\sigma$; for a simplicial fan, every pure magnet is a subgroup (Theorem~\ref{ia-thm:cox}). The Pl\"ucker cone of $\Gr(d,n)$ has $2^{\binom nd}$ pure magnets, one for each set of $d$-subsets (Proposition~\ref{ia-prop:plucker}), and the attractors of these cones satisfy Murphy's law: every singularity type of finite type over $\ZZ$ appears on an attractor of the Pl\"ucker cone of some $\Gr(3,m)$ (Theorem~\ref{ia-thm:murphy}).

\subsubsection{Deformation spaces and the Cremona group}
The strata of the multi-centered deformation spaces of \cite{DM} are attractors; when the codimensions are positive along the smallest centre, the action is mono-join-dense by the $2n$ weights $e_i$, $-f_l$, and the pure magnets are generated by the subsets of these weights satisfying an explicit condition; the exceptional stratum is the vector bundle of \cite[Thm.~5.12(ii)]{DM} over the smallest centre (Theorem~\ref{ia-thm:deformation-pure}). For the action of the torus on the Cremona group $\mathrm{Cr}_n$ by conjugation, the attractors are described by residues of the components (Theorem~\ref{ia-thm:cremona}), and, for $n\geq2$, every magnet is pure: the poset of pure magnets is the poset of all magnets (Corollary~\ref{ia-cor:cremona-pure}). For a magnet $N$ with $N\cup(-N)=M$, the attractor is the stabilizer of a monomial valuation; the decomposition group of a line in $\PP^2$ is such an attractor, and its inertia group is generated by its elements of degree $1$ and $2$, which answers the second part of \cite[Question~4.1.2, p.~68]{BPV} (Theorem~\ref{ia-ex:cremona-line}, Corollary~\ref{ia-cor:cremona-ine}).

\subsection{General results}

Section~\ref{sec:general} proves the general results used in these computations; Subsections~\ref{sec:products}--\ref{sec:extension} work over a separated scheme $S$, for a separated algebraic space $X$ locally of finite presentation over $S$, and the later subsections over a field. The attractor of an intersection of magnets is an open subspace of the fibre product of their attractors over $X$ (Theorem~\ref{pr-thm:open}), and the equality of two attractors is decided on an atlas, through the diamond magnets (Theorem~\ref{eq-thm:criterion}). A magnet is pure if and only if its group of units is pure and its weights generate it modulo its units (Theorem~\ref{eq-thm:pure}); along the fixed locus $X^F$ of the units $F$ of $N$, the restricted cotangent sheaf splits into fixed, stable, unstable and neutral parts, which give, for $X$ smooth, the normal bundles of $X^F$ in the attractors of $N$ and $-N$ (Theorem~\ref{st-thm:stable}). The magnets $L$ such that the action extends to $\A(L)_S$ are described in Subsection~\ref{sec:extension}. Over a field, the action is mono-join-dense by the tangent weights at the fixed points if $X$ is covered by charts centred at fixed points, or if $X$ is smooth and every nonempty closed stable subset meets the fixed locus; for $X$ smooth over an algebraically closed field, the equality of attractors is decided by the closed orbits and their slice weights (Theorems~\ref{ia-thm:A}, \ref{ia-thm:B}, \ref{ia-thm:C}). Finally, the attractors are characterized among the natural closed subfunctors on affine schemes with an action of $T$ (Theorem~\ref{ch-thm:char}).

\subsection{Relation to the other papers of the series}

Proposition~\ref{eq-prop:diamond}, on which Theorem~\ref{eq-thm:criterion} rests, extends the push-out of \cite[Prop.~2.19, p.~137]{AM}, \cite[Prop.~3.9, p.~9]{Su} to attractors on algebraic spaces. Over a field, Theorem~\ref{ia-thm:B} contains \cite[Thm.~14.7, p.~44]{Su}, on projective spaces with arbitrary weights, and is proved by the same method. Proposition~\ref{ia-prop:orbit} extends \cite[Prop.~3.1, p.~535]{SA} for finitely generated monoids over a field, and Theorem~\ref{ia-thm:toric} extends this case to toric varieties. The pure magnets of reductive groups under conjugation \cite[\S15, p.~45]{Su} are used in Section~\ref{ia-sec:groups}.

\subsection{Organization}

Section~\ref{sec:conventions} recalls the facts used throughout. Section~\ref{sec:general} proves the general results on algebraic magnetism needed to compute the poset of pure magnets: Subsections~\ref{sec:products}--\ref{sec:stable} treat intersections of magnets, the equality of attractors, purity and the tangent spaces of the attractors along the fixed locus of the units, Subsection~\ref{sec:extension} describes the magnets $L$ such that the action extends to $\A(L)_S$, Subsections~\ref{ia-sec:mjd}--\ref{ia-sec:smooth} give the sets by which the actions are mono-join-dense, Subsection~\ref{sec:char} characterizes the attractors, and Subsection~\ref{sec:transversal} treats transversal magnets; Section~\ref{sec:transexamples} states which of the examples are transversal. Sections~\ref{ia-sec:flag}--\ref{ia-sec:cremona} compute the poset of pure magnets example by example: flag varieties, a reductive group and its Lie algebra, reductive monoids and the rook monoid, symmetric spaces, twisted actions of reductive groups over finite fields, wonderful varieties, Hilbert schemes of points of the plane, cotangent bundles of Grassmannians and quiver varieties, toric varieties, Pl\"ucker cones, deformation spaces and the Cremona group.

\section{Preliminaries}\label{sec:conventions}

We cite \cite{AM} by the numbering and pages of the published version, and \cite{Su} by those of arXiv v4, the latest version. \cite{SA} and the other published references are cited in their published versions, \cite{XP} in its version published online, and \cite{DM} by the numbering of arXiv v3, the latest version.

Throughout, $S$ is a scheme, $M$ is a finitely generated abelian group, and $T=\D(M)_S$ is the diagonalizable group scheme with character group $M$. Unless stated otherwise, $S$ is separated and $X$ is a separated algebraic space locally of finite presentation over $S$, with an action of $T$.

\subsection{Magnets and attractors}
A \emph{magnet} is a submonoid $N\subseteq M$; $\units N$ is its group of invertible elements and $N^\gp$ the subgroup it generates. A \emph{face} of $N$ is a submonoid $F\subseteq N$ such that $a+b\in F$ with $a,b\in N$ implies $a,b\in F$; $\units N$ is a face of $N$ \cite[Prop.~2.17, p.~137]{AM}, \cite[Prop.~3.8, p.~9]{Su}. The monoid generated by a subset $E$ of $M$ is denoted by $\mon E$.

For a magnet $N$, $\A(N)_S=\Spec_S\mathcal O_S[N]$ is a monoid scheme, with a homomorphism $\A(M)_S=T\to\A(N)_S$, and the \emph{attractor} $X^N$ is the functor of $T$-equivariant morphisms $\A(N)_{S'}\to X_{S'}$, for $S$-schemes $S'$ \cite[Def.~3.1, p.~140]{AM}, \cite[Def.~4.4, p.~10]{Su}. We use the following facts.
\begin{enumerate}[label=\textup{(A\arabic*)}]
\item\label{a-mono} For magnets $N\subseteq L$, composition with $\A(L)\to\A(N)$ is a monomorphism $X^N\to X^L$, and $X^N\to X$ is a monomorphism \cite[Prop.~3.29, Cor.~3.30, p.~147]{AM}, \cite[Prop.~4.12, p.~12]{Su}; we regard the $X^N$ as subfunctors of $X$. We write $X^N=X^L$ if this monomorphism is an isomorphism. For arbitrary magnets $N,L$, if $X^N=X^L$ as subfunctors of $X$, then $X^{N\cap L}=X^N=X^L$, by \cite[Fact~3.34, p.~150]{AM}, \cite[Lemma~13.2, case (b), p.~39]{Su}; so the equality of two attractors reduces to the case of magnets $N\subseteq L$.
\item\label{a-face} For a face $F$ of $N$ and a ring $R$, let $\pi_{N,F}\colon R[N]\to R[F]$ be the homomorphism which is the identity on $R[F]$ and sends the $\chi^m$, $m\in N\setminus F$, to $0$. Restriction along the closed immersion $\A(F)\to\A(N)$ defined by $\pi_{N,F}$ is the morphism $p_{N,F}\colon X^N\to X^F$ \cite[Fact~3.15, p.~144]{AM}, \cite[Prop.~4.8(ii), p.~11]{Su}. The monomorphism $s\colon X^F\to X^N$ of \ref{a-mono} satisfies $p_{N,F}\circ s=\mathrm{id}$. For $F=\units N$ we write $\lambda_N=p_{N,\units N}$; it is the \emph{limit map}, and $\lambda_N(x)$ is the \emph{limit} of $x$.
\item\label{a-act} The monoid scheme $\A(N)_S$ acts on $X^N$, by $(a\cdot f)(b)=f(ab)$, and the action of $T$ on $X^N$ is induced by this action through $T\to\A(N)_S$ \cite[Rem.~3.11--3.13, p.~143]{AM}, \cite[Prop.~4.11(i), p.~12]{Su}.
\item\label{a-affine} If $X=\Spec_S\mathcal A$ is affine over $S$, with the grading $\mathcal A=\bigoplus_{m\in M}\mathcal A_m$ given by the action, then $X^N$ is the closed subscheme of $X$ defined by the ideal $J_N$ generated by the $\mathcal A_m$, $m\notin N$ \cite[Thm.~3.20, p.~144]{AM}, \cite[Thm.~5.3, p.~13]{Su}.
\item\label{a-etale} Let $U$ be an $S$-affine scheme with an action of $T$, $U\to X$ an equivariant \'etale morphism, and $Q$ a face of $N$. Then $U^N=X^N\times_{X^Q}U^Q$ \cite[Prop.~5.1, p.~155]{AM}, \cite[Prop.~6.1, p.~15]{Su}.
\item\label{a-atlas} For a subgroup $Z\subseteq M$, a \emph{$Z$-fixed-point-reflecting atlas} is an equivariant \'etale surjective morphism $U=\bigsqcup_jU_j\to X$, with the $U_j$ stable under $T$ and $S$-affine, such that $U^Z=U\times_XX^Z$. It is \emph{strongly fixed-point-reflecting} if this holds for every subgroup $Z$ \cite[Def.~6.1, p.~156]{AM}, \cite[Def.~6.2, p.~16]{Su}. If $S$ is separated and $X$ is locally of finite presentation over $S$, there is a strongly fixed-point-reflecting atlas \cite[Thm.~6.7, p.~20]{Su}. A cover of $X$ by stable open subspaces which are schemes affine over $S$ is a strongly fixed-point-reflecting atlas \cite[Fact~7.3, p.~159]{AM}, \cite[Prop.~6.5 and its proof, p.~17]{Su}. If $X$ has a $Z$-fixed-point-reflecting atlas, $X^Z$ is a closed subspace of $X$ \cite[Prop.~8.1, p.~159]{AM}, \cite[Prop.~6.10, p.~22]{Su}; if it has a $\units N$-fixed-point-reflecting atlas, $X^N$ is representable by an algebraic space and $\lambda_N$ is affine \cite[Thm.~8.3, p.~159]{AM}, \cite[Thm.~6.11, p.~22]{Su}.
\item\label{a-zariski} For a strongly fixed-point-reflecting atlas $U=\bigsqcup_jU_j\to X$, the morphism $U^N\to X^N$ is \'etale and surjective, being the base change of $U^{\units N}=U\times_XX^{\units N}\to X^{\units N}$ along $\lambda_N$ \ref{a-etale}; it is an open immersion on every piece $U_j$ which is open in $X$; and $U_j^N$ is the closed subscheme of $U_j$ defined by the homogeneous functions of degree not in $N$ \ref{a-affine}. So $X^N$, as a subfunctor of $X$, is the image of $U^N\to X$, and $U^N=U^L$ implies $X^N=X^L$.
\item\label{a-linear} If $\mathcal E=\bigoplus_m\mathcal E_m$ is an $M$-graded quasi-coherent $\mathcal O_S$-module and $V=\Spec_S(\operatorname{Sym}\mathcal E)$, with the induced linear action, then $V^N=\Spec_S(\operatorname{Sym}\bigoplus_{n\in N}\mathcal E_n)$ \cite[Prop.~3.28, p.~146]{AM}, \cite[Prop.~5.6, p.~14]{Su}.
\item\label{a-subgroup} For a subgroup $Z\subseteq M$, $X^Z$ is the fixed-point functor of $\D(M/Z)_S$ \cite[Prop.~3.35, p.~151]{AM}, \cite[Prop.~4.14, p.~12]{Su}.
\item\label{a-tangent} For the tangent functor $T_X$, $T_{X^N}=(T_X)^N$ \cite[Prop.~16.2, p.~188]{AM}, \cite[Prop.~12.3, p.~37]{Su}.
\end{enumerate}
Covering $S$ by affine open subschemes, we fix a strongly fixed-point-reflecting atlas $U=\bigsqcup_jU_j\to X$, with each $U_j=\Spec\mathcal A_j$ affine over an affine open subscheme of $S$ (the pieces $U_j\times_SS_i$ of a strongly fixed-point-reflecting atlas, $S_i$ affine open subschemes covering $S$, are $T$-stable open subschemes of $U_j$, affine over $S$ as $S$ is separated, and again form such an atlas, by \ref{a-atlas} applied to the cover of each $U_j$ by these pieces), and call it \emph{the atlas}.

\subsection{Pure magnets}
A magnet $N$ is \emph{pure} if every magnet $L$ with $X^L=X^N$ contains $N$ \cite[Def.~15.2, p.~184]{AM}, \cite[Def.~13.1, p.~39]{Su}; $E(N)$ denotes the pure magnet with $X^{E(N)}=X^N$, which exists under the hypotheses of \cite[Fact~3.34, p.~150; Thm.~15.3, p.~185]{AM}, \cite[Lemma~13.2, case (b), p.~39; Thm.~13.4, p.~40]{Su}. If $S$ is the spectrum of a field and $X$ is of finite type, the action is a \emph{join action}, that is, sums of pure magnets are pure \cite[\S14, p.~42; Prop.~14.3, p.~43]{Su} ($X$ is quasi-compact, so it has an $S$-affine strongly fixed-point-reflecting atlas \cite[Thm.~6.7, p.~20]{Su}). A family $\mathcal F$ of magnets is \emph{join-dense} if the pure magnets are exactly the sums of members of $\mathcal F$; when the action is a join action with finitely many pure magnets, as for $X$ of finite type over a field, the smallest such family is the set of join-irreducible pure magnets, the nonzero pure magnets that are not the sum of the pure magnets strictly contained in them \cite[Thm.~14.5, Cor.~14.6, p.~44]{Su}.

\subsection{Over a field}\label{ss:field}
From Subsection~\ref{ia-sec:mjd} on, unless another base is specified at the beginning of a section or of a subsection, $S=\Spec k$ for a field $k$, so that $T=\D(M)_k=\Spec k[M]$, and $\A(N)=\Spec k[N]$.

\emph{Weights.} If $T$ acts linearly on a $k$-vector space $V$, then $V=\bigoplus_{m\in M}V_m$ with $V_m=\{v:t\cdot v=m(t)v\}$. If $X=\Spec A$ is affine, the action is an $M$-grading $A=\bigoplus_mA_m$, where $f\in A_m$ means $f(t\cdot x)=m(t)f(x)$; a linear form on $V$ which is dual to a vector of $V_m$ has degree $m$. For a field $K\supseteq k$ and a fixed point $x\in X^0(K)$, $\D(M)_K$ acts linearly on the tangent space $T_xX$, and we put
\[
\operatorname{wt}(x)=\{m\in M\setminus\{0\}:(T_xX)_m\neq0\}.
\]

\emph{Orbits.} When $k$ is algebraically closed, orbits are orbits of $T(k)$; the stabilizer of a point $y$ is $\D(M/Z_y)$ for a subgroup $Z_y\subseteq M$, the \emph{orbit lattice}, and $\pi_y\colon M\to M/Z_y$ is the projection. Statements about orbits, orbit monoids and closed orbits assume $k$ algebraically closed.

\section{New general results on algebraic magnetism}\label{sec:general}

Computing the poset of pure magnets of an action requires four things: candidate pure magnets, a test for purity, a test for equality of attractors, and a description of the attractors. Weights and tangent weights give the candidates (Subsections~\ref{sec:pure}, \ref{sec:stable}); closed orbits and their slice weights decide the equality of attractors and purity (Subsection~\ref{ia-sec:smooth}); the open immersion for intersections and the diamond criterion decide equality of attractors (Subsections~\ref{sec:products}, \ref{sec:equality}); mono-join-dense actions organize the answer (Subsection~\ref{ia-sec:mjd}); orbit monoids, centred charts, the extension of the action and transversal magnets, and the functorial characterization describe the attractors (Subsections~\ref{sec:extension}, \ref{ia-sec:affine}, \ref{ia-sec:centred}, \ref{sec:transversal}, \ref{sec:char}).

\subsection{The attractor of an intersection of magnets}\label{sec:products}

\subsubsection{The open immersion}

\begin{theorem}\label{pr-thm:open}
Let $N_1,\dots,N_d$ be magnets of $M$, $P=N_1\cap\dots\cap N_d$ and $\Pi=X^{N_1}\times_X\dots\times_XX^{N_d}$.
\begin{enumerate}
\item The monomorphism $X^P\to \Pi$ is an open immersion.
\item Assume that $X$ is covered by stable open subspaces which are schemes affine over $S$. Let $k$ be an algebraically closed field and $x\in \Pi(k)$, with limits $z_i=\lambda_{N_i}(x)$. Then $x\in X^P(k)$ if and only if the closures of the orbits of $z_1,\dots,z_d$ in $X_k$ have a common point.
\end{enumerate}
\end{theorem}

\begin{proof}
By \ref{a-zariski}, $U^N\to X^N$ is \'etale and surjective for every magnet $N$.

(i) For each $j$, as $U_j$ is affine over an affine open subscheme of $S$, $U_j^{N_1}\times_{U_j}\dots\times_{U_j}U_j^{N_d}=U_j^P$ \cite[Prop.~3.24, p.~146]{AM}, \cite[Cor.~5.7(ii), p.~14]{Su}. Put $\Pi_U=U^{N_1}\times_U\dots\times_UU^{N_d}=U^P$. The morphism $U^{N_1}\times_X\dots\times_XU^{N_d}\to \Pi$ is \'etale, and $\Pi_U$ is the base change of its source along the diagonal $U\to U\times_X\dots\times_XU$, an open immersion since $U\to X$ is \'etale. So $U^P=\Pi_U\to \Pi$ is \'etale. As $U^P\to X^P$ is \'etale and surjective, $X^P\to \Pi$ is \'etale. It is a monomorphism by \ref{a-mono}, hence an open immersion \cite[Tag~05W5]{SP}.

(ii) If $x\in X^P(k)$, given by $f\colon\A(P)_k\to X$, let $z=f(e)$, where $e$ is the point of $\A(P)_k$ with $\chi^m(e)=1$ for $m\in\units P$ and $\chi^m(e)=0$ otherwise. The composite $\A(N_i)\to\A(P)\to X$ is the morphism attached to $x\in X^{N_i}$, so $z_i=f(e_i)$ for a point $e_i$ of $\A(P)_k$. Every orbit closure of $\A(P)_k$ contains $e$ (see below), so $z$ lies in the closure of the orbit of each $z_i$. To see that the closure of $T(k)\cdot a$ contains $e$, let $p$ be the characteristic exponent of $k$, $a\in\A(P)(k)$ and $\sum_mc_m\chi^m\in k[P]$ vanishing on $T(k)\cdot a$; the characters of $T(k)$ given by $m\in M$ depend only on the class $C$ of $m$ modulo the $p$-primary torsion of $M$ and are distinct for distinct classes, so, by linear independence of characters, $\sum_{m\in C\cap P}c_m\chi^m(a)=0$ for every class $C$. If $C$ meets $\units P$, then $C\cap P\subseteq\units P$, as $\units P$ is a face of $P$ and $p^rm'\in\units P$ for $m'\in C\cap P$ and $r$ large, and $\chi^m(a)$ is constant and nonzero on $C\cap P$, $p$-th roots being unique in $k$; so $\sum_{m\in\units P}c_m=0$, that is, the function vanishes at $e$. Conversely let $w$ be a common point and $V$ a stable open subspace of $X$, affine over $S$, containing $w$. It meets the orbit of $z_i$, so it contains $z_i$, and $z_i\in V^{\units{N_i}}(k)=(V\times_XX^{\units{N_i}})(k)$, as $z_i\in X^{\units{N_i}}(k)$ and $V$ with the given cover is a strongly fixed-point-reflecting atlas \ref{a-atlas}; hence $x\in V^{N_i}(k)$ for all $i$, as $V^{N_i}=X^{N_i}\times_{X^{\units{N_i}}}V^{\units{N_i}}$ \ref{a-etale}, and $x\in V^P(k)\subseteq X^P(k)$ \cite[Prop.~3.24, p.~146]{AM}, \cite[Cor.~5.7(ii), p.~14]{Su}.
\end{proof}

\begin{proposition}\label{pr-ex:P1}
Let $k$ be a field, $X=\mathbb{A}^2_k\setminus\{0\}$ with coordinates $(a,b)$ and $T=\mathbb G_m^2$ acting by $t\cdot(a,b)=(t_1a,t_2b)$, so that $M=\ZZ e_1\oplus\ZZ e_2$, and $N_1=\NN e_1+\ZZ e_2$, $N_2=\ZZ e_1+\NN e_2$. Then $X^{N_1}=\{b\neq0\}$, $X^{N_2}=\{a\neq0\}$ and $\Pi=\mathbb G_m^2$, while $P=\NN^2$ and $X^P=\emptyset$; so $X^P\neq \Pi$: the limits $(0,b)$ and $(a,0)$ have disjoint closed orbits, as predicted by Theorem~\ref{pr-thm:open}(ii).
\end{proposition}

\begin{proof}
A point $(a,b)$ has a limit for $N_1$ in $X$, namely $(0,b)$, if and only if $b\neq0$, and similarly for $N_2$. The limits $(0,b)$ and $(a,0)$ have the orbits $\{0\}\times\mathbb G_m$ and $\mathbb G_m\times\{0\}$, which are closed in $X$ and disjoint. The limit for $P$ would be the origin.
\end{proof}

\subsection{Equality of attractors}\label{sec:equality}

\subsubsection{Diamond magnets}

Let $L$ be a magnet, $F$ a face of $L$ and $N'\subseteq F$ a submonoid. The \emph{diamond magnet} is $D=(L\setminus F)\cup N'$. By \cite[Prop.~2.19, p.~137]{AM}, \cite[Prop.~3.9, p.~9]{Su}, $D$ is a submonoid of $L$ with $D\cap F=N'$, $N'$ is a face of $D$, and for every ring $R$
\begin{equation}\label{eq-lem:diamond-monoid}
R[D]=R[L]\times_{R[F]}R[N'],
\end{equation}
the fibre product of $\pi_{L,F}$ and of the inclusion $R[N']\subseteq R[F]$: an element of $R[L]$ whose image under $\pi_{L,F}$ lies in $R[N']$ has its monomials in $(L\setminus F)\cup N'$.

\begin{proposition}[Diamond]\label{eq-prop:diamond}
Let $X^L\times_{X^F}X^{N'}$ be the fibre product of $p_{L,F}$ and of the monomorphism $X^{N'}\to X^F$ of \ref{a-mono}. The morphism
\[
X^D\longrightarrow X^L\times_{X^F}X^{N'}
\]
whose components are the monomorphism $X^D\to X^L$ and $p_{D,N'}$ is an isomorphism of functors.
\end{proposition}

\begin{proof}
\emph{The case of a scheme.} By \eqref{eq-lem:diamond-monoid} and \cite[Tag~0ET0]{SP}, applied to the surjection $\pi_{L,F}$ and the ring map $R[N']\to R[F]$, the scheme $\Spec R[D]$ is the pushout, in the category of schemes, of $\Spec R[L]\leftarrow\Spec R[F]\to\Spec R[N']$. So a pair of morphisms $f_1\colon\A(L)_R\to X$ and $f_2\colon\A(N')_R\to X$ which agree on $\A(F)_R$ comes from a unique $f\colon\A(D)_R\to X$. If $f_1$ and $f_2$ are equivariant, so is $f$: apply the same statement over $R[M]$, where $\A(D)_R\times T$ is the pushout of the corresponding diagram; the morphisms $(a,t)\mapsto f(ta)$ and $(a,t)\mapsto t\cdot f(a)$ agree on the two pieces, hence are equal.

\emph{The general case.} Let $Q=\units{N'}$. An element $d\in L\setminus F$ with $-d\in D$ would satisfy $d+(-d)=0\in F$ with $d,-d\in L$, hence $d\in F$, as $F$ is a face; so $\units D=Q$, and $Q$ is a face of $D$ and of $N'$. Let $\Pi=X^L\times_{X^F}X^{N'}$. The morphism $\delta_X\colon X^D\to \Pi$ of the statement is a morphism over $X^Q$, for the limit map $\lambda_D$ and for the composite of the projection $\Pi\to X^{N'}$ with $\lambda_{N'}$. By \ref{a-atlas}, $X^Q$ is a closed subspace of $X$, and $U^Q=U\times_XX^Q\to X^Q$ is \'etale and surjective. By \ref{a-etale} for the face $Q$ of $D$ and of $N'$, and for the face $F$ of $L$,
\[
X^D\times_{X^Q}U^Q=U^D,\qquad X^{N'}\times_{X^Q}U^Q=U^{N'},\qquad X^L\times_{X^F}U^F=U^L .
\]
Hence $\Pi\times_{X^Q}U^Q=X^L\times_{X^F}U^{N'}=U^L\times_{U^F}U^{N'}$, and the base change of $\delta_X$ along $U^Q\to X^Q$ is the morphism $\delta_U$, which is an isomorphism by the case of a scheme. As $X^D$ and $\Pi$ are sheaves for the \'etale topology and $U^Q\to X^Q$ is an \'etale covering, $\delta_X$ is an isomorphism.
\end{proof}

\subsubsection{The criterion}

Let $N\subseteq L$ be magnets, $F=\units L$, $N'=N\cap F$ and $D=(L\setminus F)\cup N'$. Then $N\subseteq D\subseteq L$, since an element of $N$ lies in $N'$ or in $L\setminus F$, and $\units N=\units{N'}=\units D$, by $\units N\subseteq F$ and the proof of Proposition~\ref{eq-prop:diamond}. Proposition~\ref{eq-prop:diamond} shows that $X^D\to X^L$ is the base change of $X^{N'}\to X^F$ along $p_{L,F}$, which has the section $s$ of \ref{a-face}; as $X^N\to X^D\to X^L$ are monomorphisms \ref{a-mono}, we get
\begin{equation}\label{eq-crit}
X^D=X^L\iff X^{N'}=X^F,\qquad X^N=X^L\iff\big(X^{N'}=X^F\ \text{and}\ X^N=X^D\big).
\end{equation}
For $U=\Spec\mathcal A$ affine over an affine open subscheme of $S$, \ref{a-affine} gives $U^N=U^D$ if and only if $\mathcal A_m\subseteq J_D$ for every $m\in L\setminus(F\cup N)$, since $J_N$ is generated by $J_D$ and these $\mathcal A_m$.

\begin{theorem}\label{eq-thm:criterion}
Let $N\subseteq L$ be magnets, $F=\units L$, $N'=N\cap F$, $D=(L\setminus F)\cup N'$, and $U\to X$ the atlas. Then $X^N=X^D$ if and only if $U^N=U^D$, that is, if and only if, on each piece $\Spec\mathcal A$ of $U$, $\mathcal A_m\subseteq J_D$ for every $m\in L\setminus(F\cup N)$. Hence $X^N=X^L$ if and only if $X^{N'}=X^F$ and, on each piece $\Spec\mathcal A$ of $U$, $\mathcal A_m\subseteq J_D$ for every $m\in L\setminus(F\cup N)$.
\end{theorem}

\begin{proof}
Let $F_0=\units N=\units D$. The monomorphism $X^N\to X^D$ is compatible with $p_{N,F_0}$ and $p_{D,F_0}$, since $R[N]\subseteq R[D]\to R[F_0]$ is $\pi_{N,F_0}$. By \ref{a-etale} for the face $F_0$ of $N$ and of $D$, the morphism $U^N\to U^D$ is the base change of $X^N\to X^D$ along $U^{F_0}\to X^{F_0}$. As $U^{F_0}=U\times_XX^{F_0}\to X^{F_0}$ is \'etale and surjective, and being an isomorphism is \'etale local on the target, $X^N\to X^D$ is an isomorphism if and only if $U^N\to U^D$ is one. The second description is the one before the theorem, applied to each piece, and the last assertion follows by \eqref{eq-crit}.
\end{proof}

\subsubsection{Equality of attractors as an extension of the action}

\begin{proposition}\label{eq-prop:extend}
Let $N'\subseteq P$ be magnets. Then $X^{N'}=X^P$ if and only if the action of $\A(P)_S$ on $X^P$ of \ref{a-act} is induced, through the homomorphism $\A(P)_S\to\A(N')_S$, by an action of $\A(N')_S$ on $X^P$.
\end{proposition}

\begin{proof}
Let $c\colon\A(P)\to\A(N')$ be the homomorphism. If $X^{N'}=X^P$, the action of $\A(N')$ on $X^{N'}$ of \ref{a-act} is an action on $X^P$, and it induces the action of $\A(P)$: for $f\in X^{N'}(S')$ and $t\in\A(P)(S')$, $t\cdot(f\circ c)=(c(t)\cdot f)\circ c$. Conversely let $\rho$ be such an action, and $g\in X^P(R)$. Let $h\colon\A(N')_R\to X$ be the composite of $a\mapsto\rho(a,g)$ with the monomorphism $X^P\to X$, $f\mapsto f(1)$, which is $T$-equivariant. The action of $T$ on $X^P$ is induced by that of $\A(P)$, hence by $\rho$ through $T\to\A(N')$; so $h(ta)=t\cdot h(a)$ and $h\in X^{N'}(R)$. For $b\in\A(P)$, $h(c(b))=(\rho(c(b),g))(1)=(b\cdot g)(1)=g(b)$, so the image of $h$ in $X^P(R)$ is $g$. Hence $X^{N'}\to X^P$ is surjective on $R$-points, and it is a monomorphism.
\end{proof}

\subsection{Faces, units and weights of pure magnets}\label{sec:pure}

\subsubsection{Faces and units}

\begin{corollary}\label{eq-cor:units}
If $L$ is a pure magnet, then every face of $L$ is a pure magnet; in particular $\units L$ is a pure magnet.
\end{corollary}

\begin{proof}
Let $F$ be a face of $L$ and let $N'$ be a magnet with $X^{N'}=X^F$; by \ref{a-mono} we may replace $N'$ by $N'\cap F$ and assume $N'\subseteq F$. Let $D=(L\setminus F)\cup N'$. By Proposition~\ref{eq-prop:diamond}, $X^D=X^L\times_{X^F}X^{N'}=X^L$. As $L$ is pure, $L\subseteq D$, so $F\subseteq D\cap F=N'$.
\end{proof}

\begin{corollary}[Magnets with the same units]\label{eq-cor:sameunits}
Let $N\subseteq L$ be magnets with $\units N=\units L=F$. Then $X^N=X^L$ if and only if $U^N=U^L$, that is, if and only if, on each piece $\Spec\mathcal A$ of the atlas $U$, $\mathcal A_m\subseteq J_L$ for every $m\in L\setminus N$.
\end{corollary}

For an $S$-affine strongly fixed-point-reflecting atlas, that the condition on the pieces implies $X^N=X^L$ is \cite[Prop.~15.5, p.~185]{AM}, \cite[Prop.~13.6, p.~41]{Su}.

\begin{proof}
Here $N'=F$ and $D=L$; apply Theorem~\ref{eq-thm:criterion}.
\end{proof}

\subsubsection{A characterization of pure magnets}\label{ss:charpure}

Let $L$ be a magnet, $F=\units L$ and $K=\D(M/F)_S$. The limit map $p\colon X^L\to X^F$ is affine \ref{a-atlas}; since $K$ acts trivially on $X^F$, the algebra $p_*\mathcal O_{X^L}$ is graded by $M/F$. By \ref{a-etale}, $U^L=X^L\times_{X^F}U^F$, and $U^F\to X^F$ is \'etale and surjective; so the pullback of $p_*\mathcal O_{X^L}$ to $U_j^F$ is $\mathcal A_j/J_L$, which is $M$-graded with support in $L$.

\begin{definition}
The set of \emph{weights} of $L$ on $X$ is the set $\operatorname{Wt}(L)\subseteq L/F$ of the $\bar m$ such that the component of degree $\bar m$ of $p_*\mathcal O_{X^L}$ is not zero; that is, such that $(\mathcal A_j/J_L)_m\neq0$ for some $j$ and some $m\in L$ of class $\bar m$.
\end{definition}

\begin{theorem}\label{eq-thm:pure}
A magnet $L$ is pure if and only if
\begin{enumerate}
\item its group of units $F$ is a pure magnet, and
\item $\operatorname{Wt}(L)$ generates the monoid $L/F$.
\end{enumerate}
\end{theorem}

\begin{proof}
Let $N_W\subseteq L$ be the preimage of the submonoid of $L/F$ generated by $\operatorname{Wt}(L)$. Then $F\subseteq N_W\subseteq L$ and $\units{N_W}=F$. For $m\in L\setminus N_W$, the class of $m$ is not in $\operatorname{Wt}(L)$, so $(\mathcal A_j)_m\subseteq J_L$ for all $j$. By Corollary~\ref{eq-cor:sameunits}, $X^{N_W}=X^L$.

If $L$ is pure, then $F$ is pure by Corollary~\ref{eq-cor:units}, and $L\subseteq N_W$, which is (ii).

Conversely assume (i) and (ii), and let $N$ be a magnet with $X^N=X^L$; by \ref{a-mono} we may assume $N\subseteq L$. By \eqref{eq-crit}, $X^{N\cap F}=X^F$, so $F\subseteq N\cap F$ since $F$ is pure. Hence $F\subseteq N$, $\units N=F$. By Corollary~\ref{eq-cor:sameunits}, $(\mathcal A_j)_m\subseteq J_L$ for all $j$ and all $m\in L\setminus N$; so no class of $L\setminus N$ lies in $\operatorname{Wt}(L)$, that is, $\operatorname{Wt}(L)\subseteq N/F$. By (ii), $L\subseteq N$.
\end{proof}

\begin{corollary}[Pure cores]\label{eq-cor:core}
Let $L$ be a magnet whose group of units $F$ is pure. The preimage $N_W$ in $L$ of the submonoid of $L/F$ generated by $\operatorname{Wt}(L)$ is a pure magnet with $X^{N_W}=X^L$.
\end{corollary}

\begin{proof}
$X^{N_W}=X^L$ was shown in the proof of Theorem~\ref{eq-thm:pure}. The magnets $N_W\subseteq L$ have the same units and the same attractor, with the same limit map to $X^F$; so $\operatorname{Wt}(N_W)=\operatorname{Wt}(L)$, which generates $N_W/F$, and $N_W$ is pure by Theorem~\ref{eq-thm:pure}.
\end{proof}

\subsection{Stable, unstable and neutral directions}\label{sec:stable}

Let $N$ be a magnet with group of units $F$.

\subsubsection{Setting}

Let $K=\D(M/F)_S\subseteq T$. As $F$ is the group of units of $N$, $N\cap(-N)=F$. We write $\bar m$ for the class of $m$ in $M/F$ and $\bar N=N/F$, a submonoid of $M/F$ with $\bar N\cap(-\bar N)=0$.

For an $S$-space $Y$ let $T_Y=T_{Y/S}$ be the tangent functor, $T_Y(S')=Y(S'[\varepsilon])$. If $Y$ is an algebraic space, $T_Y=\V(\Omega^1_{Y/S})$, the relative spectrum of the symmetric algebra of the sheaf of differentials.

Let $\cE=\Omega^1_{X/S}|_{X^F}$, a quasi-coherent module on $X^F$ with an action of $T$. The group $K$ acts trivially on $X^F$, so $\cE$ is graded by $M/F$:
\[
\cE=\bigoplus_{\bar m\in M/F}\cE_{\bar m}.
\]

\begin{definition}
The \emph{stable}, \emph{unstable} and \emph{neutral} parts of $\cE$ for the magnet $N$ are
\[
\cE^s=\bigoplus_{\bar m\in\bar N\setminus\{0\}}\cE_{\bar m},\qquad\cE^u=\bigoplus_{\bar m\in(-\bar N)\setminus\{0\}}\cE_{\bar m},\qquad\cE^{\mathrm{ne}}=\bigoplus_{\bar m\notin\bar N\cup(-\bar N)}\cE_{\bar m},
\]
so that $\cE=\cE_0\oplus\cE^s\oplus\cE^u\oplus\cE^{\mathrm{ne}}$.
\end{definition}

\subsubsection{Tangent spaces of the attractors}

\begin{lemma}\label{st-lem:tangentlemma}
Let $C\supseteq F$ be a magnet. Then $X^F\subseteq X^C$ and, with $C/F$ the image of $C$ in $M/F$,
\begin{equation}\label{st-lem:tangent}
T_{X^C}\times_{X^C}X^F=\V\Big(\bigoplus_{\bar m\in C/F}\cE_{\bar m}\Big)\ \subseteq\ \V(\cE)=T_X\times_XX^F,
\end{equation}
and $\Omega^1_{X^C/S}|_{X^F}=\bigoplus_{\bar m\in C/F}\cE_{\bar m}$ as quotients of $\cE$; in particular $\Omega^1_{X^F/S}=\cE_0$.
\end{lemma}

\begin{proof}
By \ref{a-tangent}, $T_{X^C}=(T_X)^C$. Its restriction to $X^F$ is the attractor of $C$ in $\V(\cE)$, since $(X^F)^C=X^F$ \cite[Prop.~3.32, p.~149]{AM}, \cite[Prop.~5.10, p.~15]{Su} and attractors commute with fibre products \cite[Prop.~3.7(ii), p.~142]{AM}, \cite[Prop.~4.7(i), p.~11]{Su}. This is the attractor of $C/F$ for $K$ \cite[Prop.~3.31, p.~147]{AM}, \cite[Prop.~5.9, pp.~14--15]{Su}, and $K$ acts linearly on $\V(\cE)$ over $X^F$; \ref{a-linear}, applied \'etale locally on $X^F$ over the affine schemes $U_j^F$, gives \eqref{st-lem:tangent}. Moreover $\Omega^1_{X^C/S}|_{X^F}$ is a quotient of $\cE$, as on the atlas $U_j^C$ is a closed subscheme of $U_j$ and $U_j^C\to X^C$ is \'etale; the quotients $\Omega^1_{X^C/S}|_{X^F}$ and $\bigoplus_{\bar m\in C/F}\cE_{\bar m}$ of $\cE$ both define $T_{X^C}\times_{X^C}X^F\subseteq\V(\cE)$, so they are equal, their kernels being the parts of degree one of the ideals.
\end{proof}

\begin{theorem}\label{st-thm:stable}
\begin{enumerate}
\item $X^F$ is an open and closed subspace of $X^N\times_XX^{-N}$.
\item Assume that $X$ is smooth over $S$. Then $X^N$, $X^{-N}$ and $X^F$ are smooth over $S$, $\cE$ is locally free, and the conormal sheaves of $X^F$ in $X^N$, $X^{-N}$ and $X$ are $\cE^s$, $\cE^u$ and $\cE^s\oplus\cE^u\oplus\cE^{\mathrm{ne}}$ (so the normal bundles are $\V(\cE^s)$, $\V(\cE^u)$ and $\V(\cE^s\oplus\cE^u\oplus\cE^{\mathrm{ne}})$). In particular, $X^N$ and $X^{-N}$ are transverse along $X^F$ if and only if $\cE^{\mathrm{ne}}=0$.
\end{enumerate}
\end{theorem}

\begin{proof}

(i) Let $\Pi=X^N\times_XX^{-N}$. As $N\cap(-N)=F$, $X^F\to \Pi$ is an open immersion by Theorem~\ref{pr-thm:open}(i) for $N_1=N$, $N_2=-N$. It is closed, since $X^F=\Pi\times_XX^F$ and $X^F\to X$ is a closed immersion \ref{a-atlas}.

(ii) Smoothness is \cite[Cor.~11.2, p.~172]{AM}, \cite[Cor.~8.2, p.~28]{Su}, and $\cE$ is locally free as $X$ is smooth. For $C=N,-N,M$, as $X^F=X^C\times_XX^F$ is closed in $X^C$, $X^F$ being closed in $X$ \ref{a-atlas}, and $X^F$ and $X^C$ are smooth over $S$, the conormal sequence of $X^F$ in $X^C$ is short exact, so the conormal sheaves of $X^F$ in $X^N$, $X^{-N}$ and $X$ are the kernels of $\Omega^1_{X^C/S}|_{X^F}\to\Omega^1_{X^F/S}=\cE_0$, that is $\cE^s$, $\cE^u$ and $\cE^s\oplus\cE^u\oplus\cE^{\mathrm{ne}}$, by Lemma~\ref{st-lem:tangentlemma}. The tangent spaces of $X^N$ and $X^{-N}$ along $X^F$ are dual to $\cE_0\oplus\cE^s$ and $\cE_0\oplus\cE^u$; they span the tangent space of $X$ along $X^F$, dual to $\cE$, if and only if $\cE^{\mathrm{ne}}=0$.
\end{proof}

\subsubsection{Stable weights and purity}\label{ss:weights}

Let $p=\lambda_N\colon X^N\to X^F$ be the limit map and $s\colon X^F\to X^N$ its section \ref{a-face}. As $p$ is affine, $s$ is a closed immersion; let $\cI\subseteq p_*\mathcal O_{X^N}$ be its ideal. Let $\Omega_s$ be the set of the \emph{stable weights}, the $\bar m\in(N/F)\setminus\{0\}$ with $\cE_{\bar m}\neq0$, so that $\cE^s=\bigoplus_{\bar m\in\Omega_s}\cE_{\bar m}$.

\begin{proposition}\label{st-prop:weights}
\begin{enumerate}
\item $\cI=\bigoplus_{\bar m\neq0}(p_*\mathcal O_{X^N})_{\bar m}$, and the conormal sheaf $\cI/\cI^2$ of $X^F$ in $X^N$ is isomorphic to $\cE^s$, as a module graded by $M/F$.
\item $\Omega_s\subseteq \operatorname{Wt}(N)\setminus\{0\}$, and every element of $\operatorname{Wt}(N)\setminus\{0\}$ which is not in $\Omega_s$ is the sum of two elements of $\operatorname{Wt}(N)\setminus\{0\}$.
\item If the monoid $N/F$ is finitely generated, $\operatorname{Wt}(N)$ and $\Omega_s$ generate the same submonoid of $N/F$.
\end{enumerate}
\end{proposition}

The first assertion of \textup{(i)}, and, for smooth $X$ covered by stable open affine subschemes, the induction in \textup{(iii)}, appear in the proof of \cite[Thm.~12.4, pp.~179--180]{AM}, \cite[Thm.~9.5(ii), pp.~30--31]{Su}.

\begin{proof}
(i) On $U_j^F$, with $U_j=\Spec\mathcal A$, the algebra $p_*\mathcal O_{X^N}$ is $\mathcal A/J_N$, graded by $N$, and $\mathcal O_{X^F}$ is $\mathcal A/J_F$ (Subsection~\ref{ss:charpure}). The ideal $J_F/J_N$ is generated by the components of degree in $N\setminus F$. As $F$ is a face of $N$, the sum of an element of $N\setminus F$ and of an element of $N$ lies in $N\setminus F$; so $J_F/J_N$ is the sum of the components of degree in $N\setminus F$. This proves the first assertion. As $p\circ s=\mathrm{id}$, the sequence
\[
0\to\cI/\cI^2\to\Omega^1_{X^N/S}|_{X^F}\to\Omega^1_{X^F/S}\to0
\]
is exact and split, \'etale locally by \cite[Tag~02HP]{SP}, and its morphisms are compatible with the gradings by $M/F$. By Lemma~\ref{st-lem:tangentlemma} for $C=N$ and $C=F$, the kernel is $\bigoplus_{\bar m\in(N/F)\setminus\{0\}}\cE_{\bar m}=\cE^s$.

(ii) By (i), $(\cI/\cI^2)_{\bar m}=\cE_{\bar m}$ for $\bar m\in(N/F)\setminus\{0\}$. If $\cE_{\bar m}\neq0$ then $\cI_{\bar m}\neq0$, so $\bar m\in \operatorname{Wt}(N)$. If $\bar m\in \operatorname{Wt}(N)\setminus\{0\}$ and $\cE_{\bar m}=0$, then $\cI_{\bar m}=(\cI^2)_{\bar m}$ is the sum of the $\cI_{\bar a}\cI_{\bar b}$ with $\bar a+\bar b=\bar m$ and $\bar a,\bar b\neq0$; one of these products is not zero, and then $\bar a,\bar b\in \operatorname{Wt}(N)\setminus\{0\}$.

(iii) Since the monoid $N/F$ is finitely generated with no unit other than $0$, there is a homomorphism $h\colon N/F\to\NN$ with $h(\bar m)>0$ for $\bar m\neq0$ (see \cite[Lemma~3.10, p.~10]{Su}, which applies to the face $F$ of $N$, as $N$ is generated by the finitely generated group $F\subseteq M$ and by lifts of generators of $N/F$). By induction on $h(\bar m)$, (ii) shows that every element of $\operatorname{Wt}(N)$ is a sum of elements of $\Omega_s$.
\end{proof}

\begin{corollary}\label{st-cor:pure}
Let $N$ be a magnet with units $F$ such that the monoid $N/F$ is finitely generated.
\begin{enumerate}
\item $N$ is pure if and only if $F$ is pure and $\Omega_s$ generates the monoid $N/F$.
\item If $F$ is pure, the preimage in $N$ of the submonoid of $N/F$ generated by $\Omega_s$ is the pure magnet with the same attractor as $N$.
\end{enumerate}
\end{corollary}

\begin{proof}
Theorem~\ref{eq-thm:pure} and Corollary~\ref{eq-cor:core}, with Proposition~\ref{st-prop:weights}(iii).
\end{proof}

\subsection{Extension of the action to the monoid schemes \texorpdfstring{$\A(L)$}{A(L)}}\label{sec:extension}

In this subsection, $M$ is a cancellative monoid such that $M^\gp$ is finitely generated, and $\A(M)_S$ acts on $X$.

Let $L$ be a magnet. The action of $\A(M)_S$ on $X$ \emph{comes from $L$} if there is an action of the monoid scheme $\A(L)_S$ on $X$ which induces the action of $\A(M)_S$ through $\A(M)_S\to\A(L)_S$. Here $E(M)$ is the pure magnet $E(N)$ of Section~\ref{sec:conventions} for $N=M$: $X^{E(M)}=X^M=X$, and every magnet $L$ with $X^L=X$ contains $E(M)$; it exists by \cite[Lemma~13.2, case (b), p.~39; Thm.~13.4, p.~40]{Su}.

\begin{proposition}\label{ext-prop:comes}
\begin{enumerate}
\item The action comes from $L$ if and only if $X^L=X$. In this case the action of $\A(L)_S$ on $X$ inducing the action of $\A(M)_S$ is unique.
\item If the action comes from $L_1$ and from $L_2$, then it comes from $L_1\cap L_2$.
\item The action comes from $L$ if and only if $E(M)\subseteq L$. Every pure magnet is contained in $E(M)$.
\item If $X=\Spec_S\mathcal A$ is affine over $S$, with the grading $\mathcal A=\bigoplus_{m\in M}\mathcal A_m$ given by the action, the action comes from $L$ if and only if $\mathcal A_m=0$ for every $m\notin L$, and $E(M)$ is the monoid generated by the $m\in M$ with $\mathcal A_m\neq0$.
\end{enumerate}
\end{proposition}

\begin{proof}
We have $X^M=X$ \cite[Fact~3.6, p.~141]{AM}.

(i) Let $a'$ be an action of $\A(L)_S$ on $X$ inducing the action of $\A(M)_S$. For an $S$-scheme $S'$ and $x\in X(S')$, the morphism $f_x\colon\A(L)_{S'}\to X_{S'}$, $b\mapsto a'(b,x)$, is $\A(M)_S$-equivariant and $f_x(1)=x$. So $x\mapsto f_x$ is a section of the monomorphism $X^L\to X$, which is therefore an isomorphism. Moreover $f_x$ is the unique point of $X^L$ above $x$, and $a'(b,x)=f_x(b)$; so $a'$ is unique. Conversely, the monoid scheme $\A(L)_S$ acts on $X^L$, by $(b\cdot f)(c)=f(bc)$, and the action of $\A(M)_S$ on $X^L$ is induced by this action \cite[Rem.~3.11--3.13, p.~143]{AM}, \cite[Prop.~4.11(i), p.~12]{Su}; so, if $X^L=X$, the action comes from $L$.

(ii) By (i), $X^{L_1}=X=X^{L_2}$, so $X^{L_1\cap L_2}=(X^{L_1})^{L_2}=X^{L_2}=X$ by \cite[Prop.~3.32(iii), p.~149]{AM}, \cite[Prop.~5.10(iii), p.~15]{Su}.

(iii) We have $X^{E(M)}=X^M=X$. If $E(M)\subseteq L$, then $X^{E(M)}\subseteq X^L\subseteq X$, so $X^L=X$. Conversely, if $X^L=X=X^{E(M)}$, then $E(M)\subseteq L$ as $E(M)$ is pure. Let $N$ be a pure magnet. By \cite[Prop.~3.32, p.~149]{AM}, \cite[Prop.~5.10, p.~15]{Su}, $X^{N\cap E(M)}=(X^{E(M)})^N=X^N$; so $N\subseteq N\cap E(M)$ as $N$ is pure.

(iv) The attractor $X^L$ is the closed subscheme of $X$ defined by the ideal $J_L$ generated by the $\mathcal A_m$, $m\notin L$ \cite[Thm.~3.20, p.~144]{AM}, \cite[Thm.~5.3, p.~13]{Su}. So $X^L=X$ if and only if $J_L=0$, that is, if and only if $\mathcal A_m=0$ for every $m\notin L$. So the monoid $L_0$ generated by the $m$ with $\mathcal A_m\neq0$ satisfies $X^{L_0}=X$ and is contained in every magnet $L$ with $X^L=X$; hence $L_0$ is pure and $L_0=E(M)$.
\end{proof}

\subsection{Mono-join-dense actions}\label{ia-sec:mjd}

\begin{definition}
Let $\Omega\subseteq M$. The action is \emph{mono-join-dense by $\Omega$} if for all magnets $N,L$,
\[
X^N=X^L\iff N\cap\Omega=L\cap\Omega .
\]
A subset $B\subseteq\Omega$ is \emph{stable} (additively stable in \cite[p.~43]{Su}) if $\mon B\cap\Omega=B$.
\end{definition}

This is a variant of the notion of a subset $\Omega$ which is join-dense for the action \cite[\S14, pp.~42--43]{Su}, stated through equality of attractors. If the action is mono-join-dense by $\Omega$, then $E(N)=\mon{N\cap\Omega}$ for every magnet $N$, and, as in \cite[Lemma~14.4, p.~43]{Su}, a magnet $N$ is pure if and only if $N=\mon{N\cap\Omega}$, and $N\mapsto N\cap\Omega$ is a bijection from the set of pure magnets onto the set of stable subsets of $\Omega$, with inverse $B\mapsto\mon B$; in particular every pure magnet is a sum of pure magnets $\NN\omega$, $\omega\in\Omega$. Indeed, for a magnet $N$, $N'=\mon{N\cap\Omega}\subseteq N$ and $N'\cap\Omega=N\cap\Omega$, so $X^{N'}=X^N$ and $N\cap\Omega$ is stable; if $N$ is pure, then $N\subseteq N'$. If $N=\mon{N\cap\Omega}$ and $X^L=X^N$, then $N\cap\Omega=L\cap\Omega\subseteq L$, hence $N\subseteq L$. As $N'\cap\Omega=N\cap\Omega$, $N'=\mon{N'\cap\Omega}$, so $N'$ is pure and $E(N)=N'$. The definition and these consequences make sense over any base.

\subsection{Orbit monoids}\label{ia-sec:affine}

For an affine $X=\Spec A$, with $A$ generated by homogeneous elements $x_1,\dots,x_n$ of degrees $\chi_1,\dots,\chi_n$, the ideal $J_N$ of $X^N$ is generated by the $x_i$ with $\chi_i\notin N$; this follows from \ref{a-affine}.

\subsubsection{Orbit monoids and a criterion by generators}

The \emph{orbit monoid} of $x\in X(k)$ is $\Sigma(x)=\{m\in M:\exists f\in A_m,\ f(x)\neq0\}$ \cite[Def.~2.1, pp.~490--491]{BH}.

\begin{proposition}\label{ia-rem:orbit}
\begin{enumerate}
\item $\Sigma(x)=\mon{\chi_i:x_i(x)\neq0}$; the scheme-theoretic image of the orbit map $T\to X$, $t\mapsto t\cdot x$, is $\Spec k[\Sigma(x)]$, as its comorphism $A\to k[M]$, $f\mapsto\sum_mf_m(x)\chi^m$, with $f_m\in A_m$ the homogeneous components of $f$, has image $k[\Sigma(x)]$; $\Sigma(x)^\gp=Z_x$, and $\units{\Sigma(x)}=Z_y$ for $y$ in the closed orbit of the closure of $T\cdot x$; the orbit of $x$ is closed if and only if $\Sigma(x)$ is a group (\cite[Prop.~2.3 and its proof, Cor.~2.4, p.~491]{BH} for a lattice $M$ and an affine variety over an algebraically closed field of characteristic zero).
\item For every magnet $N$, $X^N(k)=\{x\in X(k):\Sigma(x)\subseteq N\}$ \ref{a-affine}; so $\Sigma(x)$ is the smallest magnet whose attractor contains $x$, and it is a pure magnet.
\item For every magnet $N$, the pure magnet with the attractor of $N$ is $\mon{\chi_i:x_i\notin J_N}$, by \ref{a-affine} (compare the proof of \cite[Thm.~15.4, p.~185]{AM}, \cite[Thm.~13.5(i), p.~40]{Su}).
\end{enumerate}
\end{proposition}

\begin{proposition}\label{ia-prop:orbit}
Let $A=\bigoplus_{m\in M}A_m$ be an $M$-graded $k$-algebra generated by homogeneous elements $x_1,\dots,x_n$ of degrees $\chi_1,\dots,\chi_n$, and $X=\Spec A$. If no $x_i$ of nonzero degree lies in the ideal generated by the $x_l$ with $\chi_l\notin\NN\chi_i$, the action is mono-join-dense by $\{\chi_i\}$; in particular $E(N)=\mon{\chi_i:\chi_i\in N}$ for every magnet $N$.
\end{proposition}

For $X=\A(\mon E)_k$ with the action of $T$, $E$ finite and minimal with $\units{\mon E}=0$, the hypothesis holds and the statement is this case of \cite[Prop.~3.1, p.~535]{SA}, see also \cite[Prop.~13.11(i), p.~42]{Su}.

\begin{proof}
If $\chi_i\in N\setminus L$, then $x_i\in J_L$, and $J_N\subseteq(x_l:\chi_l\notin\NN\chi_i)$, which does not contain $x_i$; so $X^N\neq X^L$. Conversely, if $N\cap\{\chi_i\}=L\cap\{\chi_i\}$, then $J_N=J_L$ by the first paragraph of Subsection~\ref{ia-sec:affine}.
\end{proof}

\subsection{Centred charts}\label{ia-sec:centred}

\begin{definition}
A \emph{centred chart} of $X$ is a $T$-stable open affine subscheme $U=\Spec A$ of $X$ with a fixed point $x\in U(k)$, its \emph{centre}, of maximal ideal $\m$, and homogeneous elements $x_j\in\m$, $j\in\mathcal J$, which generate the $k$-algebra $A$ and whose classes in $\m/\m^2$ are linearly independent. Its \emph{weights} are $\Omega_U=\{\deg x_j\}\setminus\{0\}$.
\end{definition}

Since the $x_j$ lie in $\m$ and generate $A$, they generate the ideal $\m$, so their classes form a basis of $\m/\m^2$ and $\Omega_U=\operatorname{wt}(x)$.

\begin{proposition}\label{ia-lem:pointed}
Let $U=\Spec A$ be a $T$-stable open affine subscheme of $X$. If $A$ is of finite type with $A_0=k$, and some homomorphism $\ell\colon M\to\ZZ$ is positive on the nonzero degrees $m$ with $A_m\neq0$, then $\m=\bigoplus_{m\neq0}A_m$ is the maximal ideal of a fixed point, and homogeneous lifts of a homogeneous basis of $\m/\m^2$ make $U$ a centred chart.
\end{proposition}

\begin{proof}
As $\ell(m)>0$ whenever $m\neq0$ and $A_m\neq0$, the grading $A=\bigoplus_{n\geq0}A_{(n)}$, $A_{(n)}=\bigoplus_{\ell(m)=n}A_m$, has $A_{(0)}=A_0=k$. So $\m=\bigoplus_{n>0}A_{(n)}$ is a homogeneous ideal with $A/\m=k$, the ideal of a fixed point $x$. By the graded Nakayama lemma, homogeneous elements of $\m$ whose classes form a basis of $\m/\m^2$ generate $A$, so $U$ is a centred chart with centre $x$.
\end{proof}

\begin{theorem}\label{ia-thm:A}
Let $X$ be a separated algebraic space locally of finite type over $k$ with an action of $T$, covered by centred charts $U_i$, $i\in I$. Then the action is mono-join-dense by $\Omega=\bigcup_i\Omega_{U_i}=\bigcup_x\operatorname{wt}(x)$, the union over all fixed points $x\in X^0(K)$, $K\supseteq k$; in particular $E(N)=\mon{N\cap\Omega}$ for every magnet $N$.
\end{theorem}

\begin{proof}
Let $U=\Spec A$ be a centred chart with centre $x$ and generators $x_j$ of degrees $\chi_j$. By the first paragraph of Subsection~\ref{ia-sec:affine}, $U^N$ is the closed subscheme $V(x_j:\chi_j\notin N)$ of $U$.

\emph{Step 1.} If $N\cap\Omega=L\cap\Omega$, then $U_i^N=U_i^L$ for all $i$, by the first paragraph of the proof, as every degree $\chi_j$ lies in $\Omega_{U_i}\subseteq\Omega$ or is $0$, which lies in every magnet; the $U_i$ form an atlas \ref{a-atlas}, so $X^N=X^L$ \ref{a-zariski}.

\emph{Step 2.} Assume $N\cap\Omega\neq L\cap\Omega$; by symmetry some $\chi\in\Omega$ lies in $N\setminus L$, and $\chi\in\Omega_{U}$ for one of the charts $U=U_i=\Spec A$, say $\chi=\chi_j$. Write $A=k[t_l:l\in\mathcal J]/I_A$. Since the $x_l$ lie in $\m$ and are independent modulo $\m^2$, $I_A\subseteq(t_l)^2$, so there is a $k$-homomorphism $q^*\colon A\to k[\varepsilon]$, $\varepsilon^2=0$, with $q^*(x_j)=\varepsilon$ and $q^*(x_l)=0$ for $l\neq j$. The point $q\in U(k[\varepsilon])$ lies in $U^N$, as $\chi_l\notin N$ implies $l\neq j$. Suppose $q\in X^L(k[\varepsilon])$. Its limit $\lambda_L(q)$ has reduction $x$, so it lies in the open $U$, hence in $U^{\units L}=U\times_XX^{\units L}$ \ref{a-atlas}, and $q\in U^L(k[\varepsilon])$, since $U^L=X^L\times_{X^{\units L}}U^{\units L}$ \ref{a-etale}. But $x_j$ lies in the ideal of $U^L$ and $q^*(x_j)\neq0$. So $X^N\neq X^L$.

Finally, $\Omega_{U_i}$ is the set of tangent weights at the centre of $U_i$. A fixed point $z\in X^0(K)$ lies in some $U_i$; the homogeneous elements of nonzero degree vanish at $z$, and the classes of the $x_j-x_j(z)$ span $\m_z/\m_z^2$, so $\operatorname{wt}(z)\subseteq\Omega_{U_i}$. The last assertion follows by Subsection~\ref{ia-sec:mjd}.
\end{proof}

\subsection{Smooth spaces}\label{ia-sec:smooth}

\begin{lemma}\label{ia-lem:flat}
Let $N\subseteq L$ be magnets and $\Sigma\subseteq|X|$ a set of points such that every nonempty closed $T$-stable subset of $X^{\units N}$ or of $X^{\units L}$ contains a point of $\Sigma$. Assume that the monomorphism $j\colon X^N\to X^L$ is flat at the points of $\Sigma\cap|X^{\units N}|$, and that $\Sigma\cap|X^{\units L}|\subseteq|X^N|$. Then $j$ is an isomorphism.
\end{lemma}

\begin{proof}
For a magnet $P$ with $F=\units P$, every nonempty closed $T$-stable subset $C\subseteq|X^P|$ meets $|X^F|$: for $z\in C(K)$, $K$ algebraically closed, the equivariant morphism $\A(P)_K\to X^P_K$, $a\mapsto a\cdot z$ \ref{a-act}, maps the dense orbit of $1$, hence all of $\A(P)_K$, into $C$, in particular the point $e_F$, $\chi^n(e_F)=1$ for $n\in F$ and $0$ otherwise, and $e_F\cdot z=s(p_{P,F}(z))$ \ref{a-face}. The complement of the flat locus of the monomorphism $j$, which is locally of finite presentation since $X^N$ and $X^L$ are (on the atlas, $J_N$ is generated by the finitely many homogeneous generators of degree not in $N$), is closed and $T$-stable in $X^N$; if it were nonempty, its trace on $|X^{\units N}|$ would contain a point of $\Sigma$, where $j$ is flat. So $j$ is flat; a flat monomorphism locally of finite presentation is unramified, hence \'etale, and so an open immersion \cite[Tag~05W5]{SP}. Likewise, if the complement of the image of $j$ in $X^L$ were nonempty, its trace on $|X^{\units L}|$ would contain a point of $\Sigma\cap|X^{\units L}|\subseteq|X^N|$.
\end{proof}

\subsubsection{Fixed points in every closed stable subspace}

\begin{theorem}\label{ia-thm:B}
Let $X$ be a separated algebraic space, smooth over $k$, with an action of $T=\D(M)_k$. Assume
\begin{enumerate}[label=\textup{(Fix)}]
\item every nonempty closed $T$-stable subset of $|X|$ meets the fixed locus $|X^0|$.
\end{enumerate}
Then the action is mono-join-dense by $\Omega=\bigcup_x\operatorname{wt}(x)$, the union over all fixed points $x\in X^0(K)$, $K\supseteq k$; in particular $E(N)=\mon{N\cap\Omega}$ for every magnet $N$.
\end{theorem}

\begin{proof}
At a fixed point $x$, $T_x(X^N)=\bigoplus_{m\in N}(T_xX)_m$ \ref{a-tangent}; so $X^N=X^L$ implies $N\cap\Omega=L\cap\Omega$. Conversely, replacing $(N,L)$ by $(N\cap L,N)$ and $(N\cap L,L)$, we may assume $N\subseteq L$. Then $T_x(X^N)=T_x(X^L)$ at every fixed point, so $j\colon X^N\to X^L$ is flat there \cite[Tag~00R4]{SP}, both attractors being smooth \cite[Cor.~11.2, p.~172]{AM}, \cite[Cor.~8.2, p.~28]{Su}, of the same dimension at $x$, and $j$ being unramified, as a monomorphism locally of finite presentation. Apply Lemma~\ref{ia-lem:flat} with $\Sigma=|X^0|\subseteq|X^N|$: as $X^{\units N}\subseteq X^{\units L}$ are closed in $X$, a closed $T$-stable subset of either is closed in $X$, so it meets $X^0$ by (Fix).
\end{proof}

\begin{proposition}\label{ia-lem:F}
Condition (Fix) holds if $M$ is free and $X$ is proper over $k$, and more generally if $M$ is free and $X$ has a proper equivariant morphism to an affine $T$-scheme $\Spec A$ with $A$ of finite type, $A_0=k$, and $\ell\colon M\to\ZZ$ positive on the nonzero degrees $m$ with $A_m\neq0$.
\end{proposition}

\begin{proof}
Let $C\subseteq X$ be nonempty, closed and $T$-stable, and write $T=\mathbb G_m^r$. If $X$ is proper over $k$, take $z\in C(K)$, $K$ algebraically closed: the orbit map of $z$ under the first factor $\mathbb G_m$ of $T$ extends to $\mathbb A^1_K$ by the valuative criterion, and its value at $0$ is a point of $C$ fixed by this factor. The fixed locus of this factor in $C$ is closed, $T$-stable and nonempty, and induction on $r$ gives a point of $C$ fixed by $T$. In general, let $\pi\colon X\to\Spec A$ be the proper morphism. As $\ell$ is positive on the nonzero degrees of $A$, $\m=\bigoplus_{m\neq0}A_m$ is an ideal with $A/\m=k$, and a proper graded ideal of $A$ lies in $\m$; the nonempty closed subset $\pi(C)$ is $T$-stable and its ideal, with the reduced structure, is graded, as $T=\mathbb G_m^r$ is smooth so that $T\times\pi(C)_{\mathrm{red}}$ is reduced; so $\pi(C)$ contains the point $\m$, and $C$ meets the fibre $\pi^{-1}(\m)$, which is proper over $k$. The first case applies to $C\cap\pi^{-1}(\m)$.
\end{proof}

\subsubsection{Closed orbits and slice weights}\label{ia-ss:C}

From here to the end of Subsection~\ref{ia-sec:smooth}, $k$ is algebraically closed and $X$ is smooth and of finite type over $k$. Every nonempty closed $T$-stable subset of $X$ contains a closed orbit, namely an orbit of minimal dimension, orbits being locally closed since they are constructible and homogeneous. For a closed orbit $T\cdot y$, the stabilizer $\D(M/Z_y)$ acts linearly on $T_yX$; let $\bar\Omega_y\subseteq(M/Z_y)\setminus\{0\}$ be the set of its nonzero weights (the nonzero weights of the slice representation $T_yX/T_y(T\cdot y)$). For a closed orbit $T\cdot y$ and a magnet $N$, $y\in X^N$ if and only if $Z_y\subseteq N$, and then $T_y(X^N)=\bigoplus_{\bar\omega\in N/Z_y}(T_yX)_{\bar\omega}$. Indeed, if $Z_y\subseteq N$, the orbit map $T\to X$ factors through $T/\D(M/Z_y)=\D(Z_y)=\A(Z_y)$, and its composite with $\A(N)\to\A(Z_y)$ is equivariant and maps $1$ to $y$. Conversely, if $f\colon\A(N)\to X$ is equivariant with $f(1)=y$, then $f$ maps $\A(N)$, in which $T$ is dense, into the closed orbit $T\cdot y$; so $\lambda_N(y)\in X^{\units N}$ has stabilizer $\D(M/Z_y)$, and $\D(M/\units N)\subseteq\D(M/Z_y)$ \ref{a-subgroup}, that is $Z_y\subseteq\units N\subseteq N$. The tangent formula is \eqref{st-lem:tangent} at $y\in X^{Z_y}$, with $Z_y$ in place of $F$ and $C=N$; its proof only uses that $F$ is a subgroup of $M$ contained in $C$.

\begin{theorem}\label{ia-thm:C}
For magnets $N,L$, $X^N=X^L$ if and only if, for every closed orbit $T\cdot y$,
\[
Z_y\subseteq N\iff Z_y\subseteq L,\qquad\text{and then}\quad (N/Z_y)\cap\bar\Omega_y=(L/Z_y)\cap\bar\Omega_y .
\]
\end{theorem}

\begin{proof}
If $X^N=X^L$, apply the two facts above. Conversely, the conditions hold for $(N\cap L,N)$ and $(N\cap L,L)$, so we may assume $N\subseteq L$. Let $\Sigma$ be the set of points of closed orbits; as $X^{\units N}\subseteq X^{\units L}$ are closed in $X$, a closed $T$-stable subset of either is closed in $X$, so it meets $\Sigma$. For $y\in\Sigma\cap|X^{\units L}|$, $Z_y\subseteq L$, so $Z_y\subseteq N$, $y\in X^N$, and $T_y(X^N)=T_y(X^L)$. So $j$ is flat at $y$, as in the proof of Theorem~\ref{ia-thm:B}. Apply Lemma~\ref{ia-lem:flat}.
\end{proof}

\begin{corollary}\label{ia-cor:C}
\begin{enumerate}
\item For every magnet $N$,
\[
E(N)=\sum_{T\cdot y\ \mathrm{closed},\ Z_y\subseteq N}\pi_y^{-1}\big(\mon{(N/Z_y)\cap\bar\Omega_y}\big).
\]
\item The magnets $Z_y$ and $Z_y+\NN\omega$, for $T\cdot y$ closed and $\omega\in\pi_y^{-1}(\bar\Omega_y)$, are pure, and every pure magnet is a sum of such magnets: the family
\[
\cR(X)=\{Z_y\}\cup\{Z_y+\NN\omega\}
\]
is join-dense. So $\cR(X)$ contains the join-irreducible pure magnets \cite[Thm.~14.5(i), p.~44]{Su}.
\end{enumerate}
\end{corollary}

\begin{proof}
(i) Let $P$ be the right-hand side; $P\subseteq N$. For a closed orbit, $Z_y\subseteq P$ if and only if $Z_y\subseteq N$, and then $(P/Z_y)\cap\bar\Omega_y=(N/Z_y)\cap\bar\Omega_y$; so $X^P=X^N$ by Theorem~\ref{ia-thm:C}. If $X^L=X^N$, Theorem~\ref{ia-thm:C} gives $Z_y\subseteq L$ and $(N/Z_y)\cap\bar\Omega_y\subseteq L/Z_y$ for the same $y$, so $P\subseteq L$.

(ii) By (i), every pure magnet is a sum of members of $\cR(X)$. Conversely, if $P$ is a sum of members, (i) gives $E(P)\supseteq Z_y+\NN\omega$ for each member $Z_y+\NN\omega\subseteq P$, and $E(P)\supseteq Z_y$ for each member $Z_y\subseteq P$, so $E(P)\supseteq P$; as $E(P)\subseteq P$, $P$ is pure.
\end{proof}

\begin{proposition}\label{ia-ex:conic}
Let $\operatorname{char}k\neq2$.
\begin{enumerate}
\item Let $X=\mathrm{PGL}_2/\operatorname{Norm}(T)=\PP^2\setminus\{B^2=4AC\}$, the space of unordered pairs of distinct points of $\PP^1$, with the diagonal torus $T$ acting on $\PP^1$ by $t\cdot z=\alpha(t)z$, so $M=\ZZ\alpha$. The closed orbits are the fixed point $\{0,\infty\}$, with slice weights $\pm\alpha$; the orbit of the pairs $\{p,-p\}$, $p\in\mathbb G_m$, with $Z=2\ZZ\alpha$ and slice weight $\bar\alpha$; and the orbits of the pairs $\{p,q\}\subseteq\mathbb G_m$ with $q\neq\pm p$, with $Z=\ZZ\alpha$. So $\cR(X)=\{0,\NN\alpha,-\NN\alpha,2\ZZ\alpha,\ZZ\alpha\}$; the pure magnets are these five, and $\NN\alpha,-\NN\alpha,2\ZZ\alpha$ are join-irreducible. $X^0$ is the point $\{0,\infty\}$; $X^{\NN\alpha}$ is the line of pairs $\{\infty,p\}$, that is, the maximal tori contained in the upper triangular Borel subgroup, which contains $U_\alpha$, and $X^{-\NN\alpha}$ is the line of pairs $\{0,p\}$; $X^{2\ZZ\alpha}$ is the point $\{0,\infty\}$ and the curve of pairs $\{p,-p\}$; and $X^{\ZZ\alpha}=X$. The pure magnets $2\ZZ\alpha$ and $\ZZ\alpha$ generate the same cone and have different attractors.
\item Let $X=\mathrm{SL}_2/T=\{a^2+bc=1\}$, with $a,b,c$ of weights $0,\alpha,-\alpha$. The closed orbits are the two fixed points $a=\pm1$, with slice weights $\pm\alpha$, and the orbits with $bc\neq0$, with $Z=\ZZ\alpha$. So $\cR(X)=\{0,\NN\alpha,-\NN\alpha,\ZZ\alpha\}$ and the action is mono-join-dense by $\{\pm\alpha\}$, although the closed stable curve $\{a=0\}$ contains no fixed point. $X^0$ is the two points $a=\pm1$, $b=c=0$; $X^{\NN\alpha}=\{c=0\}$ and $X^{-\NN\alpha}=\{b=0\}$ are each the union of two lines $a=\pm1$; and $X^{\ZZ\alpha}=X$.
\end{enumerate}
\end{proposition}

\begin{proof}
In (i), the stabilizer of a pair $\{p,q\}\subseteq\mathbb G_m$ is the set of $s=\alpha(t)$ with $\{sp,sq\}=\{p,q\}$, which is $\mu_2$ if $q=-p$ and trivial otherwise, and the orbits of $\{0,p\}$ and $\{\infty,p\}$ contain $\{0,\infty\}$ in their closures; moreover $\{p,q\}$ is the zero set of a binary form $Az^2+Bzw+Cw^2$, $\Delta=B^2-4AC\neq0$, with $A,B,C$ of weights $0,\alpha,2\alpha$, and $X$ is the spectrum of the part of total degree zero of $k[A,B,C][\Delta^{-1}]$, generated by the $Q/\Delta$, $Q$ a monomial of total degree two in $A,B,C$, so the first paragraph of Subsection~\ref{ia-sec:affine} gives, since $B$ is invertible on $X\cap\{AC=0\}$, where $\Delta=B^2-4AC=B^2$, $X^0=\{A=C=0\}$, $X^{\NN\alpha}=\{A=0\}$, $X^{-\NN\alpha}=\{C=0\}$ and $X^{2\ZZ\alpha}=\{B=0\}\cup\{A=C=0\}$. In (ii), the same paragraph applies to the generators $a,b,c$, and the action is mono-join-dense by $\{0,\pm\alpha\}$ by Proposition~\ref{ia-prop:orbit}, since $b\notin(c)$ and $c\notin(b)$, hence by $\{\pm\alpha\}$, as $0$ lies in every magnet. The rest follows from Theorem~\ref{ia-thm:C} and Corollary~\ref{ia-cor:C}.
\end{proof}

\subsubsection{Finite diagonalizable groups}

\begin{corollary}\label{ia-cor:finite}
Let $M$ be finite, $k$ algebraically closed and $X$ smooth of finite type over $k$. Then $E(Z)=\sum_{y\in X(k),\,Z_y\subseteq Z}Z_y$ for every subgroup $Z\subseteq M$, so the pure magnets are exactly the sums of orbit lattices $Z_y$, $y\in X(k)$, and the join-irreducible ones are orbit lattices. The map $Z\mapsto X^Z$ is a bijection from the set of sums of orbit lattices onto the set of fixed loci of the closed subgroup schemes of $T$, which are the $\D(M/Z)$; each fixed locus is smooth, with tangent space at $y$ the sum of the weight spaces of $T_yX$ of weight in $Z/Z_y$.
\end{corollary}

The assertions on $X^Z$ follow from \ref{a-subgroup}, \ref{a-tangent}, \cite[Cor.~11.2, p.~172; Thm.~15.3, p.~185]{AM}, \cite[Cor.~8.2, p.~28; Thm.~13.4, p.~40]{Su}.

\begin{proof}
A submonoid of a finite group is a subgroup, all orbits are closed, and $X^Z$ is the fixed locus of $\D(M/Z)$. By Corollary~\ref{ia-cor:C} it suffices to show that $Z'=Z_y+\ZZ\omega$ is an orbit lattice for $\omega\in\pi_y^{-1}(\bar\Omega_y)$. Let $C$ be the component of $X^{Z'}$ through $y$, which is smooth, hence reduced and irreducible. The finitely many closed subsets $C\cap X^{Z''}$, for the orbit lattices $Z''$ of the points of $C$, cover $C$; so $C\subseteq X^{Z_{y'}}$ for some $y'\in C$, as subschemes since $C$ is reduced. Then $Z_{y'}\subseteq Z'$, and $C$ is fixed by $\D(M/Z_{y'})$, so the weights of its tangent space at $y$ lie in $Z_{y'}/Z_y$; by the tangent formula recalled in Subsection~\ref{ia-ss:C}, $\bar\omega$ is one of them. So $Z_{y'}=Z'$. Hence, for a subgroup $Z\supseteq Z_y$, the summand $\pi_y^{-1}(\mon{(Z/Z_y)\cap\bar\Omega_y})$ of Corollary~\ref{ia-cor:C}(i) is the sum of $Z_y$ and of the orbit lattices $Z_y+\ZZ\omega$, $\omega\in Z\cap\pi_y^{-1}(\bar\Omega_y)$; these orbit lattices lie in $Z$, and every $Z_y\subseteq Z$, $y\in X(k)$, is contained in the summand of Corollary~\ref{ia-cor:C}(i) indexed by $y$, all orbits being closed, which gives $E(Z)$; Corollary~\ref{ia-cor:C}(ii) gives the rest.
\end{proof}

\subsection{A characterization of attractors}\label{sec:char}

In Subsubsections~\ref{ss:natural} and~\ref{ss:testobjects}, $S$ is an arbitrary scheme; in Subsubsection~\ref{ss:withouttangent}, $S=\Spec k$ for an infinite field $k$.

\subsubsection{Natural closed subfunctors}\label{ss:natural}

We characterize the attractors among all rules attaching a closed subscheme to every affine scheme with an action of $T$ (Theorem~\ref{ch-thm:char}).

Fix an $S$-scheme $S'$. Let $\cC_{S'}$ be the category whose objects are the $S'$-schemes $X$, affine and of finite presentation over $S'$, with an action of $T_{S'}$, and whose morphisms are the equivariant $S'$-morphisms. An object $X$ of $\cC_{S'}$ is $\Spec_{S'}\mathcal A$ for an $M$-graded $\mathcal O_{S'}$-algebra $\mathcal A=\bigoplus_{m\in M}\mathcal A_m$. We use the following objects of $\cC_{S'}$.
\begin{itemize}
\item The relative tangent bundle $T_{X/S'}=\Spec_{S'}\operatorname{Sym}\Omega^1_{\mathcal A/\mathcal O_{S'}}$ of an object $X$, graded by giving $da$ the degree of $a$.
\item For $m\in M$, the line $\LL_m=\Spec_{S'}\mathcal O_{S'}[x]$ with $x$ of degree $m$. Its tangent bundle is $T_{\LL_m/S'}=\LL_m\times_{S'}\LL_m$.
\end{itemize}

\begin{definition}\label{ch-dfn:nat}
A \emph{natural closed subfunctor} $\Theta$ attaches to every $S$-scheme $S'$ and every object $X$ of $\cC_{S'}$ a closed subscheme $\Theta(X)\subseteq X$, such that, for all objects $X$, $Y$, $Y'$ of $\cC_{S'}$:
\begin{enumerate}[label=\textup{(\alph*)}]
\item\label{ch-F} \emph{Functoriality.} Every morphism $f\colon X\to Y$ maps $\Theta(X)$ into $\Theta(Y)$.
\item\label{ch-C} \emph{Closed immersions.} If $Y'\to Y$ is a closed immersion, then $\Theta(Y')=Y'\cap\Theta(Y)$.
\item\label{ch-P} \emph{Products.} $\Theta(X\times_{S'}Y)=\Theta(X)\times_{S'}\Theta(Y)$.
\item\label{ch-T} \emph{Tangent bundles.} $\Theta(T_{X/S'})=T_{\Theta(X)/S'}$ as closed subschemes of $T_{X/S'}$.
\item\label{ch-E} \emph{Base change.} For every morphism $S''\to S'$ of $S$-schemes, $\Theta(X\times_{S'}S'')=\Theta(X)\times_{S'}S''$.
\item\label{ch-U} \emph{Base.} $\Theta(S')=S'$, where $S'$ has the trivial action.
\end{enumerate}
\end{definition}

\begin{definition}
A \emph{closed submonoid scheme} of the constant group scheme $M_S=\bigsqcup_{m\in M}S$ is a closed subscheme $\mathcal N=\bigsqcup_mS_m$, $S_m=V(\mathfrak b_m)$ for quasi-coherent ideals $\mathfrak b_m\subseteq\mathcal O_S$, which contains the unit section and is stable under addition:
\[
\mathfrak b_0=0,\qquad\mathfrak b_{m+m'}\subseteq\mathfrak b_m+\mathfrak b_{m'}\quad(m,m'\in M),
\]
that is, $S_0=S$ and $S_m\cap S_{m'}\subseteq S_{m+m'}$. For $X=\Spec_{S'}\mathcal A$ in $\cC_{S'}$, the \emph{attractor of $\mathcal N$} is the closed subscheme $X^{\mathcal N}$ defined by the ideal $J_{\mathcal N}=\sum_m(\mathfrak b_m\mathcal O_{S'})\mathcal A_m\mathcal A$.
\end{definition}

For a point $s$ of $S$, $N(s)=\{m:s\in S_m\}$ is a magnet. For a magnet $N$, the constant submonoid scheme $N_S$ has $\mathfrak b_m=0$ for $m\in N$ and $\mathfrak b_m=\mathcal O_S$ otherwise, and $X^{N_S}=X^N$ \ref{a-affine}.

\begin{theorem}\label{ch-thm:char}
The map $\mathcal N\mapsto(X\mapsto X^{\mathcal N})$ is a bijection from the set of closed submonoid schemes of $M_S$ onto the set of natural closed subfunctors, with inverse $\Theta\mapsto\bigsqcup_mV(\mathfrak b_m)$, where $\mathfrak b_m\subseteq\mathcal O_S$ is the quasi-coherent ideal with $\Theta(\LL_m)=V(\mathfrak b_mx)$ in $\LL_m=\Spec_S\mathcal O_S[x]$.
\end{theorem}

\begin{proof}
\emph{$X\mapsto X^{\mathcal N}$ is a natural closed subfunctor.} We may work over an affine $S'=\Spec R$, with ideals $\mathfrak b_m\subseteq R$. \ref{ch-F}: a morphism is a graded homomorphism, which maps $J_{\mathcal N}$ into $J_{\mathcal N}$. \ref{ch-C}: homogeneous elements lift along a graded surjection. \ref{ch-P}: an element of degree $m$ of $\mathcal A\otimes\mathcal B$ is a sum of $a\otimes b$ with $\deg a+\deg b=m$, and $\mathfrak b_m\subseteq\mathfrak b_{\deg a}+\mathfrak b_{\deg b}$; so $J_{\mathcal N}(\mathcal A\otimes\mathcal B)=J_{\mathcal N}(\mathcal A)\otimes\mathcal B+\mathcal A\otimes J_{\mathcal N}(\mathcal B)$. \ref{ch-T}: the ideal of $T_{V(J)/S'}$ is generated by $J$ and $dJ$. For $c\in\mathfrak b_m$ and $a\in\mathcal A_m$, $d(ca)=c\,da$ and $da$ has degree $m$; so the ideal of $T_{X^{\mathcal N}/S'}$, generated by $J_{\mathcal N}$ and $dJ_{\mathcal N}$, is contained in $J_{\mathcal N}(\operatorname{Sym}\Omega)$. Conversely the component of degree $m$ of $\operatorname{Sym}\Omega$ is spanned by the $a_0\,da_1\cdots da_r$ with $\sum_i\deg a_i=m$, and $\mathfrak b_m\subseteq\sum_i\mathfrak b_{\deg a_i}$; for $c\in\mathfrak b_{\deg a_0}$, $ca_0\in J$, and for $c\in\mathfrak b_{\deg a_i}$, $i\geq1$, $c\,da_i=d(ca_i)\in dJ$. \ref{ch-E}: the grading and the ideals $\mathfrak b_m$ are compatible with base change. \ref{ch-U}: $\mathfrak b_0=0$.

\emph{Every natural closed subfunctor is of this form.} Let $\Theta$ be one, $S'=\Spec R$ an affine $S$-scheme and $I\subseteq R[x]$ the ideal of $\Theta(\LL_m)$.

(1) Over $R[u^{\pm1}]$, $x\mapsto ux$ is an automorphism of $\LL_m$, so $I\otimes R[u^{\pm1}]$ is stable under it by \ref{ch-E} and \ref{ch-F}. Hence $I$ is homogeneous: $I=\bigoplus_j\mathfrak c_jx^j$ for ideals $\mathfrak c_j$ of $R$, and $\mathfrak c_j\subseteq\mathfrak c_{j+1}$.

(2) The zero section $S'\to \LL_m$ is a morphism of $\cC_{S'}$, so it factors through $\Theta(\LL_m)$ by \ref{ch-F} and \ref{ch-U}; hence $\mathfrak c_0=0$.

(3) By \ref{ch-P} the ideal of $\Theta(\LL_m\times \LL_m)$ in $R[x,y]$ is generated by the $\mathfrak c_ix^i$ and the $\mathfrak c_iy^i$. By \ref{ch-T}, with $y=dx$, it is generated by the $\mathfrak c_ix^i$ and the $i\,\mathfrak c_ix^{i-1}y$. Both sets of generators are bihomogeneous. For $j\geq1$, the component of bidegree $(0,j)$ of the first ideal is $\mathfrak c_jy^j$, and that of the second is $\mathfrak c_1y^j$, since $\mathfrak c_0=0$. So $\mathfrak c_j=\mathfrak c_1$ for all $j\geq1$, and $I=\mathfrak b_mxR[x]$ with $\mathfrak b_m=\mathfrak c_1$.

(4) By \ref{ch-E}, the $\mathfrak b_m$ are compatible with base change; they define quasi-coherent ideals of $\mathcal O_S$. The translation $x\mapsto x+1$ is an automorphism of $\LL_0$; it maps $cx$ to $cx+c$, so $\mathfrak b_0=0$. The multiplication $\LL_m\times \LL_{m'}\to \LL_{m+m'}$, given by $z\mapsto xy$ for the coordinate $z$ of $\LL_{m+m'}$, is a morphism of $\cC_{S'}$, so $\mathfrak b_{m+m'}xy$ lies in the ideal generated by $\mathfrak b_mx$ and $\mathfrak b_{m'}y$; its component of bidegree $(1,1)$ is $(\mathfrak b_m+\mathfrak b_{m'})xy$. So $\mathcal N=\bigsqcup_mV(\mathfrak b_m)$ is a closed submonoid scheme.

(5) On $\LL_m$, $J_{\mathcal N}=\sum_{j\geq1}\mathfrak b_{jm}x^jR[x]=\mathfrak b_mxR[x]$, since $\mathfrak b_0=0$ and $\mathfrak b_{jm}\subseteq\mathfrak b_{(j-1)m}+\mathfrak b_m$ gives $\mathfrak b_{jm}\subseteq\mathfrak b_m$ for $j\geq1$, by induction on $j$. So $\Theta$ and $X\mapsto X^{\mathcal N}$ agree on the $\LL_m$, hence on their finite products by \ref{ch-P}. Every $X$ in $\cC_{S'}$, $S'$ affine, has a closed immersion in $\cC_{S'}$ into such a product, given by homogeneous generators of $\mathcal A$; so $\Theta(X)=X^{\mathcal N}$ by \ref{ch-C}, and for general $S'$ by \ref{ch-E} (the ideals $\mathfrak b_m\mathcal O_{S'}$ and those defined by $\Theta(\LL_m)$ over $S'$ agree locally on $S'$ by \ref{ch-E}). The ideals $\mathfrak b_m$ are determined by $\Theta(\LL_m)$, so the map is injective, with the stated inverse.
\end{proof}

\begin{corollary}[Fields]\label{ch-cor:field}
If $S=\Spec k$ for a field $k$, the natural closed subfunctors are the attractors $X\mapsto X^N$ of the magnets $N$ of $M$.
\end{corollary}

\begin{proof}
An ideal of $k$ is $0$ or $k$, so $\mathcal N=N_S$ for the subset $N=\{m:\mathfrak b_m=0\}$, which is a submonoid.
\end{proof}

\begin{corollary}[Connected bases]\label{ch-cor:connected}
Let $S$ be connected and $\Theta$ a natural closed subfunctor such that $\Theta(X)$ is smooth over $S'$ whenever $X$ is smooth over $S'$. Then $\Theta$ is the attractor $X\mapsto X^N$ of a magnet $N$ of $M$. Conversely, the attractors of magnets have this property.
\end{corollary}

\begin{proof}
Over an affine open $\Spec R$ of $S$, $\Theta(\LL_m)=\Spec R[x]/\mathfrak b_mxR[x]$ is smooth over $R$. So it is of finite presentation, and $\mathfrak b_m$ is finitely generated; and it is flat, so $R/\mathfrak b_m$, the coefficient module of $x$, is flat over $R$. A finitely presented flat quotient $R/\mathfrak b_m$ is projective, so $\mathfrak b_m$ is generated by an idempotent and $S_m$ is open and closed in $S$. As $S$ is connected, $S_m=S$ or $S_m=\emptyset$; so $\mathcal N=N_S$ with $N=\{m:S_m=S\}$, and $\Theta$ is the attractor of $N$ by Theorem~\ref{ch-thm:char}. Conversely, attractors preserve smoothness \cite[Cor.~11.2, p.~172]{AM}, \cite[Cor.~8.2, p.~28]{Su}.
\end{proof}

\begin{proposition}\label{ch-ex:kt}
Let $S=\Spec k[t]$, $M=\ZZ$, and $\mathfrak b_m=0$ for $m\leq0$, $\mathfrak b_m=(t)$ for $m>0$. This is a closed submonoid scheme, with $N(s)=-\NN$ for $s\neq0$ and $N(0)=\ZZ$. For $X=\Spec\mathcal A$ over $S$, $X^{\mathcal N}$ is defined by the $ta$, $a$ of positive degree: its underlying set is the union of those of the attractor $X^{-\NN}$ and of the fibre of $X$ at $t=0$, and it is this union as a scheme if $t$ is a nonzerodivisor on $\mathcal A/J_{-\NN}$. It is not flat over $S$ in general.
\end{proposition}

\begin{proof}
The conditions $\mathfrak b_0=0$ and $\mathfrak b_{m+m'}\subseteq\mathfrak b_m+\mathfrak b_{m'}$ are immediate, and $J_{\mathcal N}=tJ_{-\NN}$, where $J_{-\NN}$ is generated by the elements of positive degree; $tJ_{-\NN}=(t)\cap J_{-\NN}$ when $t$ is a nonzerodivisor on $\mathcal A/J_{-\NN}$. For $X=\LL_1$, $X^{\mathcal N}=V(tx)$, which is not flat over $k[t]$.
\end{proof}

\subsubsection{Test objects over a general base}\label{ss:testobjects}

Let $\mathcal N=\bigsqcup_mV(\mathfrak b_m)$ be a closed submonoid scheme of $M_S$. For an affine $S$-scheme $S'=\Spec R'$, with $\mathfrak b_mR'$ the ideal of $S_m\times_SS'$ in $R'$, let
\[
\mathcal D_{S'}(\mathcal N)=\bigoplus_{m\in M}\operatorname{Ann}_{R'}(\mathfrak b_mR')\,\chi^m\ \subseteq\ R'[M].
\]

\begin{proposition}\label{ch-prop:dist}
\begin{enumerate}
\item $\mathcal D_{S'}(\mathcal N)$ is a graded $R'$-subalgebra of $R'[M]$. It is the algebra of finitely supported distributions (the graded dual) of the monoid scheme $\mathcal N_{S'}$: its component of degree $m$ is $\Hom_{R'}(R'/\mathfrak b_mR',R')$, and the product is the convolution defined by the addition of $\mathcal N$. For a magnet $N$, $\mathcal D_{S'}(N_S)=R'[N]$.
\item Let $Y_{S'}=\Spec\mathcal D_{S'}(\mathcal N)$, with the action of $T_{S'}$ given by the grading. For $X$ in $\cC_{S'}$,
\[
X^{\mathcal N}(S')=\Hom^{T}_{S'}(Y_{S'},X),
\]
a morphism $f$ corresponding to $f(1)$, where $1\in Y_{S'}(S')$ is the image of the unit section of $T_{S'}$.
\item In general there is no $S$-scheme $Y$, affine over $S$ with an action of $T$, such that $X^{\mathcal N}(S')=\Hom^T_{S'}(Y\times_SS',X)$ for all $S'$ and all $X$.
\end{enumerate}
\end{proposition}

\begin{proof}
(i) $\operatorname{Ann}(\mathfrak b_m)\operatorname{Ann}(\mathfrak b_{m'})\subseteq\operatorname{Ann}(\mathfrak b_m+\mathfrak b_{m'})\subseteq\operatorname{Ann}(\mathfrak b_{m+m'})$, and $\operatorname{Ann}(\mathfrak b_0)=R'$. A homomorphism $R'/\mathfrak b_mR'\to R'$ is the multiplication by an element of the annihilator of $\mathfrak b_m$.

(ii) Let $X=\Spec\mathcal A$. An equivariant morphism $T_{S'}\to X$ is a point $x\in X(R')$, given by the graded homomorphism $a\mapsto x^*(a)\chi^m$, $a\in\mathcal A_m$. It factors through $Y_{S'}$ if and only if $x^*(\mathcal A_m)\subseteq\operatorname{Ann}(\mathfrak b_m)$ for all $m$, that is, $\mathfrak b_m\,x^*(\mathcal A_m)=0$: this is $x\in X^{\mathcal N}(R')$.

(iii) Take $\mathcal N$ as in Proposition~\ref{ch-ex:kt} and $X=\LL_1$. Then $X^{\mathcal N}=V(tx)$. If $Y=\Spec B$ existed, with $B=\bigoplus_mB_m$ a graded $k[t]$-algebra, then $B_1\otimes R'$ would be $\operatorname{Ann}_{R'}(t)$ for every $k[t]$-algebra $R'$; for $R'=k[t]$ this gives $B_1=0$, hence $B_1\otimes_{k[t]}R'=0$ for every $R'$, whereas $\operatorname{Ann}_{R'}(t)=k$ for $R'=k[t]/(t)$, a contradiction.
\end{proof}

\subsubsection{Without the tangent bundles}\label{ss:withouttangent}

Let $p$ be the characteristic exponent of $k$ ($p=1$ in characteristic zero). We consider the data $X\mapsto\Theta(X)$ on $\cC=\cC_{\Spec k}$ which satisfy \ref{ch-F}, \ref{ch-C} and \ref{ch-P} only.

\begin{definition}
A \emph{height function} is a map $e\colon M\to\NN\cup\{\infty\}$ with $e(0)=\infty$ and
\[
e(m+m')\geq\min(e(m),e(m'))\qquad(m,m'\in M),
\]
with values in $\{0,\infty\}$ if $p=1$. For $X=\Spec\mathcal A$ let $J_e\subseteq\mathcal A$ be the ideal generated by the $a^{p^{e(m)}}$, for $m$ with $e(m)<\infty$ and $a\in\mathcal A_m$, and $\Theta_e(X)=\Spec\mathcal A/J_e$.
\end{definition}

The sets $N_{\geq r}=\{m:e(m)\geq r\}$ form a decreasing chain of magnets $M=N_{\geq 0}\supseteq N_{\geq 1}\supseteq\cdots$, and $N_\infty=e^{-1}(\infty)$ is a magnet. If $e$ has values in $\{0,\infty\}$, then $J_e=J_{N_\infty}$ and $\Theta_e$ is the attractor of $N_\infty$.

\begin{theorem}\label{ch-thm:class}
\begin{enumerate}
\item For every height function $e$, $\Theta_e$ satisfies \ref{ch-F}, \ref{ch-C}, \ref{ch-P}, and $\Theta_e(\LL_m)=V(x^{p^{e(m)}})$, with the convention $V(x^{p^\infty})=\LL_m$.
\item Every $\Theta$ on $\cC$ satisfying \ref{ch-F}, \ref{ch-C}, \ref{ch-P} with $\Theta(\Spec k)\neq\emptyset$ is $\Theta_e$ for a unique height function $e$. If $\Theta(\Spec k)=\emptyset$, then $\Theta(X)=\emptyset$ for all $X$.
\item In characteristic zero these $\Theta$ are the attractors of the magnets of $M$, and the empty one. In characteristic $p$, $\Theta_e$ satisfies \ref{ch-T} if and only if $e$ has values in $\{0,\infty\}$.
\end{enumerate}
\end{theorem}

\begin{proof}
(i) \ref{ch-F}: a morphism is a graded homomorphism $\mathcal B\to\mathcal A$, which maps the generators of $J_e(\mathcal B)$ to generators of $J_e(\mathcal A)$. \ref{ch-C}: for a graded surjection $\mathcal A\to\mathcal A/I$ every homogeneous element lifts to a homogeneous element, so $J_e(\mathcal A/I)$ is the image of $J_e(\mathcal A)$. \ref{ch-P}: a homogeneous element of degree $m$ of $\mathcal A\otimes\mathcal B$ is a sum $\sum_ia_i\otimes b_i$ with $a_i,b_i$ homogeneous and $\deg a_i+\deg b_i=m$. Put $q=p^{e(m)}$. If $p=1$ and $e(m)=0$, one of $\deg a_i$, $\deg b_i$ has $e=0$, so $a_i\otimes b_i\in J_e(\mathcal A)\otimes\mathcal B+\mathcal A\otimes J_e(\mathcal B)$. If $p>1$, $(\sum_ia_i\otimes b_i)^q=\sum_ia_i^q\otimes b_i^q$, and $e(m)\geq e(\deg a_i)$ or $e(m)\geq e(\deg b_i)$, so $a_i^q\in J_e(\mathcal A)$ or $b_i^q\in J_e(\mathcal B)$. Hence $J_e(\mathcal A\otimes\mathcal B)\subseteq J_e(\mathcal A)\otimes\mathcal B+\mathcal A\otimes J_e(\mathcal B)$, and the reverse inclusion is clear. For $\LL_m$: $J_e$ is generated by the $x^{jp^{e(jm)}}$, $j\geq1$, $e(jm)<\infty$, and $e(jm)\geq e(m)$; so $J_e=(x^{p^{e(m)}})$ if $e(m)<\infty$ and $J_e=0$ otherwise.

(ii) If $\Theta(\Spec k)=\emptyset$, apply \ref{ch-F} to $X\to\Spec k$. Assume $\Theta(\Spec k)=\Spec k$.

\emph{Lines.} Let $I_m\subseteq k[x]$ be the ideal of $\Theta(\LL_m)$. The homotheties $x\mapsto cx$, $c\in k^\times$, are automorphisms of $\LL_m$ in $\cC$, so $I_m$ is stable under them; as $k$ is infinite, $I_m$ is generated by monomials, so $I_m=(x^j)$ or $I_m=0$. The origin $\Spec k\to \LL_m$ is a morphism of $\cC$, so $0\in\Theta(\LL_m)$ and $j\geq1$. The automorphism $(x,y)\mapsto(x+y,y)$ of $\LL_m\times \LL_m$ preserves $\Theta(\LL_m\times \LL_m)=V(x^j,y^j)$ by \ref{ch-F} and \ref{ch-P}, so $(x+y)^j\in(x^j,y^j)$: the binomial coefficients $\binom ji$, $0<i<j$, vanish in $k$, and $j$ is a power of $p$. Define $e(m)$ by $I_m=(x^{p^{e(m)}})$, and $e(m)=\infty$ if $I_m=0$. For $m=0$ the translations of $\LL_0$ are in $\cC$, so $I_0=0$ and $e(0)=\infty$.

\emph{The inequality.} The multiplication $\LL_m\times \LL_{m'}\to \LL_{m+m'}$, given by $z\mapsto xy$ for the coordinate $z$ of $\LL_{m+m'}$, is a morphism of $\cC$. By \ref{ch-F} and \ref{ch-P}, if $e(m+m')<\infty$ then $(xy)^{p^{e(m+m')}}\in I_m\otimes k[y]+k[x]\otimes I_{m'}$. This ideal is $(x^{p^{e(m)}},y^{p^{e(m')}})$, where a generator is omitted if the exponent is infinite; it contains $(xy)^{q}$ if and only if $q\geq p^{e(m)}$ or $q\geq p^{e(m')}$. So $e$ is a height function.

\emph{Conclusion.} $\Theta$ and $\Theta_e$ agree on the $\LL_m$ by (i), hence on their finite products by \ref{ch-P}. Every $X$ in $\cC$ has a closed immersion in $\cC$ into such a product, given by homogeneous generators of $\mathcal A$; so $\Theta(X)=\Theta_e(X)$ by \ref{ch-C}. Uniqueness of $e$ follows from (i).

(iii) For $p=1$ height functions have values in $\{0,\infty\}$. For $p>1$ and $0<e(m)<\infty$, put $q=p^{e(m)}$: the tangent bundle of $\Theta_e(\LL_m)=V(x^q)$ is $V(x^q)$ in $\LL_m\times \LL_m$, since $d(x^q)=0$, while $\Theta_e(\LL_m\times \LL_m)=V(x^q,y^q)$; so \ref{ch-T} fails. If $e$ has values in $\{0,\infty\}$, $\Theta_e$ is the attractor of $N_\infty$, which satisfies \ref{ch-T} by Theorem~\ref{ch-thm:char}.
\end{proof}

\begin{proposition}[Characteristic $p$]\label{ch-rem:charp}
Let $p>1$ and let $e$ be a height function, with its chain of magnets $N_{\geq r}$. For $r\geq0$ let $F^r\colon X\to X^{(p^r)}$ be the $r$-th relative Frobenius morphism, with the action on $X^{(p^r)}$ obtained by base change. Then
\[
\Theta_e(X)=\bigcap_{r\geq0}(F^r)^{-1}\Big(\big(X^{(p^r)}\big)^{N_{\geq r+1}}\Big).
\]
So every $\Theta$ satisfying \ref{ch-F}, \ref{ch-C}, \ref{ch-P} is an intersection of Frobenius preimages of attractors, or is empty.
\end{proposition}

\begin{proof}
For $X=\Spec\mathcal A$, the term of index $r$ is defined by the ideal generated by the $a^{p^r}$, $a\in\mathcal A_m$, $m\notin N_{\geq r+1}$. So it is $\Theta_{e_r}$ for the height function $e_r$ equal to $r$ on $M\setminus N_{\geq r+1}$ and to $\infty$ on $N_{\geq r+1}$; it satisfies \ref{ch-F}, \ref{ch-C}, \ref{ch-P} by Theorem~\ref{ch-thm:class}(i), and so does an intersection of such data. On $\LL_m$ with $e(m)=s$ the term of index $r$ is $\LL_m$ for $r<s$ and $V(x^{p^r})$ for $r\geq s$, so the intersection is $V(x^{p^s})$, and Theorem~\ref{ch-thm:class}(ii) applies.
\end{proof}

\begin{proposition}\label{ch-prop:finite}
Let $k=\mathbb F_q$ be a finite field. For any $M$, the closed subscheme defined by the $a^q-a$, $a\in\mathcal A$, the finite scheme of rational points, satisfies \ref{ch-F}, \ref{ch-C} and \ref{ch-P}, and it is not of the form $\Theta_e$. So the hypothesis that $k$ is infinite cannot be dropped in Theorem~\ref{ch-thm:class}(ii).
\end{proposition}

\begin{proof}
A graded homomorphism, or a graded surjection, maps $b^q-b$ to $a^q-a$ for the image $a$ of $b$, which gives \ref{ch-F} and \ref{ch-C}; and $(\sum_ia_i\otimes b_i)^q-\sum_ia_i\otimes b_i=\sum_i\big((a_i^q-a_i)\otimes b_i^q+a_i\otimes(b_i^q-b_i)\big)$ gives the inclusion $\subseteq$ in \ref{ch-P}; the reverse inclusion holds as $(a^q-a)\otimes1=(a\otimes1)^q-a\otimes1$. On $\LL_0$ it is $V(x^q-x)$, while $\Theta_e(\LL_0)=\LL_0$ as $e(0)=\infty$; and it is not empty, since its value on $\Spec\mathbb F_q$ is $\Spec\mathbb F_q$.
\end{proof}

\subsection{Transversal magnets}\label{sec:transversal}

In this subsection, until Lemma~\ref{tr-lem:test}, $S$ is a scheme as in Section~\ref{sec:conventions}.

For a homomorphism $f\colon M\to\ZZ$, let $N_f=f^{-1}(\NN)$ and let $\mu_f=\D(f)\colon\mathbb G_{m,S}=\D(\ZZ)_S\to T$ be the homomorphism defined by $f$. For an algebraic space $Y$ over $S$ with an action of $T$, let $Y^{+,f}$ be the attractor $Y^{\NN}$ of the action of $\mathbb G_{m,S}=\D(\ZZ)_S$ on $Y$ through $\mu_f$.

\begin{definition}
A magnet $N$ is \emph{transversal} if there are a subgroup $Z\subseteq M$ and homomorphisms $f_1,\dots,f_r\colon M\to\ZZ$, $r\geq0$, such that
\[
X^N=X^{Z\cap N_{f_1}\cap\dots\cap N_{f_r}}.
\]
The action is \emph{transversal} if every magnet is transversal.
\end{definition}

\begin{proposition}\label{tr-prop:stages}
For a subgroup $Z\subseteq M$ and homomorphisms $f_1,\dots,f_r\colon M\to\ZZ$,
\[
X^{Z\cap N_{f_1}\cap\dots\cap N_{f_r}}=\Big(\dots\big(\big(X^{\D(M/Z)_S}\big)^{+,f_1}\big)^{+,f_2}\dots\Big)^{+,f_r},
\]
where $X^{\D(M/Z)_S}$ is the space of fixed points of $\D(M/Z)_S$. So a magnet $N$ is transversal if and only if $X^N$ is obtained from $X$ by taking the fixed points of a diagonalizable subgroup scheme $\D(M/Z)_S$ of $T$, followed by finitely many attractors of $\mathbb G_{m,S}$ acting through homomorphisms $\mu_f$.
\end{proposition}

Examples of such descriptions are given in \cite[\S16.4, p.~190]{AM}.

\begin{proof}
Let $A_j=Z\cap N_{f_1}\cap\dots\cap N_{f_j}$. By \cite[Prop.~3.32, p.~149]{AM}, \cite[Prop.~5.10, p.~15]{Su}, $X^{A_j}=(X^{A_{j-1}})^{N_{f_j}}$ for $1\leq j\leq r$. The attractor $Y=X^{A_{j-1}}$ is an algebraic space with an action of $T$ \ref{a-act}, \ref{a-atlas}, and $Y^{N_{f_j}}=Y^{+,f_j}$ by \cite[Prop.~3.31, p.~147]{AM}, \cite[Prop.~5.9, p.~14]{Su}. Finally $X^{A_0}=X^Z$ is the space of fixed points of $\D(M/Z)_S$ \ref{a-subgroup}.
\end{proof}

\begin{proposition}\label{tr-prop:example}
Let $n\geq1$, $M=\ZZ^2$, $e_i=(1,i)$, $E=\{e_0,\dots,e_n\}$ and $P=\mon E$. Let $S$ be nonempty and $X=\A(P)_S$, with the action of $T=\D(\ZZ^2)_S$ given by the $M$-grading of $\mathcal O_S[P]$.
\begin{enumerate}
\item For magnets $N$ and $L$, $X^N=X^L$ if and only if $N\cap E=L\cap E$.
\item If $n\leq2$, the action is transversal.
\item If $n\geq3$, the magnet $\mon{E\setminus\{e_1\}}$ is not transversal.
\end{enumerate}
\end{proposition}

So the attractor of $\mon{e_0,e_2,e_3}$ on $\A(\mon{e_0,e_1,e_2,e_3})_S$ is not obtained from fixed points and attractors of $\mathbb G_{m,S}$ as in Proposition~\ref{tr-prop:stages}. Over a field, (i) is a case of Proposition~\ref{ia-prop:orbit}.

\begin{proof}
(i) By \ref{a-affine}, $J_N$ is generated by the $\chi^p$, $p\in P\setminus N$. Such a $p$ is a sum of elements of $E$, one of which is not in $N$; so $J_N$ is generated by the $\chi^{e_i}$, $e_i\notin N$, and $N\cap E=L\cap E$ implies $J_N=J_L$. Conversely, $J_L$ is spanned over $\mathcal O_S$ by the $\chi^q$, $q\in(P\setminus L)+P$. Every nonzero element of $P$ has first coordinate at least $1$, and $0\in L$; so the elements of $(P\setminus L)+P$ with first coordinate $1$ are the elements of $E\setminus L$. Hence, if $e_i\in L\setminus N$, then $\chi^{e_i}\in J_N$ and $\chi^{e_i}\notin J_L$, as the $\chi^p$, $p\in P$, form a basis of $\mathcal O_S[P]$ and $S$ is nonempty.

(ii) By (i), it suffices to find, for every subset $B\subseteq E$, a magnet $L=Z\cap N_{f_1}\cap\dots\cap N_{f_r}$ with $L\cap E=B$. For $B=\emptyset$, take $L=0$. For $B=\{e_i\}$, take $L=\ZZ e_i$. For $B=E$, take $L=M$. Let $n=2$. For $B=\{e_0,e_1\}$, take $L=N_f$ with $f(a,b)=a-b$, as $f(e_0)=1$, $f(e_1)=0$, $f(e_2)=-1$. For $B=\{e_1,e_2\}$, take $L=N_f$ with $f(a,b)=b-a$. For $B=\{e_0,e_2\}$, take $L=\{(a,b):b\text{ even}\}$, the subgroup generated by $e_0$ and $e_2$.

(iii) Assume that $X^N=X^L$ with $N=\mon{E\setminus\{e_1\}}$ and $L=Z\cap N_{f_1}\cap\dots\cap N_{f_r}$. The elements of $N$ with first coordinate $1$ are the $e_i$, $i\neq1$, so $N\cap E=E\setminus\{e_1\}$. By (i), $L\cap E=E\setminus\{e_1\}$. So $e_0$ and $e_3-e_2=(0,1)$ are in $Z$, and $Z=M$. For each $j$, $f_j(e_0)\geq0$ and $f_j(e_3)\geq0$, and $3e_1=2e_0+e_3$; so $f_j(e_1)\geq0$. Hence $e_1\in L$, a contradiction.
\end{proof}

\begin{lemma}\label{tr-lem:test}
Assume that the action is mono-join-dense by a finite set $\Omega$ (Subsection~\ref{ia-sec:mjd}). Let $N$ be a magnet and $Q=N\cap\Omega$.
\begin{enumerate}
\item If for every $\omega\in(\Omega\setminus Q)\cap\ZZ Q$, $\ZZ Q$ the group generated by $Q$, there is a homomorphism $f_\omega\colon M\to\ZZ$ with $f_\omega(Q)\subseteq\NN$ and $f_\omega(\omega)<0$, then $N$ is transversal. If there is such an $f_\omega$ for every $\omega\in\Omega\setminus Q$, then $X^N=X^L$ with $L=\bigcap_{\omega\in\Omega\setminus Q}N_{f_\omega}$.
\item If there are $\omega\in\Omega\setminus Q$ and $c\geq1$ with $\omega\in\ZZ Q$ and $c\omega\in\mon Q$, then $N$ is not transversal.
\end{enumerate}
\end{lemma}

\begin{proof}
For a magnet $L$, $X^L=X^N$ if and only if $L\cap\Omega=Q$.

(i) Let $L$ be the intersection of $\ZZ Q$ and of the $N_{f_\omega}$, $\omega\in(\Omega\setminus Q)\cap\ZZ Q$. Then $L\cap\Omega=Q$. Under the second hypothesis, the intersection of the $N_{f_\omega}$, $\omega\in\Omega\setminus Q$, also meets $\Omega$ in $Q$.

(ii) Let $L=Z\cap N_{f_1}\cap\dots\cap N_{f_r}$ with $L\cap\Omega=Q$. Then $Q\subseteq Z$, so $\omega\in Z$; and $f_j(Q)\subseteq\NN$, so $cf_j(\omega)=f_j(c\omega)\geq0$ and $f_j(\omega)\geq0$ for every $j$. Hence $\omega\in L\cap\Omega=Q$, a contradiction.
\end{proof}

\section{Flag varieties}\label{ia-sec:flag}

\subsection{Setting}\label{ia-ss:setting}

References [XXII, $x$] and [XXVI, $x$] are to Exp.~XXII and Exp.~XXVI of SGA~3 \cite{SGA3}.

In Subsections~\ref{ia-ss:setting} and~\ref{ia-ss:GB} the base is a nonempty scheme $S$, $T=\D(M)_S$, attractors are functors on $S$-schemes, and stable subsets of $\Phi$ are as in Subsection~\ref{ia-sec:mjd}, with $\Omega=\Phi$. Let $(G,T,M,\Phi)$ be a split reductive $S$-group, so $\Phi\subseteq M$ is the set of roots. Let $W$ be the Weyl group, and for $w\in W$ fix a representative $n_w\in\operatorname{Norm}_G(T)(S)$. Fix a system of positive roots $\Phi^+$, put $\Phi^-=-\Phi^+$, let $B$ be the Borel subgroup defined by $\Phi^+$ and $U^-=U_{\Phi^-}$ the unipotent radical of the opposite Borel subgroup $B^-$. For $\alpha\in\Phi$, the root group $U_\alpha$ is the image of the closed immersion $\exp_\alpha\colon\W(\g_\alpha)\to G$, which is equivariant for the action of $T$ by conjugation on $G$ and by the character $\alpha$ on the line bundle $\g_\alpha$ [XXII, Thm.~1.1(i)]. For a closed subset $\Psi$ of a system of positive roots, $U_\Psi$ is the product of the $U_\beta$, $\beta\in\Psi$, taken in any order [XXII, Thm.~5.4.7, Cor.~5.6.5].

The functor of Borel subgroups is represented by a smooth projective $S$-scheme, and $g\mapsto\operatorname{int}(g)B$ induces an isomorphism $G/B\to\operatorname{Bor}(G)$ [XXII, Cor.~5.8.3]. The torus $T$ acts on $X=G/B$ by left translation; $X$ is separated and of finite presentation over $S$.

For $w\in W$ let $C_w\subseteq X$ be the image of the morphism $\varphi_w\colon U^-\to X$, $u\mapsto n_wuB$.
\begin{enumerate}[label=\textup{(C\arabic*)}]
\item\label{ia-charts-1}\label{ia-lem:charts} $\varphi_w$ is an open immersion, and the $C_w$, $w\in W$, cover $X$ [XXII, 4.1.2; Prop.~5.9.3(i); Thm.~5.7.4(ii)].
\item\label{ia-charts-2} $C_w$ is $T$-stable, and $\varphi_w$ identifies $C_w$ with the vector bundle $\prod_{\alpha\in\Phi^-}\W(\g_\alpha)$ on which $T$ acts linearly, the factor $\W(\g_\alpha)$ with weight $w(\alpha)$; the origin is the point $n_wB$ [XXII, Cor.~5.6.5; Thm.~1.1(i)].
\item\label{ia-charts-3} For every algebraically closed field $k$ and every $k$-point of $S$, the point $n_wB$ lies in $C_v$ if and only if $v=w$ [XXII, 5.7.1; Thm.~5.7.4(i)].
\end{enumerate}

\subsection{\texorpdfstring{$G/B$}{G/B}}\label{ia-ss:GB}

\begin{theorem}[The poset of pure magnets of $G/B$]\label{ia-thm:GB}
Let $N$ and $L$ be magnets. For $w\in W$, let $C_w^N$ be the attractor of $N$ for the action of $T$ on $C_w$.
\begin{enumerate}
\item $X^N$ is a scheme, the union of its open subschemes $C_w^N$, $w\in W$, and $C_w^N=U_{N\cap w(\Phi^-)}\,n_wB$; that is,
\[
(G/B)^N=\bigcup_{w\in W}U_{N\cap w(\Phi^-)}\,n_wB .
\]
In the coordinates of \ref{ia-charts-2}, $C_w^N$ is the subbundle $\prod_{\alpha\in\Phi^-,\,w(\alpha)\in N}\W(\g_\alpha)$ of $C_w$, of rank $|N\cap w(\Phi^-)|$.
\item $X^N=X^L$ if and only if $N\cap\Phi=L\cap\Phi$.
\item $N$ is pure if and only if $N=\mon{N\cap\Phi}$, and $N\mapsto N\cap\Phi$ is a bijection from the set of pure magnets onto the set of stable subsets of $\Phi$, with inverse $E\mapsto\mon E$.
\item The join-irreducible pure magnets are the $\NN\alpha$, $\alpha\in\Phi$.
\end{enumerate}
\end{theorem}

\begin{proof}
(i) By \ref{ia-charts-1} and \ref{ia-charts-2}, the $C_w$ are $T$-stable open subschemes of $X$, affine over $S$, which cover $X$; so they form a strongly fixed-point-reflecting atlas \ref{a-atlas}, and the $C_w^N$ are open subschemes of $X^N$ which cover it \ref{a-zariski}. By \ref{ia-charts-2} and \ref{a-linear}, $C_w^N$ is the subbundle of the factors $\W(\g_\alpha)$ with $w(\alpha)\in N$. Its image under $\varphi_w$ is
\[
n_w\Big(\prod_{\alpha\in\Phi^-,\,w(\alpha)\in N}U_\alpha\Big)B=\Big(\prod_{\alpha\in\Phi^-,\,w(\alpha)\in N}n_wU_\alpha n_w^{-1}\Big)n_wB=U_{N\cap w(\Phi^-)}\,n_wB .
\]

(ii) ``$\Leftarrow$''. As $w(\Phi^-)\subseteq\Phi$, the subbundle $C_w^N$ of (i) depends only on $N\cap\Phi$. So $C_w^N=C_w^L$ for every $w$, and $X^N=X^L$ by \ref{a-zariski}.

(ii) ``$\Rightarrow$''. Let $\beta\in(N\cap\Phi)\setminus L$. Choose $w\in W$ with $\alpha:=w^{-1}(\beta)\in\Phi^-$ (for instance $w=1$ if $\beta\in\Phi^-$ and $w=w_0$ if $\beta\in\Phi^+$). Choose a point of $S$ with values in an algebraically closed field $k$, a nonzero $Y\in\g_\alpha\otimes k$, and put
\[
z=n_w\exp_\alpha(\varepsilon Y)B\in X\big(k[\varepsilon]\big),\qquad\varepsilon^2=0 .
\]
In the coordinates of \ref{ia-charts-2}, $z$ lies in $C_w$, with coordinate $\varepsilon Y$ on the factor of weight $\beta\in N$ and $0$ elsewhere; so $z\in C_w^N\subseteq X^N$. Suppose $z\in X^L(k[\varepsilon])$. Since $\Spec k[\varepsilon]$ has one point, (i) shows that $z\in C_v^L$ for some $v$; the reduction of $z$ is $n_wB$, so $v=w$ by \ref{ia-charts-3}. But the coordinate of $z$ of weight $\beta\notin L$ is nonzero, so $z\notin C_w^L$, a contradiction. Hence $X^N\neq X^L$.

(iii) By (ii), the action is mono-join-dense by $\Phi$; apply Subsection~\ref{ia-sec:mjd}.

(iv) As $\Phi$ is reduced, $\NN\alpha\cap\Phi=\{\alpha\}$ is stable, so $\NN\alpha$ is pure, and by (iii) a pure magnet strictly contained in $\NN\alpha$ contains no root, hence is $0$; so $\NN\alpha$ is join-irreducible. If $N$ is pure, then $N=\sum_{\alpha\in N\cap\Phi}\NN\alpha$ by (iii); if moreover $N$ is join-irreducible, one of these terms is $N$.
\end{proof}

For $G=\mathrm{SL}_2$, so that $X=\PP^1_S$, with $\Phi=\{\alpha,-\alpha\}$, $\Phi^+=\{\alpha\}$ and $W=\{1,s\}$, Theorem~\ref{ia-thm:GB}(i) gives $C_1^N=U_{N\cap\{-\alpha\}}B$ and $C_s^N=U_{N\cap\{\alpha\}}\,n_sB$. As the sections $B$ and $n_sB$ do not meet $C_s$ and $C_1$ respectively \ref{ia-charts-3}, the subfunctor $X^N$ of $X$ is
\[
\{B\}\sqcup\{n_sB\},\qquad\{B\}\sqcup U_\alpha n_sB,\qquad U_{-\alpha}B\sqcup\{n_sB\},\qquad X,
\]
according as $N\cap\Phi$ is $\emptyset$, $\{\alpha\}$, $\{-\alpha\}$ or $\Phi$. The pure magnets are $0,\NN\alpha,-\NN\alpha,\ZZ\alpha$.

\subsection{\texorpdfstring{$G/P$}{G/P}}\label{ia-ss:GP}

Let $\Delta$ be the basis of $\Phi$ contained in $\Phi^+$, $I\subseteq\Delta$, $\Phi_I=\Phi\cap\ZZ I$ and $P=P_I\supseteq B$ the parabolic subgroup of roots $\Phi^+\cup\Phi_I$. In the rest of this section the base is a field $k$. The quotient $G/P$ is smooth and projective [XXVI, Cor.~3.5, Cor.~3.6]. A root which is the sum of two roots of $\Phi^-\setminus\Phi_I$ is negative and has a nonzero coefficient on $\Delta\setminus I$, so $\Phi^-\setminus\Phi_I$ is closed. For $w\in W$ let $C_w^P\subseteq G/P$ be the image of the morphism $\varphi_w^P\colon U_{\Phi^-\setminus\Phi_I}\to G/P$, $u\mapsto n_wuP$.

\begin{theorem}[The poset of pure magnets of $G/P$]\label{ia-thm:GP}
\begin{enumerate}
\item $\varphi_w^P$ is an open immersion, $C_w^P$ is $T$-stable, and $\varphi_w^P$ identifies $C_w^P$ with the vector bundle $\prod_{\alpha\in\Phi^-\setminus\Phi_I}\W(\g_\alpha)$, on which $T$ acts linearly, the factor $\W(\g_\alpha)$ with weight $w(\alpha)$; the $C_w^P$, $w\in W$, cover $G/P$. For a magnet $N$, let $C_w^{P,N}$ be the attractor of $N$ for the action of $T$ on $C_w^P$. Then $(G/P)^N$ is a scheme, the union of its open subschemes $C_w^{P,N}$, $w\in W$, and $C_w^{P,N}=U_{N\cap w(\Phi^-\setminus\Phi_I)}\,n_wP$; that is,
\[
(G/P)^N=\bigcup_{w\in W}U_{N\cap w(\Phi^-\setminus\Phi_I)}\,n_wP .
\]
In these coordinates, $C_w^{P,N}$ is the subbundle $\prod_{\alpha\in\Phi^-\setminus\Phi_I,\,w(\alpha)\in N}\W(\g_\alpha)$ of $C_w^P$, of rank $|N\cap w(\Phi^-\setminus\Phi_I)|$.
\item Let $\Phi_P$ be the union of the irreducible components of $\Phi$ not contained in $\Phi_I$. The action of $T$ on $G/P$ is mono-join-dense by $\Phi_P$: a magnet $N$ is pure if and only if $N=\mon{N\cap\Phi_P}$, and $N\mapsto N\cap\Phi_P$ is a bijection from pure magnets to stable subsets of $\Phi_P$. If $\Phi$ is irreducible and $P\neq G$, the pure magnets of $G/P$ are those of $G/B$.
\end{enumerate}
\end{theorem}

\begin{proof}
(i) Let $P^-$ be the parabolic subgroup of roots $\Phi^-\cup\Phi_I$ [XXVI, Prop.~1.4]. Its unipotent radical is $U_{\Phi^-\setminus\Phi_I}$, as $\Phi^-\setminus\Phi_I$ is the set of roots $\alpha$ of $P^-$ with $-\alpha$ not a root of $P^-$ [XXII, Lemma~5.11.3(i), (ii)], [XXVI, Prop.~1.6(i)]. As $P^-$ and $P$ are defined by opposite sets of roots, $u\mapsto uP$ is an open immersion $U_{\Phi^-\setminus\Phi_I}\to G/P$ [XXVI, Thm.~4.3.2(b), (vii)$\Rightarrow$(vi$'$)], hence so is its composite $\varphi_w^P$ with the translation by $n_w$. For $t\in T$ and $t'=n_w^{-1}tn_w\in T\subseteq P$, $tn_wuP=n_w(t'ut'^{-1})P$; so $C_w^P$ is $T$-stable, and $\varphi_w^P$ is equivariant for the action $t\cdot u=t'ut'^{-1}$ on $U_{\Phi^-\setminus\Phi_I}$. The product of the $\exp_\alpha$ is an isomorphism $\prod_{\alpha\in\Phi^-\setminus\Phi_I}\W(\g_\alpha)\to U_{\Phi^-\setminus\Phi_I}$ [XXII, Cor.~5.6.5], equivariant for conjugation, $T$ acting on $\g_\alpha$ by $\alpha$; for the action through $t\mapsto t'$ the factor $\W(\g_\alpha)$ has weight $w(\alpha)$, as in \ref{ia-charts-2}. Ordering $\Phi^-$ with the roots of $\Phi^-\setminus\Phi_I$ first, every $u\in U^-$ is a product $u'u''$ with $u'\in U_{\Phi^-\setminus\Phi_I}$ and $u''\in\prod_{\alpha\in\Phi^-\cap\Phi_I}U_\alpha\subseteq P$ [XXII, Cor.~5.6.5; Lemma~5.4.3]; so $n_wuP=\varphi_w^P(u')$, and $C_w^P$ is the image of $C_w$ under the surjection $G/B\to G/P$. Hence the $C_w^P$ cover $G/P$ by \ref{ia-charts-1}. The rest is the proof of Theorem~\ref{ia-thm:GB}(i), with $P$ and $\Phi^-\setminus\Phi_I$ in place of $B$ and $\Phi^-$: the $C_w^P$ form a strongly fixed-point-reflecting atlas \ref{a-atlas}, so the $C_w^{P,N}$ are open subschemes of $(G/P)^N$ which cover it \ref{a-zariski}; $C_w^{P,N}$ is the subbundle of the factors $\W(\g_\alpha)$ with $w(\alpha)\in N$ \ref{a-linear}, and its image under $\varphi_w^P$ is
\[
n_w\Big(\prod_{\alpha\in\Phi^-\setminus\Phi_I,\,w(\alpha)\in N}U_\alpha\Big)P=\Big(\prod_{\alpha\in\Phi^-\setminus\Phi_I,\,w(\alpha)\in N}n_wU_\alpha n_w^{-1}\Big)n_wP=U_{N\cap w(\Phi^-\setminus\Phi_I)}\,n_wP .
\]

(ii) Apply Theorem~\ref{ia-thm:B} with Proposition~\ref{ia-lem:F}. Over an algebraically closed field, a point $gP$ is fixed if and only if $g^{-1}Tg\subseteq P$, that is $g\in N_G(T)P$ by conjugacy of maximal tori of $P$; so the fixed points are the $n_wP$. The orbit map $G\to G/P$, $g\mapsto gn_wP$, is smooth and intertwines conjugation by $T$ with the action, so $T_{n_wP}(G/P)=\g/\operatorname{Ad}(n_w)\mathfrak p$, of weights $w(\Phi^-\setminus\Phi_I)$. Hence $\Omega=W\cdot(\Phi^-\setminus\Phi_I)=W\cdot(\Phi\setminus\Phi_I)$, the last equality because $\beta=s_\beta(-\beta)$. Let $\Psi$ be an irreducible component of $\Phi$. If $\Psi\subseteq\Phi_I$ then $\Psi\cap\Omega=\emptyset$. Otherwise let $\beta\in\Psi$ be dominant; if its support were not $\Delta\cap\Psi$, a simple root $\alpha\in\Psi$ outside the support and adjacent to it would satisfy $\langle\beta,\alpha^\vee\rangle<0$. So every dominant root of $\Psi$ has full support, hence lies outside $\Phi_I$, and every $W$-orbit in $\Psi$ contains a dominant root; thus $\Psi\subseteq\Omega$.
\end{proof}

\subsection{Closed stable subschemes of \texorpdfstring{$G/B$}{G/B}; Schubert varieties}\label{ia-ss:schubert}

\begin{theorem}[The poset of pure magnets of closed stable subschemes of $G/B$]\label{ia-thm:Z}
Let $Z\subseteq G/B$ be a closed $T$-stable subscheme. For every magnet $N$,
\[
Z^N=Z\cap(G/B)^N=\bigcup_{n_wB\in Z}Z\cap U_{N\cap w(\Phi^-)}\,n_wB .
\]
The action of $T$ on $Z$ is mono-join-dense by $\Omega_Z=\bigcup_{n_wB\in Z}\operatorname{wt}_Z(n_wB)\subseteq\Phi$, $\operatorname{wt}_Z(x)$ being the set of nonzero weights of $T_xZ$. A magnet is pure for $Z$ if and only if it is generated by the roots of $\Omega_Z$ it contains.
\end{theorem}

\begin{proof}
The weights $w(\Phi^-)$ of the coordinates of $C_w$ take positive values under some homomorphism $\ell\colon M\to\ZZ$, so $C_w$ satisfies the hypotheses of Proposition~\ref{ia-lem:pointed}; hence so does $Z\cap C_w$ when $n_wB\in Z$, and $Z\cap C_w=\emptyset$ otherwise, since the ideal of $Z\cap C_w$ is graded and a proper graded ideal of the coordinate ring $A$ of $C_w$ lies in $\m=\bigoplus_{m\neq0}A_m$, the ideal of $n_wB$, as in the proof of Proposition~\ref{ia-lem:F}. So the $Z\cap C_w$, $n_wB\in Z$, are stable open subschemes of $Z$, affine over $k$, which cover $Z$: they form a strongly fixed-point-reflecting atlas \ref{a-atlas}. By \cite[Lemma~3.26, p.~146]{AM}, $(Z\cap C_w)^N=Z\cap C_w^N$; hence $Z^N=\bigcup_{n_wB\in Z}Z\cap C_w^N=Z\cap(G/B)^N$ \ref{a-zariski}, and Theorem~\ref{ia-thm:GB}(i) gives the formula. Apply Theorem~\ref{ia-thm:A}.
\end{proof}

For the Schubert variety $X_w=\overline{Bn_wB/B}$, the fixed points are the $n_vB$, $v\leq w$. For $v\leq w$ and a reflection $s_\gamma$ with $s_\gamma v\leq w$, the $T$-stable curve joining $n_vB$ and $n_{s_\gamma v}B$ lies in $X_w$ (it is the closure of a root group orbit of the larger of the two points), with tangent weights $\gamma$ and $-\gamma$ at its two fixed points. Hence
\[
\Omega_{X_w}\supseteq \{\gamma\in\Phi:\ \exists\,v\leq w,\ s_\gamma v\leq w\},
\]
the labels of the edges of the Bruhat graph of $[e,w]$, a set stable under $\gamma\mapsto-\gamma$, with equality whenever the tangent spaces of $X_w$ at the fixed points are spanned by the tangent lines of the $T$-stable curves; this holds in type $A$, where the dimension of the tangent space of $X_w$ at $n_vB$ is the number of reflections $s_\gamma$ with $s_\gamma v\leq w$ \cite[Thm.~1, p.~365]{LS}. So, by Theorem~\ref{ia-thm:Z}, $X_w^N=\bigcup_{v\leq w}X_w\cap U_{N\cap v(\Phi^-)}\,n_vB$ for every magnet $N$, and in type $A$ a magnet is pure for $X_w$ if and only if it is generated by the roots $\gamma$ it contains such that $s_\gamma v\leq w$ for some $v\leq w$.

\subsection{Attractors as orbits: Bruhat decompositions for all closed sets of roots}\label{ia-ss:orbits}

Let $E\subseteq\Phi$ be stable; then $E$ is closed \cite[Lemma~15.20, p.~53]{Su}, and there is a smooth connected subgroup $H_E\subseteq G$ containing $T$ with $\operatorname{Lie}H_E=\operatorname{Lie}T\oplus\bigoplus_{\alpha\in E}\g_\alpha$ [XXII, Thm.~5.4.7]. Put $E_0=E\cap-E$, a closed root subsystem, so that $H_{E_0}$ is reductive [XXII, Prop.~5.10.1], and let $W_{E_0}$ be its Weyl group.

\begin{theorem}[Attractors of $G/B$ as orbits]\label{ia-thm:orbits}
Let $N$ be a magnet and $E=N\cap\Phi$. Then
\[
(G/B)^N=\bigsqcup_{w\in W_{E_0}\backslash W}H_E\,n_wB/B.
\]
The orbit of $n_wB$ is smooth of dimension $|E\cap w(\Phi^-)|$, and it is an affine space fibration over the flag variety $H_{E_0}n_wB/B$ of $H_{E_0}$.
\end{theorem}

\begin{proof}
Put $X=G/B$; replacing $N$ by $\mon{N\cap\Phi}$ does not change the attractor (Theorem~\ref{ia-thm:GB}(ii)), so we may assume $N$ finitely generated. If $g\colon\A(N)\to G$ is equivariant for conjugation and $x\colon\A(N)\to X$ is equivariant, so is $a\mapsto g(a)\cdot x(a)$; so the attractor $G^N_{\mathrm c}$ of the conjugation action acts on $X^N$. It contains $T$ and the root groups $U_\alpha$, $\alpha\in E$, on which $T$ acts linearly with weight $\alpha\in N$ \ref{a-linear}; hence it contains $H_E$, which they generate \cite[Prop.~15.8, p.~48, and the remark after Lemma~15.20, p.~53]{Su}. So the orbit $O_w=H_E\,n_wB/B$ lies in $X^N$. It is smooth and connected, of dimension $|E|-|E\cap w(\Phi^+)|=|E\cap w(\Phi^-)|$. By Theorem~\ref{ia-thm:GB}(i), $X^N$ is covered by its open subschemes $C_v^N=U_{E\cap v(\Phi^-)}n_vB\subseteq O_v$. Two orbits are equal or disjoint, so $O_w$ is the union of the $C_v^N$ with $O_v=O_w$, hence open in $X^N$, and $X^N$, which is smooth \cite[Cor.~11.2, p.~172]{AM}, \cite[Cor.~8.2, p.~28]{Su}, hence reduced, is the disjoint union of the open subschemes $O_w$. For $N$ a group, $E=E_0$ and $O_w$ is the flag variety of $H_{E_0}$, whose fixed points are the $n_{w'}B$, $w'\in W_{E_0}w$. In general $X^N\to X^{\units N}$ is an affine space fibration inducing a bijection on connected components \cite[Prop.~12.1, p.~178; Thm.~12.4, p.~179]{AM}, \cite[Prop.~9.3, p.~30; Thm.~9.5, Cor.~9.6, pp.~30--31]{Su}, the action being Zariski locally linearizable by \ref{ia-charts-2}, and $\units N\cap\Phi=E_0$. Since $\lambda_N(n_vB)=n_vB$ for $v\in W$ and $\lambda_N$ maps the connected set $O_w$ into the connected component $H_{E_0}n_wB/B$ of $X^{\units N}$, $n_{w'}B\in O_w$ implies $w'\in W_{E_0}w$; as $n_{w'}B\in H_{E_0}n_wB/B\subseteq O_w$ for $w'\in W_{E_0}w$, we get $O_w=O_{w'}$ if and only if $W_{E_0}w=W_{E_0}w'$. Finally the $O_w$, connected, open and closed in $X^N$, are its connected components; as $\lambda_N$ induces a bijection on connected components and maps $O_w$ into $H_{E_0}n_wB/B$, $O_w=\lambda_N^{-1}(H_{E_0}n_wB/B)$, and $O_w\to H_{E_0}n_wB/B$ is the restriction of the affine space fibration $\lambda_N$.
\end{proof}

For $E=\Phi^+$ this is the Bruhat decomposition; for $E=\Phi^+\cup\Phi_I$, the decomposition into orbits of the parabolic subgroup $P_I$.

\subsection{The closure order on the components of an attractor}\label{ia-ss:closureorder}

Let $J\subseteq\Delta$, $P=P_J$, $X=G/P$, $N$ a magnet, $E=N\cap\Phi$ and $E_0=E\cap-E$. For $w\in W$ let $C_w^P$ be the open subscheme of Theorem~\ref{ia-thm:GP}(i).

\begin{proposition}\label{ia-prop:orbitsGP}
$X^N=\bigsqcup_{w\in W_{E_0}\backslash W/W_J}H_E\,n_wP/P$. The orbit $O_w$ of $n_wP$ is smooth and connected, of dimension $|E\cap w(\Phi^-\setminus\Phi_J)|$; it is the connected component $\lambda_N^{-1}(H_{E_0}n_wP/P)$ of $X^N$, and $\lambda_N$ restricts to an affine space fibration $O_w\to H_{E_0}n_wP/P$.
\end{proposition}

\begin{proof}
The proof of Theorem~\ref{ia-thm:orbits} applies, with Theorem~\ref{ia-thm:GP}(i) in place of Theorem~\ref{ia-thm:GB}(i): $X^N$ is covered by the open subschemes $C_v^{P,N}=U_{N\cap v(\Phi^-\setminus\Phi_J)}\,n_vP\subseteq O_v$; the $T$-fixed points of the flag variety $H_{E_0}n_wP/P$ of $H_{E_0}$ are the $n_{w'}P$, $w'\in W_{E_0}wW_J$; and the tangent space of $O_w$ at $n_wP$ is $\operatorname{Lie}H_E/\operatorname{Lie}(H_E\cap n_wPn_w^{-1})$, of weights $E\cap w(\Phi^-\setminus\Phi_J)$.
\end{proof}

The images in $X$ of the components $O_w$ are disjoint, irreducible and locally closed, so $O_v\preceq O_w$ if $O_v\subseteq\overline{O_w}$ defines a partial order on $W_{E_0}\backslash W/W_J$, the \emph{closure order} of $X^N$. As $\overline{O_w}$ is $H_E$-stable, $O_v\preceq O_w$ if and only if $n_vP\in\overline{O_w}$.

\begin{theorem}\label{ia-thm:closureorder}
For $v,w\in W$, $n_vP\in\overline{O_w}$ if and only if $O_w$ meets $C_v^P$, that is, if and only if $H_E$ meets $n_vU_{\Phi^-\setminus\Phi_J}Pn_w^{-1}$.
\end{theorem}

\begin{proof}
Let $Z=\overline{O_w}$, with its reduced structure, a closed $T$-stable subscheme of $X$. The weights $v(\Phi^-\setminus\Phi_J)$ of the coordinates of $C_v^P$ take positive values under some homomorphism $M\to\ZZ$, so, as in the proof of Theorem~\ref{ia-thm:Z}, the ideal of $Z\cap C_v^P$ in the coordinate ring of $C_v^P$ is graded and, if proper, contained in the ideal of $n_vP$ (Proposition~\ref{ia-lem:pointed}); so $Z\cap C_v^P\neq\emptyset$ implies $n_vP\in Z$. Conversely, if $n_vP\in Z$, then $Z\cap C_v^P$ is a nonempty open subset of the irreducible space $Z$, so it meets the dense subset $O_w$. Finally $O_w\cap C_v^P\neq\emptyset$ means $hn_wP\in n_vU_{\Phi^-\setminus\Phi_J}P$ for some $h\in H_E$.
\end{proof}

\begin{corollary}\label{ia-cor:CL}
Let $I\subseteq\Delta$ and let $N$ be a magnet with $N\cap\Phi=\Phi^+\cup\Phi_I$, for instance the pure magnet $\mon{\Phi^+\cup\Phi_I}$. Then $H_E=P_I$, the components of $X^N$ are the $P_I$-orbits in $G/P_J$, and the closure order of $X^N$ is the Bruhat--Chevalley order on $W_I\backslash W/W_J$ (the order induced on minimal length double coset representatives), that is, the inclusion order of the closures of the diagonal $G$-orbits in $G/P_I\times G/P_J$ \cite[Lemma~2.1, \S2.3, p.~101]{CL}.
\end{corollary}

\begin{proof}
The group $H_{\Phi^+\cup\Phi_I}$ is generated by $B$ and the $U_\alpha$, $\alpha\in\Phi_I$, so it is $P_I$; apply Proposition~\ref{ia-prop:orbitsGP} and \cite[Lemma~2.1, \S2.3, p.~101]{CL}.
\end{proof}

So the posets of \cite[Thm.~1.1, p.~98; Fig.~1, p.~99]{CL}, for $\mathrm{SL}_n$ in complexity one, are closure orders of attractors of pure magnets of partial flag varieties.

\begin{corollary}\label{ia-cor:hall}
Let $G=\mathrm{GL}_n$, $T$ the diagonal torus, $B$ the upper triangular matrices, $n_w$ the permutation matrix with $n_we_j=e_{w(j)}$, $P$ the block upper triangular parabolic subgroup containing $B$, with blocks of sizes $n_1,\dots,n_{r+1}$, and $d_1<\dots<d_r$ the partial sums $d_l=n_1+\dots+n_l$, $d_r<n$. Then $n_vP\in\overline{O_w}$ if and only if, for every $d\in\{d_1,\dots,d_r\}$, there is a bijection $s\colon w(\{1,\dots,d\})\to v(\{1,\dots,d\})$ with $s(a)=a$ or $e_{s(a)}-e_a\in E$ for every $a$.
\end{corollary}

\begin{proof}
As $E$ is closed, $H_E$ is the group of invertible matrices $g$ with $g_{ij}=0$ unless $i=j$ or $e_i-e_j\in E$, and these coordinates $g_{ij}$ are algebraically independent on $H_E$. The chart $C_v^P$ is the locus where the minors with rows $v(\{1,\dots,d\})$ and columns $\{1,\dots,d\}$, $d\in\{d_1,\dots,d_r\}$, of a representative do not vanish. For $g\in H_E$, this minor of $gn_w$ is the minor of $g$ with rows $v(\{1,\dots,d\})$ and columns $w(\{1,\dots,d\})$; distinct bijections $s$ give distinct monomials, so it is not identically zero on $H_E$ if and only if $s$ exists. As $H_E$ is irreducible, these minors are simultaneously nonzero at some point when none is identically zero. Apply Theorem~\ref{ia-thm:closureorder}.
\end{proof}

For $E=\Phi^+$ and $P=B$ this is the tableau criterion for the Bruhat--Chevalley order. The closure order is not generated by the relations $s_\gamma w\preceq w$, $\gamma\in E\cap w(\Phi^-)$: for $n=4$, $P=B$, $E=\{e_2-e_1,e_2-e_3,e_4-e_1\}$, $w=(1,3,4,2)$ and $v=(2,4,3,1)$ in one-line notation, the bijections $1\mapsto2$; $1\mapsto4$, $3\mapsto2$; $1\mapsto2$, $3\mapsto3$, $4\mapsto4$ give $n_vB\in\overline{O_w}$, while no chain of such relations leads from $w$ to $v$.

\begin{proposition}\label{ia-prop:shape}
Let $P=B$.
\begin{enumerate}
\item If $E$ contains a positive system $u(\Phi^+)$, $u\in W$, the closure order of $X^N$ has a greatest and a least element.
\item If $\Phi$ has no irreducible component of type $E_8$, $F_4$ or $G_2$, the closure order of $X^N$ has a greatest element if and only if it has a least element, if and only if $E$ contains a positive system.
\end{enumerate}
\end{proposition}

\begin{proof}
(i) By Theorem~\ref{ia-thm:orbits}, the attractor of $\mon{u(\Phi^+)}\subseteq N$ is the disjoint union of the $uBu^{-1}$-orbits, so it maps bijectively onto $X$; as it is contained in $X^N$ and $X^N\to X$ is a monomorphism, $X^N\to X$ is bijective; as $X$ is irreducible, one component is dense. The group $H_E$ contains the Borel subgroup $uBu^{-1}$, so every nonempty closed $H_E$-stable subset of $X$ contains its fixed point $n_uB$, and the component of $n_uB$ is least.

(ii) \emph{Reduction.} Let $G'$ be the simply connected cover of the derived group $\mathcal D(G)$ of $G$, $\pi\colon G'\to G$ the composite morphism, $T'=\pi^{-1}(T)$, $B'=\pi^{-1}(B)$, $M'$ the character group of $T'$ and $r\colon M\to M'$ the restriction along $\pi|_{T'}$. Then $r$ maps $\Phi$ bijectively onto the root system $\Phi'$ of $(G',T')$, it is injective on $\ZZ\Phi$ and compatible with the Weyl groups, so $W'=W$; the central isogeny $G'\to\mathcal D(G)$ has radicial exponents $1$ [XXII, Prop.~4.2.10], so $\pi$ maps each root group $U'_{r(\alpha)}$ isomorphically onto $U_\alpha$ [XXII, Prop.~4.2.3(i)]. The morphism $G'/B'\to G/B$ induced by $\pi$ is an isomorphism (both are the scheme of Borel subgroups of $\mathcal D(G)$), equivariant for $T'\to T$, and maps $n'_wB'$ to $n_wB$. Put $E'=r(E)$; as $r$ is additive and injective on $\ZZ\Phi$, $E'$ is stable, $E'_0=r(E_0)$, and $E$ contains a positive system of $\Phi$ if and only if $E'$ contains one of $\Phi'$. As $T$ normalizes the subgroup generated by the $U_\gamma$, $\gamma\in E$, and fixes $n_wB$, the orbit $O_w=H_E\,n_wB/B$ is the orbit of $n_wB$ under this subgroup. So the isomorphism $G'/B'\to G/B$ maps the orbit $O'_w=H'_{E'}n'_wB'/B'$ onto $O_w$, and $\overline{O'_w}$ onto $\overline{O_w}$, for every $w\in W$: through $W_{E_0}\backslash W=W_{E'_0}\backslash W'$ (Theorem~\ref{ia-thm:orbits}), the closure order of $X^N$ is that of $(G'/B')^{\mon{E'}}$. The statement depends only on this order and on $E$, and $\Phi'$ has the same types as $\Phi$; so we may replace $(G,T,N)$ by $(G',T',\mon{E'})$, and assume that $G$ is semisimple and simply connected. Then the fundamental weights lie in $M$.

Under the assumption on $\Phi$, for every root $\delta$ the coroot $\delta^\vee$ has a coefficient $1$ on some simple coroot $\alpha_i^\vee$, as one checks in each type; then $\langle\varpi_i,\delta^\vee\rangle=\pm1$ for the fundamental weight $\varpi_i$. Let $V$ be the Weyl module of highest weight $\varpi_i$ and $v_\mu\in V$ a generator of the weight space of an extremal weight $\mu\in W\varpi_i$, which has rank one; the morphism $G/B\to\PP(V)$, $gB\mapsto[gv_{\varpi_i}]$, maps $n_uB$ to $[v_{u\varpi_i}]$. The group $H_E$ is generated by $T$ and the $U_\gamma$, $\gamma\in E$, and $U_\gamma$ maps a weight vector of weight $\nu$ into the sum of the weight spaces of weights $\nu+\NN\gamma$; so $H_E\,v_{w\varpi_i}$ lies in the sum of the weight spaces of weights $w\varpi_i+\NN E$. If $n_vB\in\overline{O_w}$, the coordinate of weight $v\varpi_i$, which does not vanish at $[v_{v\varpi_i}]$, does not vanish identically on $H_E[v_{w\varpi_i}]$, so $v\varpi_i-w\varpi_i\in\NN E$.

Let $O_w$ be greatest and $\beta\in w(\Phi^-)$; choose $i$ as above for $\delta=-w^{-1}(\beta)$, and $v=s_\beta w$. Then $v\varpi_i-w\varpi_i=-\langle w\varpi_i,\beta^\vee\rangle\beta=\langle\varpi_i,\delta^\vee\rangle\beta=\beta$, so $\beta\in\NN E\cap\Phi=E$, $E$ being stable. Hence $w(\Phi^-)\subseteq E$. If $O_v$ is least and $\beta\in v(\Phi^+)$, the same argument with $w=s_\beta v$ and $\delta=v^{-1}(\beta)$ gives $\beta\in E$, so $v(\Phi^+)\subseteq E$. Apply (i).
\end{proof}

Let $\Psi=\ZZ E\cap\Phi$, a closed subsystem with $\Psi=-\Psi$, so that $H_\Psi$ is reductive with maximal torus $T$ and Weyl group $W_\Psi$. For $w\in W$ let $F_w=H_\Psi n_wB/B$, the flag variety of $H_\Psi$ for its Borel subgroup $H_\Psi\cap n_wBn_w^{-1}$, with the action of $T$.

\begin{theorem}\label{ia-thm:pieces}
Let $P=B$.
\begin{enumerate}
\item $X^N$ is the disjoint union of the attractors $F_w^N$ of $N$ for the action of $T$ on $F_w$, $w\in W_\Psi\backslash W$, and $F_w^N=F_w\cap X^N$. The closure order of $X^N$ is the disjoint union of the closure orders of the $F_w^N$ (defined as for $X^N$): no component of $F_v^N$ is comparable with a component of $F_w^N$ if $W_\Psi v\neq W_\Psi w$.
\item If $\Psi$ has no irreducible component of type $E_8$, $F_4$ or $G_2$, the closure order of $F_w^N$ has a greatest element if and only if it has a least element, if and only if $E$ contains a positive system of $\Psi$; it is then the Bruhat--Chevalley order on $W_{E_0}\backslash W_\Psi$ for the positive system $\Psi\cap w(\Phi^+)$, up to the isomorphism given by $u\in W_\Psi$ with $E\supseteq u(\Psi\cap w(\Phi^+))$.
\end{enumerate}
\end{theorem}

\begin{proof}
(i) The pure magnet $\mon E$ has the attractor $X^N$ (Theorem~\ref{ia-thm:GB}(ii)) and is contained in the group $\ZZ E$, so $X^N\subseteq X^{\ZZ E}$. By Theorem~\ref{ia-thm:orbits} for the group $\ZZ E$, with $\ZZ E\cap\Phi=\Psi$, $X^{\ZZ E}$ is the disjoint union of the closed subschemes $F_w$, $w\in W_\Psi\backslash W$; each component $O_v$ of $X^N$ is connected, so it lies in one $F_w$, and so does $\overline{O_v}$. Finally $F_w^N=F_w\cap X^N$ by Theorem~\ref{ia-thm:Z}.

(ii) Apply Proposition~\ref{ia-prop:shape} to $H_\Psi$ acting on $F_w$ by left translation, with the magnet $N$ and the restriction of the action to $T$; the roots of $H_\Psi$ are $\Psi$, and $E\subseteq\Psi$. If $E\supseteq u(\Psi\cap w(\Phi^+))$, then $H_E$ is a parabolic subgroup of $H_\Psi$ containing the Borel subgroup $n_u(H_\Psi\cap n_wBn_w^{-1})n_u^{-1}$, and Corollary~\ref{ia-cor:CL} for $H_\Psi$ gives the last assertion.
\end{proof}

So the closure order of $X^N$ splits along the components of $X^{\ZZ E}$, and, when $\Psi$ has no irreducible component of type $E_8$, $F_4$ or $G_2$, the pieces with a greatest element are the parabolic ones, as in Corollary~\ref{ia-cor:CL}.

Let $P=B$ and $Y=\bigcup_w\overline{O_w}=\overline{X^N}$. A connected component of the closure order of $X^N$ is the set of components of $X^N$ contained in a connected component of $Y$: if $\overline{O_v}\cap\overline{O_w}\neq\emptyset$, this closed $T$-stable set contains a fixed point $n_uB$, and $O_u\preceq O_v$, $O_u\preceq O_w$. For $x,y\in W$ write $x\sim y$ if $n_xB$ and $n_yB$ lie in the same connected component of $Y$.

\begin{theorem}\label{ia-thm:connected}
\begin{enumerate}
\item If $\operatorname{char}k\neq2$, the closure order of each $F_w^N$ is connected: the connected components of the closure order of $X^N$ are indexed by $W_\Psi\backslash W$.
\item If $\operatorname{char}k=2$, $G=\mathrm{Sp}_6$ and $E=\{e_2+e_3,e_1+e_3,e_1+e_2\}$, then $\Psi=\Phi$ and the closure order of $X^N$ has two connected components.
\end{enumerate}
\end{theorem}

\begin{lemma}\label{ia-lem:curves}
Let $v,w\in W$.
\begin{enumerate}
\item For $\gamma\in E$, $v\sim s_\gamma v$.
\item Let $\beta$ be a simple root of the positive system $v(\Phi^-)$. If $O_v\preceq O_w$ and $O_{s_\beta v}\preceq O_w$, then the $T$-stable curve joining $n_vB$ and $n_{s_\beta v}B$ lies in $\overline{O_w}$; in particular $v\sim s_\beta v$.
\end{enumerate}
\end{lemma}

\begin{proof}
(i) Up to exchanging $v$ and $s_\gamma v$, $U_\gamma$ moves $n_vB$, and the closure of $U_\gamma n_vB\subseteq O_v$ contains $n_{s_\gamma v}B$.
(ii) By the reduction at the beginning of the proof of Proposition~\ref{ia-prop:shape}(ii), which maps the closures $\overline{O'_w}$ onto the $\overline{O_w}$ and the $T'$-stable curves onto the $T$-stable curves, we may assume that $G$ is semisimple and simply connected. Let $x_\delta$, $\delta\in v(\Phi^-)$, be the coordinates of $C_v^B=n_vU_{\Phi^-}B$, and $\varpi=\varpi_i$, where $v^{-1}(\beta)=-\alpha_i$, so that $\langle v\varpi,\beta^\vee\rangle=-1$ and $s_\beta v\varpi-v\varpi=\beta$. On $C_v^B$ the ratio of the extremal weight coordinates of weights $s_\beta v\varpi$ and $v\varpi$ has weight $\beta$; as $\beta$ is simple in $v(\Phi^-)$ its only monomial is $x_\beta$, with coefficient $\pm1$. By Theorem~\ref{ia-thm:closureorder}, $O_w\cap C_v^B$ is dense in the irreducible $O_w$, and the coordinate of weight $s_\beta v\varpi$ does not vanish identically on $O_w$; so $x_\beta$ does not vanish identically on $\overline{O_w}\cap C_v^B$. Let $\xi\colon M\to\ZZ$ vanish on $\beta$ and be positive on $v(\Phi^-)\setminus\{\beta\}$, and $Q=\{m\in M:\xi(m)\geq0\}$, a magnet with $\units Q=\ker\xi$. The coordinates of $C_v^B$ have weights in $Q$, so $(C_v^B)^Q=C_v^B$ and the limit map $\lambda_Q$ is the projection onto the $x_\beta$-axis \ref{a-linear}. The closed $T$-stable subscheme $Z=\overline{O_w}\cap C_v^B$ satisfies $Z^Q=Z\cap(C_v^B)^Q=Z$ \cite[Lemma~3.26, p.~146]{AM}, so $\lambda_Q(Z)\subseteq Z$. As $x_\beta$ does not vanish identically on $Z$, is preserved by $\lambda_Q$, and $Z$ is $T$-stable, $\lambda_Q(Z)$ contains the points of the $x_\beta$-axis with $x_\beta\neq0$; so the $x_\beta$-axis, whose closure is the $T$-stable curve joining $n_vB$ and $n_{s_\beta v}B$, lies in $\overline{O_w}$.
\end{proof}

Let $W_E\subseteq W_\Psi$ be the subgroup generated by the $s_\gamma$, $\gamma\in E$, and $R=W_E(E)$, a reflection subsystem of $\Psi$ with $\ZZ R=\ZZ\Psi$.

\begin{lemma}\label{ia-lem:oddcycle}
Assume $\Psi$ irreducible and $R\neq\Psi$. Then $\Psi$ is of type $C_n$ ($n\geq3$) or $F_4$, and $E$ contains a set $C$ such that $\Psi_C=\ZZ C\cap\Phi$ is of type $C_m$, $m\geq3$ odd, $C=\{e_1+e_2,e_2+e_3,\dots,e_m+e_1\}$ in the usual coordinates of $\Psi_C$, and $W_\Psi$ is generated by $W_E$ and $W_{\Psi_C}$.
\end{lemma}

\begin{proof}
If $R$ is closed, then $R=\Psi$. Indeed, let $\Delta_R$ be a basis of $R$; $W_R$ preserves $\Psi\setminus R\subseteq\ZZ R$, and the dominant chamber of $R$ lies in $\QQ_{\geq0}\Delta_R$, so if $\Psi\setminus R$ is not empty it meets $\NN\Delta_R$. Take $\theta=\sum_ic_i\rho_i$ in $(\Psi\setminus R)\cap\NN\Delta_R$ with $\sum_ic_i$ minimal. As $(\theta,\theta)=\sum_ic_i(\theta,\rho_i)>0$, some $\rho_i$ has $c_i>0$ and $(\theta,\rho_i)>0$, so $\theta-\rho_i\in\Phi\cap\ZZ E=\Psi$; it is not in $R$, since $R$ is closed and $\theta\notin R$, and it lies in $\NN\Delta_R$ with a smaller sum of coefficients: a contradiction. If $\Psi$ is simply laced, $\alpha+\beta\in\Phi$ forces $\langle\alpha,\beta^\vee\rangle=-1$, so $\alpha+\beta=s_\beta\alpha$, and $R$ is closed.

So $\Psi$ is of type $B_n$, $C_n$, $F_4$ or $G_2$; we use stability: if $\alpha,\beta\in E$ and $\alpha+\beta\in\Phi$, then $\alpha+\beta\in E$. For $G_2$, a short and a long root at angle $\pi/6$ or $5\pi/6$ generate $W(G_2)$ by reflections, while the long roots, and two orthogonal roots, span sublattices of index $3$ and $2$; so $E$ consists of short roots, and two short roots of $E$ at angle $\pi/3$ add up to a long root, and at angle $2\pi/3$ to a short root at angle $\pi/3$ from one of them: impossible. For $B_n$ and $C_n$, let $\Gamma$ be the graph on $\{1,\dots,n\}$ with an edge $\{i,j\}$ for each root $\pm e_i\pm e_j$ of $E$. If $\Gamma$ were disconnected, $\ZZ E$ would lie in the sum of the lattices of the roots supported on the components, which misses some $e_i\pm e_j$; so $\Gamma$ is connected, and the reflections in its edges, together with one sign change, generate $W_\Psi$. For $B_n$, $\ZZ E$ is not in the even-sum lattice, so $E$ contains some $\pm e_i$, and $s_{e_i}\in W_E$: impossible. For $C_n$, $E$ contains no $\pm2e_i$ for the same reason, so $E$ consists of short roots; view $E$ as a signed graph on $\Gamma$. As $2e_1\in\ZZ E$, some cycle is unbalanced; let $C$ be a shortest one. Two roots of $E$ on the same pair, of opposite types, add up to some $\pm2e_j$, so $C$ has length $m\geq3$. If two consecutive roots of $C$ have opposite signs at their common index, their sum is a root of $E$ on a chord (for $m=3$, on the pair of the third edge), and one of the two shorter cycles so formed (for $m=3$, the cycle of length $2$ made of this sum and the third edge) is unbalanced. So, after sign changes, $C$ is as stated, $m$ is odd, and $W_{\Psi_C}$ contains the sign change $s_{2e_1}$. For $F_4$, with short roots of norm $1$, two orthogonal short roots add up to a long root, so $E$ is not contained in the short roots: otherwise four independent roots of $E$ would have a positive definite Gram matrix $I+\frac12S$, $S$ symmetric with off-diagonal entries $\pm1$, whose determinant is then $5/16$, while it must be $\frac14$ times a square, $\frac14$ being the determinant of $\ZZ\Phi$. Hence $R$ is of type $C_4$, the only other proper reflection subsystem of $F_4$ with lattice $\ZZ\Phi$ being the short roots (a direct check on the $48$ roots), and, in its coordinates, $\Phi=R\sqcup\{(\pm1,\pm1,\pm1,\pm1)\}$. Two short roots of $E$ with disjoint supports would add up to a root not in $R$; as $(1,1,1,1)\in\ZZ E$, the supports cover the four indices, so they form a star at an index $c$, with leaves $l_1,l_2,l_3$, and the signs at $c$ agree. These three roots form $C$ with $m=3$, and the long root $r_1+r_2-r_3\in\Psi_C$ is not in $R$; as $[W(F_4):W(C_4)]=3$, $W_E$ and $W_{\Psi_C}$ generate $W_\Psi$.
\end{proof}

\begin{lemma}\label{ia-lem:bridge}
Assume $\operatorname{char}k\neq2$, and let $C\subseteq E$ be as in Lemma~\ref{ia-lem:oddcycle}. Then $x\sim yx$ for all $x\in W$ and $y\in W_{\Psi_C}$.
\end{lemma}

\begin{proof}
As $H_C\subseteq H_E$, it suffices to prove the claim with $E$ replaced by the stable set $C$, inside the flag variety $H_{\Psi_C}n_xB/B$ of $H_{\Psi_C}$. The claim concerns only the coset $W_{\Psi_C}x$: if it holds for one element of the coset, it holds for all. As $y$ runs over $W_{\Psi_C}$, the groups $H_{\Psi_C}\cap n_{yx}Bn_{yx}^{-1}$ run over all Borel subgroups of $H_{\Psi_C}$ containing $T$. So we may choose $x$ in its coset with $\Psi_C\cap x(\Phi^+)$ the standard positive system of $\Psi_C$, in coordinates where $C=\{e_1+e_2,\dots,e_m+e_1\}$. The orbits of $H_C$ through the $T$-fixed points are orbits of the group generated by the $U_\gamma$, $\gamma\in C$, so, as in the reduction in the proof of Proposition~\ref{ia-prop:shape}(ii), we may replace $H_{\Psi_C}$ by $\mathrm{Sp}_{2m}$, the simply connected cover of its derived group, with its standard Borel subgroup, and $x$ by $1$. Let $e_i,f_i$ be a symplectic basis. Then $U_C=\{1+N\}$, where $N$ maps $f_j$ to $\sum_ib_{ij}e_i$ and $(b_{ij})$ is the generic symmetric matrix supported on the cycle $C$. Let $w$ map $e_t$ to $\pm f_{\pi(t)}$, $\pi=(2,1,4,3,\dots,m-1,m-2,m)$ in one-line notation. The extremal weight coordinates of $(1+N)n_wB$ on the chart $C_1^B$ are $\pm\det(b_{ij})_{i\leq k,\,j\in\pi\{1,\dots,k\}}$, $1\leq k\leq m$: for $k<m$ a path with a unique perfect matching, so $\pm\prod b$; for $k=m$ the two rotations of the odd cycle, so $2\prod b$. For $s_{2e_m}$ only the coordinate $k=m$ changes, and it is the determinant of the even path $1,\dots,m-1$, so $\pm\prod b$. As $2\neq0$ in $k$, $O_1\preceq O_w$ and $O_{s_{2e_m}}\preceq O_w$ (Theorem~\ref{ia-thm:closureorder}), so $1\sim s_{2e_m}$ by Lemma~\ref{ia-lem:curves}(ii). The reflections in $C$ generate $W(D_m)$, of index $2$ in $W(C_m)$, so Lemma~\ref{ia-lem:curves}(i) concludes.
\end{proof}

\begin{proof}[Proof of Theorem~\ref{ia-thm:connected}]
(i) By Theorem~\ref{ia-thm:pieces}(i), it suffices to show $x\sim yx$ for $x\in W$, $y\in W_\Psi$. Write $\Psi=\bigsqcup\Psi_i$ with $\Psi_i$ irreducible; $E_i=E\cap\Psi_i$ is stable, $\ZZ E_i\cap\Phi=\Psi_i$, and $W_\Psi=\prod W_{\Psi_i}$. By Lemma~\ref{ia-lem:curves}(i), $x\sim yx$ for $y\in W_{E_i}$; if $W_{E_i}\neq W_{\Psi_i}$, then $W_{E_i}(E_i)\neq\Psi_i$, and Lemmas~\ref{ia-lem:oddcycle} and~\ref{ia-lem:bridge}, applied to $E_i$ in place of $E$ (with $H_{E_i}\subseteq H_E$), give $x\sim yx$ for $y\in W_{\Psi_C}$, and $W_{E_i}$ and $W_{\Psi_C}$ generate $W_{\Psi_i}$.

(ii) In characteristic $2$ the structure constant of two orthogonal short roots of $C_3$, whose sum is a long root, is $\pm2=0$, so their root groups commute. Hence $T$ and the short root groups generate a reductive subgroup $H_D\supseteq H_E$ of type $D_3$ (the special orthogonal group of a quadratic form whose polar form is the symplectic form). Its orbits through the fixed points are closed, and there are two of them, one for each coset of $W(D_3)$ in $W$; $Y$ lies in their disjoint union and meets both. The reflections $s_\gamma$, $\gamma\in E$, generate $W(D_3)$, so each of the two parts of $Y$ is connected by Lemma~\ref{ia-lem:curves}(i).
\end{proof}

\subsection{Fixed loci of \texorpdfstring{$\mu_q$}{mu\_q}}\label{ia-ss:mup}

Let $q$ be a prime, $\psi\colon M\to\ZZ/q$ a surjection, $\mu_q\cong\D(M/\ker\psi)\subseteq T$ the corresponding subgroup, and $\Phi_\psi=\Phi\cap\ker\psi$, a closed root subsystem, with group $H_\psi=H_{\Phi_\psi}$ and Weyl group $W_\psi$.

\begin{theorem}\label{ia-thm:mup}
In every characteristic, the fixed locus of $\mu_q$ on $G/B$ is
\[
(G/B)^{\mu_q}=\bigsqcup_{w\in W_\psi\backslash W}H_\psi\,n_wB/B,
\]
$|W|/|W_\psi|$ copies of the flag variety of $H_\psi$. In characteristic $q$ the group $\mu_q$ is infinitesimal and this fixed locus is still smooth.
\end{theorem}

\begin{proof}
Apply Theorem~\ref{ia-thm:orbits} to $N=\ker\psi$, whose attractor is the fixed locus of $\D(M/\ker\psi)=\mu_q$ \ref{a-subgroup}.
\end{proof}

\section{Reductive group and its Lie algebra}\label{ia-sec:groups}

In Sections~\ref{ia-sec:groups}--\ref{ia-ss:wonderful} $k$ is algebraically closed, except in Subsection~\ref{ia-ss:lie}, which is over a nonempty base scheme $S$.

\subsection{\texorpdfstring{$G$}{G} under conjugation}\label{ia-ss:conj}

Subsection~\ref{ia-ss:TT} and Sections~\ref{ia-ss:monoid}--\ref{ia-ss:wonderful} use the following notation and facts on the conjugation action, from \cite[\S15]{Su}. Let $G\neq1$ be a connected reductive group, $T=\D(M)\subseteq G$ a maximal torus, $\Phi$ the roots, $W$ the Weyl group, $n_w$ a representative of $w$; the \emph{Weyl magnets} are the subgroups $(1-w)M$, $w\in W$; for the conjugation action, $G^P_{\mathrm c}$ denotes the attractor of a magnet $P\subseteq M$ (here $P$ denotes a magnet, not a parabolic subgroup), $W_P=\{w:(1-w)M\subseteq P\}$, and
\[
G^P_{\mathrm c}(k)=\bigcup_{v\in W_P}H_{P\cap\Phi}(k)\,n_v,\qquad E_{\mathrm c}(P)=\mon{P\cap\Phi}+\sum_{v\in W_P}(1-v)M
\]
\cite[Thm.~15.12(ii), Thm.~15.13, p.~49]{Su}, where, for a stable set $R\subseteq\Phi$ (closed by \cite[Lemma~15.20, p.~53]{Su}), $H_R$ is the subgroup of Subsection~\ref{ia-ss:orbits}, generated by $T$ and the root groups $U_\alpha$, $\alpha\in R$; it agrees with the identity component of $G^{\mon R}_{\mathrm c}$ used in \cite{Su}, by \cite[Prop.~15.8, p.~48; Thm.~15.12(i), p.~49]{Su} and the remark after \cite[Lemma~15.20, p.~53]{Su}. The $\NN\alpha$, $\alpha\in\Phi$, are the nonzero pure magnets generated by one element \cite[Cor.~15.15, p.~50]{Su}.

\subsection{\texorpdfstring{$G$ under $T\times T$}{G under T x T}}\label{ia-ss:TT}

Let $T\times T=\D(M\times M)$ act on $G$ by $(t,s)\cdot g=tgs^{-1}$. For $w\in W$ let
\[
\delta_w\colon M\times M\to M,\quad(\chi_1,\chi_2)\mapsto\chi_1+w\chi_2,\qquad\Gamma_w=\ker\delta_w=\{(w\chi,-\chi):\chi\in M\}.
\]
So $\delta_w$ is the restriction of characters to the subtorus $T_w=\{(t,n_w^{-1}tn_w)\}$, the stabilizer of $n_w$.

\begin{theorem}[The poset of pure magnets of $G$ under $T\times T$]\label{ia-thm:TT}
\begin{enumerate}
\item For a magnet $N\subseteq M\times M$: if $N$ contains no $\Gamma_w$ then $G^N=\emptyset$; if $N\supseteq\Gamma_w$ then
\[
G^N=G^{\delta_w(N)}_{\mathrm c}\cdot n_w,\qquad G^N(k)=\bigcup_{v\in W_{\delta_w(N)}}H_{\delta_w(N)\cap\Phi}(k)\,n_{vw} .
\]
In particular $G^{\Gamma_w}=Tn_w$, and $N_G(T)=\bigsqcup_wG^{\Gamma_w}$.
\item If $G^N=\emptyset$ then $E(N)=0$. If $N\supseteq\Gamma_w$ then
\[
E(N)=\delta_w^{-1}\big(E_{\mathrm c}(\delta_w(N))\big)=\Gamma_w+\sum_{\alpha\in\delta_w(N)\cap\Phi}\NN(\alpha,0)+\sum_{v\in W_{\delta_w(N)}}\Gamma_{vw}.
\]
In particular the nonzero pure magnets are the $\delta_w^{-1}(P)$, $w\in W$, $P$ a pure magnet of the conjugation action; $\delta_w^{-1}(P)=\delta_{w'}^{-1}(P')$ if and only if $P=P'$ and $w'w^{-1}\in W_P$.
\item The family $\{\Gamma_w\}_{w\in W}\cup\{\Gamma_w+\NN(\alpha,0)\}_{w\in W,\alpha\in\Phi}$ is join-dense, and it is the set of join-irreducible pure magnets; there are $|W|(1+|\Phi|)$ of them.
\item For $v,w\in W$, $\Gamma_w+\Gamma_{vw}=\delta_w^{-1}\big((1-v)M\big)$: the Weyl magnets of the conjugation action are the images under $\delta_w$ of the sums $\Gamma_w+\Gamma_{vw}$. The $\Gamma_w$ are the minimal nonzero pure magnets.
\end{enumerate}
\end{theorem}

\begin{proof}
(i) Let $g\in G^N(k)$ and let $y$ be in the closed orbit of the closure of the orbit of $g$; then $Z_y=\units{\Sigma(g)}\subseteq N$ (Proposition~\ref{ia-rem:orbit}). The stabilizer of $y$ is $\{(t,y^{-1}ty):t\in D\}$, $D=T\cap yTy^{-1}$. The tori $T$ and $yTy^{-1}$ are maximal tori of $Z_G(D)^\circ$, so $cyTy^{-1}c^{-1}=T$ for some $c\in Z_G(D)^\circ$; then $n=cy$ normalizes $T$ and $n^{-1}tn=y^{-1}ty$ for $t\in D$. So the stabilizer of $y$ lies in $T_w$, $w$ the class of $n$, and $Z_y\supseteq\Gamma_w$. If $N\supseteq\Gamma_w$ then $N=\delta_w^{-1}(\delta_w(N))$, and $G^N$ is the attractor of $\delta_w(N)$ for the action of $T_w\cong T$ \cite[Prop.~3.31, p.~147]{AM}, \cite[Prop.~5.9, pp.~14--15]{Su}; right translation by $n_w^{-1}$ is an isomorphism from $G$ with the action of $T_w$ to $G$ with the conjugation action of $T$. The formula for $G^N(k)$ follows from that for $G^P_{\mathrm c}(k)$, as $n_vn_w\in Tn_{vw}$ and $T\subseteq H_{P\cap\Phi}$.

(ii) If $G^N=\emptyset$, then $G^0=G^N$ by (i), as the $\Gamma_w\cong M$ are nonzero; so $E(N)=0$. Let $N\supseteq\Gamma_w$. If $G^L=G^N$, then $n_w\in G^L$ and $\Gamma_w=\Sigma(n_w)\subseteq L$; by (i), $G^L=G^N$ if and only if $\delta_w(L)$ and $\delta_w(N)$ have the same conjugation attractor. As $\delta_w^{-1}$ is an inclusion-preserving bijection from the magnets of $M$ onto the magnets containing $\Gamma_w$, $E(N)=\delta_w^{-1}(E_{\mathrm c}(\delta_w(N)))$. The second expression follows from the formula for $E_{\mathrm c}$, as $\delta_w$ is surjective with kernel $\Gamma_w$, $\delta_w(\alpha,0)=\alpha$ and $\delta_w(\Gamma_{vw})=(1-v)M$. So, for $N\supseteq\Gamma_w$, $N$ is pure if and only if $\delta_w(N)$ is; and a nonzero pure magnet $N$ has $G^N\neq\emptyset$, as $E(N)\neq0$, hence contains some $\Gamma_w$ by (i). If $N=\delta_w^{-1}(P)$ contains $\Gamma_{w'}$, then $P\supseteq\delta_w(\Gamma_{w'})=(1-w'w^{-1})M$ and $\delta_{w'}(N)=P+(1-w'w^{-1})M=P$. Conversely, if $w'w^{-1}\in W_P$, then $\delta_w(\Gamma_{w'})=(1-w'w^{-1})M\subseteq P$, so $\delta_w^{-1}(P)\supseteq\Gamma_{w'}$ and $\delta_w^{-1}(P)=\delta_{w'}^{-1}(P)$.

(iii) By (ii), every nonzero pure magnet $N$ is, for some $w$ and $P=\delta_w(N)$, $\Gamma_w+\sum_{\alpha\in P\cap\Phi}\NN(\alpha,0)+\sum_{v\in W_P}\Gamma_{vw}$, a sum of members of the family; the members are pure, being $\delta_w^{-1}(0)$ and $\delta_w^{-1}(\NN\alpha)$ \cite[Thm.~15.13, p.~49; Cor.~15.15, p.~50]{Su}. The $\Gamma_w$ are saturated of rank $\operatorname{rk}M$ and pairwise distinct, so the only pure magnet strictly contained in $\Gamma_w$ is $0$, and those strictly contained in $\Gamma_w+\NN(\alpha,0)$, whose group of units is $\Gamma_w$, are $0$ and $\Gamma_w$.

(iv) $\delta_w(\Gamma_{vw})=\{vw\chi-w\chi\}=(1-v)M$. The $\Gamma_w$ are minimal among the nonzero pure magnets by (iii), and every nonzero pure magnet contains one of them by (ii).
\end{proof}

\subsection{The Lie algebra}\label{ia-ss:lie}

In the setting of Subsection~\ref{ia-ss:setting}, let $T$ act on $\W(\g)$ by the adjoint action. By the root decomposition $\g=\mathfrak t\oplus\bigoplus_{\alpha\in\Phi}\g_\alpha$ of the split group $G$, $\W(\g)=\W(\mathfrak t)\times\prod_{\alpha\in\Phi}\W(\g_\alpha)$, with $T$ acting trivially on $\W(\mathfrak t)$ and by the character $\alpha$ on $\W(\g_\alpha)$.

\begin{proposition}[The poset of pure magnets of $\g$]\label{ia-prop:lie}
Let $N$ and $L$ be magnets.
\begin{enumerate}
\item $\W(\g)^N=\W(\mathfrak t)\times\prod_{\alpha\in N\cap\Phi}\W(\g_\alpha)$.
\item $\W(\g)^N=\W(\g)^L$ if and only if $N\cap\Phi=L\cap\Phi$.
\item $N$ is pure if and only if $N=\mon{N\cap\Phi}$, and $N\mapsto N\cap\Phi$ is a bijection from the set of pure magnets onto the set of stable subsets of $\Phi$. So the poset of pure magnets of $\g$ is isomorphic to that of $G/B$ (Theorem~\ref{ia-thm:GB}(iii)).
\item The join-irreducible pure magnets are the $\NN\alpha$, $\alpha\in\Phi$.
\end{enumerate}
\end{proposition}

\begin{proof}
(i) is \ref{a-linear}. (ii) ``$\Leftarrow$'' follows from (i). ``$\Rightarrow$'': for $\beta\in(N\cap\Phi)\setminus L$, a point of $S$ with values in an algebraically closed field $k$ and a nonzero $Y\in\g_\beta\otimes k$, the point $Y$ lies in $\W(\g)^N(k)$ and not in $\W(\g)^L(k)$, by (i). (iii) and (iv) follow from (ii) as in the proof of Theorem~\ref{ia-thm:GB}(iii) and (iv).
\end{proof}

\section{Reductive monoids}\label{ia-ss:monoid}

Let $\fM$ be a reductive monoid, that is, an irreducible affine algebraic monoid whose unit group $G$ is reductive, with a zero element $0$; let $T=\D(M)$ be a maximal torus of $G$, with Weyl group $W$ and representatives $n_w$ as in Subsection~\ref{ia-ss:conj}, and let $T\times T$ act by $(t,s)\cdot x=txs^{-1}$. Let $\overline T$ be the closure of $T$ and $\Lambda\subseteq M$ the monoid of characters of $T$ that extend to $\overline T$, so that $\overline T=\Spec k[\Lambda]$ and $\Lambda^{\gp}=M$. For a face $F$ of $\Lambda$ let $e_F\in\overline T$ be the idempotent with $\chi^\mu(e_F)=1$ for $\mu\in F$ and $0$ for $\mu\in \Lambda\setminus F$. The matrix coefficient $g\mapsto\langle v^*,gv\rangle$ of a $G$-module, for $v$ of weight $\nu$ and $v^*$ dual to a vector of weight $\mu$, has degree $(\mu,-\nu)$. As $N_G(T)$ is the finite union of the $n_wT$, $w\in W$, and the orbits of $T$ on $\overline T$ are the $e_FT$, we have $\overline{N_G(T)}=\bigcup_wn_w\overline T=\bigcup_{w,F}n_we_FT$, the union over the faces $F$ of $\Lambda$ and $w\in W$; the $n_we_FT=Tn_we_FT$ are the $T\times T$-orbits in $\overline{N_G(T)}$, and the set of these orbits is the Renner monoid \cite[\S3.2, pp.~308--309]{Re}, stated for normal monoids; see the remark in \cite[4.1.2, p.~313]{Re} for the general case.

\begin{theorem}[The poset of pure magnets of reductive monoids]\label{ia-thm:monoid}
\begin{enumerate}
\item The monoid $\fM$ is mono-join-dense by the set $\Omega_{\fM}$ of weights of $T\times T$ on $\m_0/\m_0^2$, where $\m_0$ is the maximal ideal of the point $0$.
\item Assume that $\fM$ is a closed submonoid of $\prod_i\operatorname{End}(V_i)$, the $V_i$ irreducible, pairwise non-isomorphic $G$-modules, and that $G$ contains the homotheties $c\cdot(\mathrm{id}_{V_i})_i$, $c\in k^\times$. Then
\[
\Omega_{\fM}=\bigcup_i\{(\mu,-\nu):\mu,\nu\text{ weights of }V_i\},
\]
every subset of $\Omega_{\fM}$ is stable, and the attractors are the intersections of $\fM$ with the subspaces of $\prod_i\operatorname{End}(V_i)$ defined by the vanishing of the blocks $\operatorname{Hom}((V_i)_\nu,(V_i)_\mu)$ outside a given set of pairs.
\item If $\operatorname{char}k=0$, write $k[\fM]=\bigoplus_{\lambda\in\mathfrak L}\operatorname{End}(V_\lambda)^*$, for a set $\mathfrak L$ of dominant weights, and let $\mathfrak G$ be the set of $\lambda\in\mathfrak L\setminus\{0\}$ such that $V_\lambda$ is not a constituent of any $V_\mu\otimes V_\nu$, $\mu,\nu\in\mathfrak L\setminus\{0\}$. Then $\Omega_{\fM}=\bigcup_{\lambda\in\mathfrak G}\{(\mu,-\nu):\mu,\nu\text{ weights of }V_\lambda\}$.
\item For $w\in W$ and a face $F$ of $\Lambda$, the orbit of $n_we_F$ under $T\times T$ is $n_we_FT$, and its orbit monoid is the pure magnet
\[
\Gamma_w(F)=\{(w\mu,-\mu):\mu\in F\},
\]
the graph of $w$ restricted to the face $F$, a pair $(a,-b)$ standing for $b\mapsto a$; $\Gamma_w(\Lambda)^{\gp}=\Gamma_w$ and $\Gamma_w(\units \Lambda)=0$ is the orbit monoid of $0$.
\item The map $n_we_FT\mapsto\Gamma_w(F)$ is a bijection from the Renner monoid onto the set of the pure magnets $\Gamma_w(F)$. It maps the product to the composition of partial graphs, defined by $(a,-b)\circ(b,-c)=(a,-c)$: $\Gamma_w(F)\circ\Gamma_{w'}(F')=\Gamma_{ww'}(w'^{-1}F\cap F')$, and the unit group onto $\{\Gamma_w(\Lambda)\}_{w\in W}\cong W$.
\end{enumerate}
\end{theorem}

\begin{proof}
(i) Let $B=TU$ be a Borel subgroup and $\overline B$ its closure. The multiplication $G\times\overline B\to\fM$ factors through $G\times^B\overline B$, which is proper over $\fM$ with image containing $G$; so $0=gx$ with $x\in\overline B$, and $x=0$. Let $T$ act on $\overline B$ by conjugation, let $\ell\colon M\to\ZZ$ be positive on the roots of $B$, and let $N_\ell=\{m:\ell(m)\geq0\}$, a magnet with $\units{N_\ell}=\ker\ell$. As $T$-schemes $B\cong T\times\prod_\alpha U_\alpha$, the product over the roots of $B$, with $T$ acting trivially on $T$ and linearly with weight $\alpha$ on $U_\alpha$; so $B^{N_\ell}=B$ and $B^{\ker\ell}=T$ by \ref{a-linear} and \cite[Prop.~3.7(ii), p.~142]{AM}. Hence $k[B]$ has no nonzero component of degree outside $N_\ell$ \ref{a-affine}, nor has $k[\overline B]\subseteq k[B]$. So $\overline B^{N_\ell}=\overline B$ and the limit map $p=\lambda_{N_\ell}\colon\overline B\to\overline B^{\ker\ell}$ is defined on $\overline B$; $p(B)=T$, so $p(\overline B)\subseteq\overline T$, and $p(0)=0$ since $0$ is fixed. So $0\in\overline T$, and $0=0\cdot x\in\overline{T\cdot x}$ for every $x$. Thus $\{0\}$ is the only closed orbit, $k[\fM]_0=k$, and the orbit monoid of a general point, which is the weight monoid of $\fM$, has no nonzero unit; for a finitely generated submonoid of $M\times M$ without nonzero units, some homomorphism $M\times M\to\ZZ$ is positive on its nonzero elements. Apply Proposition~\ref{ia-lem:pointed} and Theorem~\ref{ia-thm:A}.

(ii) The linear span of the image of $G$ in $\prod_i\operatorname{End}(V_i)$ is everything (Burnside's theorem and the Jacobson density theorem, the $V_i$ being pairwise non-isomorphic), so the linear forms on $\prod_i\operatorname{End}(V_i)$ restrict injectively to $\fM$; they generate $k[\fM]$ and have degree $1$ for the homotheties, while $\m_0^2$ lives in degrees $\geq2$. So $\m_0/\m_0^2=\bigoplus_i\operatorname{End}(V_i)^*$, of weights $(\mu,-\nu)$. All elements of $\Omega_{\fM}$ have degree $1$ for the homotheties, so a nonnegative combination of them equal to one of them has one term.

(iii) $\m_0=\bigoplus_{\lambda\neq0}\operatorname{End}(V_\lambda)^*$, and the product of the spaces of matrix coefficients of $V_\mu$ and $V_\nu$ is the space of matrix coefficients of $V_\mu\otimes V_\nu$; so $\m_0^2=\bigoplus_{\lambda\notin\mathfrak G\cup\{0\}}\operatorname{End}(V_\lambda)^*$.

(iv) The orbits of $T$ on $\overline T=\Spec k[\Lambda]$ are the $e_FT$. Left translation by $n_w$ is an isomorphism from $\overline T$ to $n_w\overline T$, and $\chi^\mu$ has degree $(\mu,-\mu)$ on $\overline T$; so the orbit monoid of $n_we_F$ in the closed stable subvariety $n_w\overline T$, hence in $\fM$, is $\{(w\mu,-\mu):\mu\in F\}$. It is pure by Proposition~\ref{ia-rem:orbit}(ii). By (i), $\units \Lambda=0$.

(v) Conjugation by $n_{w'}$ preserves $\overline T$ and $\chi^\mu(n_{w'}^{-1}tn_{w'})=\chi^{w'\mu}(t)$, so $\Lambda$ is $W$-stable and $n_{w'}^{-1}e_Fn_{w'}=e_{w'^{-1}F}$; and $e_Fe_{F'}=e_{F\cap F'}$. The orbit $n_we_FT$ determines its orbit monoid $\Gamma_w(F)$, which determines $F$ and $w|_F$. Conversely, if $w|_F=w'|_F$, then $u=w^{-1}w'$ fixes $F$ pointwise, so $n_u$ centralizes $e_F$ and $e_Fn_u$ centralizes $e_FT$; as $C_G(e_F)$ is connected and reductive \cite[9.5(i), p.~332]{Re} (stated for normal monoids; see the remark in \cite[4.1.2, p.~313]{Re} for the general case) and $x\mapsto e_Fx$ is a homomorphism on it, whose image has maximal torus $e_FT$, we get $e_Fn_u\in e_FT$, so $n_{w'}e_FT=n_we_FT$. Next, $n_we_FT\cdot n_{w'}e_{F'}T=n_{ww'}e_{w'^{-1}F\cap F'}T$, and $\Gamma_{ww'}(w'^{-1}F\cap F')$ is the composite of the partial graphs $\Gamma_w(F)$ and $\Gamma_{w'}(F')$. A composite of partial graphs is defined on $\Lambda$ only if both factors are, and $\Gamma_w(\Lambda)$ determines $w$, as $\Lambda^{\gp}=M$; so the unit group is $\{\Gamma_w(\Lambda)\}\cong W$.
\end{proof}

If $M\neq0$, the action of $T\times T$ on the unit group $G$ is not mono-join-dense: otherwise every join-irreducible pure magnet would be a ray $\NN\omega$ (Subsection~\ref{ia-sec:mjd}), while $\Gamma_w$ is join-irreducible (Theorem~\ref{ia-thm:TT}(iii)) and a nonzero group.

\section{The rook monoid}\label{ia-ss:rook}

Let $\fM=\mathrm M_n$, $G=\mathrm{GL}_n$, $T$ the diagonal torus, $M=\ZZ^n$, and $B$ the group of invertible upper triangular matrices. Then $\Lambda=\NN^n$, the faces of $\Lambda$ are the coordinate faces, and the pure magnets $\Gamma_w(F)$ of Theorem~\ref{ia-thm:monoid}(iv) are the graphs of the partial permutations, and by Theorem~\ref{ia-thm:monoid}(v) the Renner monoid is the \emph{rook monoid} $R_n$ of $0$--$1$ matrices with at most one nonzero entry in each row and each column. We have $\mathrm M_n=\bigsqcup_{\sigma\in R_n}B\sigma B$, and the \emph{Bruhat--Chevalley order} on $R_n$ is defined by $\sigma'\leq\sigma$ if $B\sigma'B\subseteq\overline{B\sigma B}$ \cite[(1.4), p.~500]{CR}. The torus $T\times T$ acts on $\mathrm M_n$ by $(t,s)\cdot x=txs^{-1}$, and the coordinate $x_{ij}$ of $\mathrm M_n$ has degree $(e_i,-e_j)$.

\begin{proposition}\label{ia-rem:length}
For $\sigma\in R_n$, let $N^{\mathrm{col}}(\sigma)$, resp.\ $N^{\mathrm{row}}(\sigma)$, be the magnet generated by the degrees of the positions on or above, resp.\ on or to the right of, a nonzero entry of $\sigma$, and let $\Omega$ be the set of degrees of the coordinates of $\mathrm M_n$. The closures of $B\sigma$ and $\sigma B$ are the attractors $\mathrm M_n^{N^{\mathrm{col}}(\sigma)}$ and $\mathrm M_n^{N^{\mathrm{row}}(\sigma)}$, and
\[
\dim B\sigma B=\#\big(N^{\mathrm{col}}(\sigma)\cap\Omega\big)+\#\big(N^{\mathrm{row}}(\sigma)\cap\Omega\big)-\#\big(N^{\mathrm{col}}(\sigma)\cap N^{\mathrm{row}}(\sigma)\cap\Omega\big).
\]
\end{proposition}

\begin{proof}
The closures of $B\sigma$ and $\sigma B$ are the coordinate subspaces on these positions \cite[Lemmas~2.1, 2.2, p.~503]{CR}, that is, the attractors $\mathrm M_n^{N^{\mathrm{col}}(\sigma)}$ and $\mathrm M_n^{N^{\mathrm{row}}(\sigma)}$ (Theorem~\ref{ia-thm:monoid}(ii)); their intersection is $\mathrm M_n^{N^{\mathrm{col}}(\sigma)\cap N^{\mathrm{row}}(\sigma)}$ \cite[Prop.~3.24, p.~146]{AM}, \cite[Cor.~5.7(ii), p.~14]{Su}. The intersection $B\sigma\cap\sigma B$ is open and dense in the intersection of the closures, which is an irreducible linear space, so the two have the same dimension. So the formula $\dim B\sigma B=\dim B\sigma+\dim\sigma B-\dim(B\sigma\cap\sigma B)$ used in the proof of \cite[Thm.~2.7, (2.5), p.~504]{CR} gives the claim.
\end{proof}

The attractors of the action of $T\times T$ on $\mathrm M_n$ do not determine the Bruhat--Chevalley order: for $n=2$, the smallest attractor containing $B\sigma B$ is $\mathrm M_2$ both for $\sigma=E_{12}+E_{21}$ and for $\sigma=E_{21}$, while $E_{12}+E_{21}\not\leq E_{21}$, the ranks being $2$ and $1$. For $0\leq r\leq n$ and $r$-subsets $I,J\subseteq\{1,\dots,n\}$ let $\Delta_{I,J}$ be the minor with rows $I$ and columns $J$. Let
\[
\mathbb E=\bigoplus_{r=0}^n\operatorname{End}({\textstyle\bigwedge^r}k^n),\qquad\rho\colon\mathrm M_n\to\mathbb E,\quad x\mapsto({\textstyle\bigwedge^r}x)_r,
\]
with the action of $T\times T\times\mathbb G_m^{n+1}$ in which $T\times T$ acts through the $\bigwedge^r$ and the $r$-th factor of $\mathbb G_m^{n+1}$ scales the $r$-th summand (the factor $\mathbb G_m^{n+1}$ is used only to grade $\mathbb E$); $\rho$ is equivariant for $T\times T$, and the coordinate $\Delta_{I,J}$ of $\mathbb E$ has degree $(e_I,-e_J,\varepsilon_r)$, $r=|I|$. For $\sigma\in R_n$ let $D(\sigma)$ be the set of the $(I,J)$ such that $\Delta_{I,J}$ does not vanish identically on $B\sigma B$, and $N_\sigma$ the magnet generated by their degrees. For $r$-subsets we write $I\leq K$ if $i_m\leq k_m$ for all $m$, the elements being listed in increasing order.

\begin{proposition}[The poset of pure magnets of the rook monoid]\label{ia-prop:rook}
\begin{enumerate}
\item Every subset of the set of degrees of the coordinates of $\mathbb E$ is stable; the attractors of $\mathbb E$ are its coordinate subspaces, and the pure magnets of $\mathbb E$ correspond to the sets of coordinates.
\item $(I,J)\in D(\sigma)$ if and only if there are $r$-subsets $K,K'$ such that $\sigma$ maps the basis vectors indexed by $K'$ bijectively onto those indexed by $K$, $I\leq K$ and $K'\leq J$.
\item $\mathbb E^{N_\sigma}$ is the smallest attractor of $\mathbb E$ containing $\rho(B\sigma B)$, and for $\sigma'\in R_n$ the following are equivalent: $\sigma'\leq\sigma$; $\rho(\sigma')\in\mathbb E^{N_\sigma}$; $N_{\sigma'}\subseteq N_\sigma$. In particular $\sigma\mapsto N_\sigma$ is an isomorphism of $(R_n,\leq)$ onto a set of pure magnets of $\mathbb E$ ordered by inclusion.
\item $\overline{B\sigma B}$ is the closed subset underlying $\rho^{-1}(\mathbb E^{N_\sigma})$, the common zeros of the minors $\Delta_{I,J}$ with $(I,J)\notin D(\sigma)$, and it is the union of the $B\sigma'B$, $\sigma'\leq\sigma$.
\end{enumerate}
\end{proposition}

\begin{proof}
(i) A nonnegative integral combination of degrees equal to the degree of $\Delta_{I,J}$ has, in the factor $\ZZ^{n+1}$, the sum $\varepsilon_r$, hence one term. So every subset $\Sigma$ of degrees satisfies $\mon\Sigma\cap\Omega_{\mathbb E}=\Sigma$, $\Omega_{\mathbb E}$ the set of all degrees, and $\mathbb E^{\mon\Sigma}$ is the coordinate subspace on $\Sigma$ \ref{a-affine}; distinct subsets give distinct subspaces, and Subsection~\ref{ia-sec:mjd} applies.

(ii) By the Cauchy--Binet formula, $\Delta_{I,J}(b\sigma b')=\sum_{K,K'}\Delta_{I,K}(b)\,\Delta_{K,K'}(\sigma)\,\Delta_{K',J}(b')$ for $b,b'\in B$. Here $\Delta_{K,K'}(\sigma)\neq0$ if and only if $\sigma$ maps $K'$ bijectively onto $K$; the minor $\Delta_{I,K}$ of an upper triangular matrix is not identically zero if and only if $I\leq K$, and the minors $\Delta_{I,K}$ for different $K$ involve disjoint sets of monomials; likewise for $\Delta_{K',J}$. So the sum is not identically zero if and only if one of its terms is not.

(iii) By (i), $N_\sigma\cap\Omega_{\mathbb E}$ is the set of degrees of the elements of $D(\sigma)$, a degree determines its coordinate, and $\mathbb E^{N_\sigma}$ is the coordinate subspace on $D(\sigma)$; by the definition of $D(\sigma)$ it is the smallest coordinate subspace containing $\rho(B\sigma B)$, and the attractors of $\mathbb E$ are the coordinate subspaces. If $\sigma'\leq\sigma$, every minor which does not vanish identically on $B\sigma'B$ does not vanish identically on $B\sigma B$, so $N_{\sigma'}\subseteq N_\sigma$. If $N_{\sigma'}\subseteq N_\sigma$, then $\rho(\sigma')\in\mathbb E^{N_{\sigma'}}\subseteq\mathbb E^{N_\sigma}$, since the nonzero coordinates of $\rho(\sigma')$ lie in $D(\sigma')$. Assume $\rho(\sigma')\in\mathbb E^{N_\sigma}$, so that every nonzero coordinate of $\rho(\sigma')$ lies in $D(\sigma)$, and let $1\leq k\leq n$. Let $J_k$ be the set of columns among $1,\dots,k$ in which $\sigma'$ has a nonzero entry and $I_k$ the set of rows of these entries. Then $\Delta_{I_k,J_k}(\sigma')\neq0$, a coordinate of the summand of index $|J_k|$, so $(I_k,J_k)\in D(\sigma)$, and by (ii) $\sigma$ has nonzero entries in columns $K'\leq J_k$, so $K'\subseteq\{1,\dots,k\}$, with rows $K\geq I_k$. So the rows of the nonzero entries of the first $k$ columns of $\sigma'$, in decreasing order and completed by zeros, are bounded entrywise by those of $\sigma$: this is $\sigma'\leq_D\sigma$ for the Deodhar order \cite[Def.~1.2 and (1.7), p.~501]{CR}, which is the Bruhat--Chevalley order \cite[Thm.~1.5, p.~501; Thm.~1.8, p.~502]{CR}.

(iv) The minors $\Delta_{I,J}$ with $(I,J)\notin D(\sigma)$ vanish on $B\sigma B$, hence on $\overline{B\sigma B}$. Conversely, let $x$ be a common zero of these minors; then $x\in B\sigma'B$ for some $\sigma'\in R_n$, and $\sigma'=bxb'$ with $b,b'\in B$. By the Cauchy--Binet formula, $\Delta_{K,K'}(\sigma')=\sum_{L,L'}\Delta_{K,L}(b)\,\Delta_{L,L'}(x)\,\Delta_{L',K'}(b')$, where $\Delta_{K,L}(b)\neq0$ only if $K\leq L$ and $\Delta_{L',K'}(b')\neq0$ only if $L'\leq K'$, as in (ii). If $\Delta_{K,K'}(\sigma')\neq0$, some term is nonzero, so $\Delta_{L,L'}(x)\neq0$ and hence $(L,L')\in D(\sigma)$, with $K\leq L$ and $L'\leq K'$; then $(K,K')\in D(\sigma)$ by (ii), $\leq$ being transitive. So every nonzero coordinate of $\rho(\sigma')$ lies in $D(\sigma)$, that is $\rho(\sigma')\in\mathbb E^{N_\sigma}$, and $\sigma'\leq\sigma$ by (iii). Hence the common zeros of these minors lie in the union of the $B\sigma'B$, $\sigma'\leq\sigma$, which lies in $\overline{B\sigma B}$ by the definition of the order.
\end{proof}

\section{Symmetric spaces}\label{ia-ss:sym}

Assume $\operatorname{char}k\neq2$, and let $G$, $T=\D(M)$, $W$ be as in Subsection~\ref{ia-ss:conj}. Let $\theta$ be an involution of $G$ stabilizing $T$, $K=G^\theta$, $\theta^*$ the induced automorphism of $M$, and $\tau\colon G\to G$, $g\mapsto g\theta(g)^{-1}$; $\tau$ induces an isomorphism of $G/K$ onto the closed subvariety $\tau(G)$ of $G$. Indeed, $G$ acts on $Q=\{x\in G:\theta(x)=x^{-1}\}$ by $g\cdot x=gx\theta(g)^{-1}$; the stabilizer of $x$ is the group of fixed points of the involution $\theta_x=\operatorname{int}(x)\circ\theta$, with Lie algebra $\ker(1-d\theta_x)$, and $T_xQ=\ker(1+d\theta_x)\,x$. As $\g=\ker(1-d\theta_x)\oplus\ker(1+d\theta_x)$, we get $\dim G\cdot x\geq\dim T_xQ\geq\dim_xQ\geq\dim G\cdot x$. So the stabilizers are smooth, $Q$ is smooth, and its orbits are open, hence closed, in $Q$. The orbit of $1$ is $\tau(G)$, with stabilizer $K$, and $G/K\to\tau(G)$ is bijective and \'etale, its differential $Y\mapsto Y-d\theta(Y)$ at $1$ being bijective from $\g/\ker(1-d\theta)$ onto $T_1Q=\ker(1+d\theta)$; so it is an isomorphism by Zariski's main theorem. The torus $T$ acts on $G/K$ by left translation, that is on $\tau(G)$ by $t\cdot x=tx\theta(t)^{-1}$. The \emph{twisted Weyl magnet} of $w\in W$ is the subgroup $Z^\theta_w=(w-\theta^*)M$, and for a magnet $N$ we put $W^\theta_N=\{w\in W:Z^\theta_w\subseteq N\}$.

\begin{theorem}[The poset of pure magnets of symmetric spaces]\label{ia-thm:sym}
Let $N\subseteq M$ be a magnet.
\begin{enumerate}
\item If $N$ contains no twisted Weyl magnet, then $(G/K)^N=\emptyset$.
\item If $N\supseteq Z^\theta_w$, then $W^\theta_N=W_Nw$, $(G/K)^N=\tau(G)\cap G^N_{\mathrm c}\,n_w$ and
\[
(G/K)^N(k)=\tau(G)(k)\cap\bigcup_{u\in W^\theta_N}H_{N\cap\Phi}(k)\,n_u .
\]
\item If $N$ is pure, then $N=\mon{N\cap\Phi}+\sum_{w\in W^\theta_N}Z^\theta_w$: it is a sum of root rays $\NN\alpha$ and of twisted Weyl magnets.
\item If $n\in\tau(G)\cap N_G(T)$ has class $w$, then $\theta(w)=w^{-1}$, the orbit of $n$ is closed with lattice $Z^\theta_w$, and $Z^\theta_w$ is a pure magnet.
\end{enumerate}
\end{theorem}

\begin{proof}
(i), (ii) $T$ acts on $\tau(G)$ through $T\to T\times T$, $t\mapsto(t,\theta(t))$, dual to $\delta^\theta(\chi_1,\chi_2)=\chi_1+\theta^*\chi_2$. By \cite[Lemma~3.26, p.~146]{AM}, \cite[Cor.~5.7(iii), p.~14]{Su} and \cite[Prop.~3.31, p.~147]{AM}, \cite[Prop.~5.9, pp.~14--15]{Su}, $(G/K)^N=\tau(G)\cap G^{N'}$ with $N'=(\delta^\theta)^{-1}(N)$, for the action of $T\times T$. Now $\Gamma_w\subseteq N'$ if and only if $\delta^\theta(\Gamma_w)=(w-\theta^*)M\subseteq N$, and then $\delta_w(N')=N+(w-\theta^*)M=N$; apply Theorem~\ref{ia-thm:TT}(i). If $w,w'\in W^\theta_N$ then $(w'-w)M\subseteq N$, the $(w-\theta^*)M$ being groups, so $w'w^{-1}\in W_N$; conversely $W_Nw\subseteq W^\theta_N$. Theorem~\ref{ia-thm:TT}(i), with $\delta_w(N')=N$ and $W_Nw=W^\theta_N$, gives the formula for $(G/K)^N(k)$.

(iii) If $W^\theta_N=\emptyset$, then $W^\theta_0=\emptyset$, so $(G/K)^0=\emptyset=(G/K)^N$ by (i); a pure $N$ is then contained in $0$, and the formula holds. Otherwise, the magnet $N_1=\mon{N\cap\Phi}+\sum_{w\in W^\theta_N}Z^\theta_w\subseteq N$ has $N_1\cap\Phi=N\cap\Phi$ and $W^\theta_{N_1}=W^\theta_N$, so by (ii) the closed subschemes $(G/K)^{N_1}\subseteq(G/K)^N$ of $\tau(G)$ have the same $k$-points. Both are smooth \cite[Cor.~11.2, p.~172]{AM}, \cite[Cor.~8.2, p.~28]{Su}, hence reduced, so they are equal, and $N\subseteq N_1$ if $N$ is pure.

(iv) $\theta(n)=n^{-1}$; the orbit monoid of $n$ for $T\times T$ is $\Gamma_w$, so for $T$ it is the group $\delta^\theta(\Gamma_w)$, by Proposition~\ref{ia-rem:orbit}(i), the generators being homogeneous for both gradings; apply Proposition~\ref{ia-rem:orbit}(i),(ii).
\end{proof}

When $T$ lies in a $\theta$-stable Borel subgroup, the set of $T$-orbits on $\tau(G)\cap N_G(T)$ is the set used by Richardson and Springer to parametrize the orbits of a Borel subgroup on $G/K$ \cite[Thm.~1.3, Rem.~1.4(a), p.~394]{RS}; taking classes modulo $T$ gives their map to the twisted involutions of $W$ \cite[1.6, p.~395]{RS}.

\section{Twisted actions of reductive groups over finite fields}\label{ia-ss:lang}

Let $q$ be a power of a prime and $k$ an algebraic closure of $\mathbb F_q$, $G$ split over $\mathbb F_q$ with split maximal torus $T$ ($W$, $n_w$, $W_Z$ and $G^Z_{\mathrm c}$ are as in Subsection~\ref{ia-ss:conj}), and $F$ the Frobenius endomorphism, so that $F(t)=t^q$ on $T$. By Lang's theorem \cite{La} $g\mapsto g^{-1}F(g)$ induces an isomorphism $Y:=G(\mathbb F_q)\backslash G\to G$. The torus $T$ acts on $Y$ by $t\cdot G(\mathbb F_q)g=G(\mathbb F_q)gt^{-1}$, that is on $G$ by $t\cdot x=txF(t)^{-1}$; the stabilizer of the class of $g$ is $T\cap g^{-1}G(\mathbb F_q)g$. For $w\in W$, $\D(M/(q-w)M)=\{t\in T:n_w^{-1}tn_w=F(t)\}$ is the finite group of rational points of the torus of type $w$ \cite{DL}. For a subgroup $Z\subseteq M$ put $W^F_Z=\{w\in W:(q-w)M\subseteq Z\}$.

\begin{theorem}[The poset of pure magnets of twisted actions over finite fields]\label{ia-thm:lang}
\begin{enumerate}
\item For a magnet $N$, $Y^N=\emptyset$ unless $N$ is a subgroup $Z$ with $W^F_Z\neq\emptyset$; then, for any $w\in W^F_Z$, $W^F_Z=W_Zw$ and $Y^Z=G^Z_{\mathrm c}\,n_w=Z_G(\D(M/Z))\,n_w$.
\item If $Y^N=\emptyset$ then $E(N)=0$. For a subgroup $Z$ with $W^F_Z\neq\emptyset$,
\[
E(Z)=\ZZ(Z\cap\Phi)+\sum_{w\in W^F_Z}(q-w)M .
\]
So the nonzero pure magnets are the subgroups
\[
Z=\ZZ(Z\cap\Phi)+\sum_{w\in W^F_Z}(q-w)M\qquad\text{with }W^F_Z\neq\emptyset .
\]
The family of the pure magnets $(q-w)M$ and of the $(q-w)M+\ZZ\alpha$, $w\in W$, $\alpha\in\Phi$, is join-dense.
\item For every $g\in G(k)$, the finite group $T\cap g^{-1}G(\mathbb F_q)g$ is $\D(M/Z)$ for a pure magnet $Z$ as in \textup{(ii)}; in particular it is contained in the group of rational points $\D(M/(q-w)M)$ of a torus of type $w$, for every $w\in W^F_Z$.
\end{enumerate}
\end{theorem}

\begin{proof}
$T$ acts through $T\to T\times T$, $t\mapsto(t,F(t))$, dual to $\delta^F(\chi_1,\chi_2)=\chi_1+q\chi_2$, and $\delta^F(\Gamma_w)=(q-w)M$, of finite index since $q$ is not an eigenvalue of $w$.

(i) By \cite[Prop.~3.31, p.~147]{AM}, \cite[Prop.~5.9, pp.~14--15]{Su}, $Y^N=G^{N'}$ for $T\times T$ with $N'=(\delta^F)^{-1}(N)$; by Theorem~\ref{ia-thm:TT}(i) it is empty unless $\Gamma_w\subseteq N'$, that is $(q-w)M\subseteq N$, and a magnet containing a subgroup of finite index is a subgroup. Then $\delta_w(N')=N+(q-w)M=N$ and $Y^N=G^N_{\mathrm c}n_w$; the attractor of a subgroup $Z$ for conjugation is the centralizer of $\D(M/Z)$. If $w,w'\in W^F_Z$ then $(w-w')M\subseteq Z$, so $w'w^{-1}\in W_Z$, and conversely.

(ii) By Proposition~\ref{ia-rem:orbit}(iii), for a homomorphism $f$ of grading groups the pure magnet with the attractor of $N$ is the image by $f$ of the pure magnet with the attractor of $f^{-1}(N)$: if the $x_i$ generate $k[G]$ and are homogeneous of degrees $\chi_i$ for the finer grading, hence of degrees $f(\chi_i)$, then $J_N=J_{f^{-1}(N)}$ \cite[Prop.~3.31(i), p.~147]{AM} and $\mon{f(\chi_i):x_i\notin J_N}=f\big(\mon{\chi_i:x_i\notin J_{f^{-1}(N)}}\big)$. For $f=\delta^F$, $N=Z$ and $w\in W^F_Z$, $\delta_w(f^{-1}(Z))=Z$ by the proof of (i), so the latter is $\delta_w^{-1}(E_{\mathrm c}(Z))$ by Theorem~\ref{ia-thm:TT}(ii), with $E_{\mathrm c}(Z)=\ZZ(Z\cap\Phi)+\sum_{v\in W_Z}(1-v)M$; and $\delta^F(\delta_w^{-1}(P))=P+(q-w)M$. So $E(Z)=E_{\mathrm c}(Z)+(q-w)M$, and $(1-v)M+(q-w)M=(q-vw)M+(q-w)M$, with $W_Zw=W^F_Z$ by (i). If $Y^N=\emptyset$, then $Y^0=Y^N$ by (i), as $W^F_0=\emptyset$, the $(q-w)M$ being of finite index in $M\neq0$, so $E(N)=0$; hence a nonzero pure magnet has a nonempty attractor, and is a subgroup $Z$ with $W^F_Z\neq\emptyset$ by (i). The members of the family are pure by this formula and every pure magnet is a sum of members.

(iii) By (i), every nonempty $Y^N$ has $N$ a group. So the orbit monoid of every point is a group, every orbit is closed, and the orbit lattice of a point is a pure magnet (Proposition~\ref{ia-rem:orbit}(i),(ii)).
\end{proof}

\section{Wonderful varieties}\label{ia-ss:wonderful}

Let $T$ be a maximal torus of a semisimple group $G$ and $X$ a wonderful $G$-variety: smooth, complete, with smooth $G$-stable prime divisors $D_1,\dots,D_r$ with normal crossings and $\bigcap_iD_i\neq\emptyset$, such that the $G$-orbit closures are the intersections of the $D_i$, and such that the scheme-theoretic stabilizers of the $T$-fixed points are smooth (this holds in characteristic zero). For a $T$-fixed point $x$, the scheme-theoretic stabilizer $G_x$ contains $T$; let $\g_x=\operatorname{Lie}G_x$ and $\Phi_x$ its set of roots, so that $T_x(G\cdot x)=\g/\g_x$, as $G_x$ is smooth, and for $D_i\ni x$ let $\gamma_i(x)\in M$ be the character of $T$ on the normal line $\nu_{D_i,x}$ of $D_i$ at $x$.

\begin{theorem}[The poset of pure magnets of wonderful varieties]\label{ia-thm:wonderful}
Let $X$ be a wonderful $G$-variety.
\begin{enumerate}
\item The action of $T$ on $X$ is mono-join-dense by the set $\Omega_X$ of the roots $\beta\notin\Phi_x$ and of the characters $\gamma_i(x)\neq0$, for $x\in X^T$ and $D_i\ni x$.
\item Let $N$ be a magnet with $\units N=0$. Then $X^N$ is smooth and $\lambda_N\colon X^N\to X^T$ is an affine space fibration; its fibre at $x$ is an affine space whose tangent space at $x$ is spanned by the root directions $(\g/\g_x)_\beta$, $\beta\in N$, and by the normal lines of the divisors $D_i\ni x$ with $\gamma_i(x)\in N\setminus\{0\}$.
\item $X^T$ is finite and reduced, and $\gamma_i(x)\neq0$ for $x\in X^T$ and $D_i\ni x$. For $N$ as in \textup{(ii)}, $X^N=\bigsqcup_{x\in X^T(k)}\lambda_N^{-1}(x)$, and $\lambda_N^{-1}(x)$ is an affine space of dimension $|\{\beta\in N\cap\Phi:\beta\notin\Phi_x\}|+|\{i:D_i\ni x,\ \gamma_i(x)\in N\}|$.
\end{enumerate}
\end{theorem}

\begin{proof}
(i) $X$ is smooth and complete, so Theorem~\ref{ia-thm:B} applies, with Proposition~\ref{ia-lem:F}. The orbit of $x$ is the open orbit of the intersection of the $D_i$ containing $x$, which cross normally; so $T_xX=\g/\g_x\oplus\bigoplus_{D_i\ni x}\nu_{D_i,x}$.

(ii) By (i), $X^N=X^{N'}$ with $N'=\mon{N\cap\Omega_X}$, which is finitely generated, as $X^T$, of finite type, has finitely many connected components and the weights of $T_xX$ are constant on each (the restriction of $T_X$ to $X^T$ is a locally free graded module, whose graded pieces are direct summands, hence locally free), and $\units{N'}=0$; so we may assume $N$ finitely generated. $X$ is normal, hence covered by stable open affine subschemes \cite[Rem.~7.4, p.~159]{AM}; so $X^N$ is smooth and $\lambda_N$ is an affine space fibration \cite[Cor.~11.2, p.~172; Thm.~12.4, p.~179]{AM}, \cite[Cor.~8.2, p.~28; Thm.~9.5, Cor.~9.6, pp.~30--31]{Su}, and the tangent space of the fibre is $\bigoplus_{m\in N\setminus\{0\}}(T_xX)_m$ \cite[Prop.~16.2, p.~188]{AM}, \cite[Prop.~12.3, p.~37]{Su}; use the decomposition of $T_xX$ in (i).

(iii) An orbit is open in its closure, an intersection of the $D_i$, and two orbits with the same closure meet; so $X$ has finitely many $G$-orbits. For a $T$-fixed point $y$ of an orbit $O$, $T_y(O\times_XX^T)=T_yO\cap(T_yX)_0=(\g/\g_y)_0=0$ \ref{a-tangent}, as $\g_0=\operatorname{Lie}T\subseteq\g_y$; so $O\times_XX^T$ has dimension $0$. An irreducible component $C$ of $|X^T|$ is the union of the finitely many locally closed subsets $C\cap|O|$, so one of them is dense, hence open, in $C$; it lies in $|O\times_XX^T|$, so $C$ is a point, and $|X^T|$ is finite. As $X^T$ is smooth \cite[Cor.~11.2, p.~172]{AM}, \cite[Cor.~8.2, p.~28]{Su}, it is the disjoint union of the $\Spec k$, $x\in X^T(k)$, and $(T_xX)_0=T_x(X^T)=0$ \ref{a-tangent}, so $\gamma_i(x)\neq0$. So the fibres $\lambda_N^{-1}(x)$ are open and closed in $X^N$ and cover it; by (ii) each is an affine space, of dimension that of its tangent space at $x$, in which $(\g/\g_x)_\beta$ is a line for $\beta\notin\Phi_x$, as $\g_\beta$ is, and is $0$ for $\beta\in\Phi_x$.
\end{proof}

Assume $\operatorname{char}k\neq2$ and $G$ adjoint. Let $\theta$ be an involution of $G$, $K=G^\theta$, and $X$ the wonderful compactification of $G/K$, assumed of minimal rank, that is $\operatorname{rk}(G/K)=\operatorname{rk}G-\operatorname{rk}K$ \cite[p.~472]{BJ}. Let $T$ be a $\theta$-stable maximal torus containing a maximal $\theta$-split torus, $\theta^*$ the induced automorphism of $M$, $P\supseteq T$ a minimal $\theta$-split parabolic subgroup, $L=P\cap\theta(P)$, with roots $\Phi_L$, and $B$ a Borel subgroup with $T\subseteq B\subseteq P$, with basis $\Delta$; put $\Delta_L=\Delta\cap\Phi_L$. The \emph{spherical roots} are the $\alpha-\theta^*\alpha$, $\alpha\in\Delta\setminus\Delta_L$.

\begin{proposition}\label{ia-prop:minrank}
For the wonderful compactification $X$ of a symmetric space of minimal rank,
\[
\Omega_X=W\cdot(\Phi^+\setminus\Phi_L^+)\ \cup\ W\cdot\{\alpha-\theta^*\alpha:\alpha\in\Delta\setminus\Delta_L\}:
\]
every pure magnet is generated by the Weyl translates of positive roots outside $L$ and of spherical roots that it contains.
\end{proposition}

This applies to $\mathrm{PGL}_{2n}/\mathrm{PSp}_{2n}$, $\mathrm{PSO}_{2n}/\mathrm{PSO}_{2n-1}$, $E_6/F_4$, and to adjoint groups:

\begin{corollary}\label{ia-cor:groupcomp}
Assume $\operatorname{char}k\neq2$, and let $X$ be the wonderful compactification of an adjoint group $H$, with maximal torus $T_H=\D(M)$, roots $\Phi$ and Weyl group $W$.
\begin{enumerate}
\item The action of $T_H\times T_H$ is mono-join-dense by $(\Phi\times0)\cup(0\times\Phi)\cup\{(\beta,\beta'):\beta'\in W\beta\}$.
\item The action of $T_H$ by conjugation is mono-join-dense by $\Phi\cup\{\beta+\beta':\beta'\in W\beta,\ \beta'\neq-\beta\}$, and every Weyl magnet $(1-w)M$ is the sum of the pure magnets $\NN(\alpha-w\alpha)$ and $\NN(w\alpha-\alpha)$, $\alpha\in\Phi$, $w\alpha\neq\alpha$.
\end{enumerate}
\end{corollary}

\begin{proof}[Proof of Proposition~\ref{ia-prop:minrank} and Corollary~\ref{ia-cor:groupcomp}]
The fixed points are the $w\cdot z$, $w\in W$, $z$ the fixed point of the closed orbit in the standard chart \cite[Lemma~2.1.1(i), p.~482]{BJ}; they lie in the closed orbit, isomorphic to $G/\theta(P)$, with $G_z=\theta(P)$ \cite[\S1.3, pp.~477--478]{BJ}; their stabilizers are smooth, since the $P$-equivariant isomorphism $R_u(P)\times Y_0\cong X_0$ of \cite[(1.3.9), p.~478]{BJ}, with $z\in Y_0$, shows that $u\mapsto u\cdot z$ is an isomorphism from $R_u(P)$ onto its image, so the Lie algebra of the stabilizer of $z$ meets $\operatorname{Lie}R_u(P)$ in $0$ and has dimension at most $\dim G-\dim R_u(P)=\dim\theta(P)$, the dimension of its reduced subgroup; and the weights of $T_zX$ are the $\beta\in\Phi^+\setminus\Phi_L^+$ and the $\alpha-\theta^*\alpha$, $\alpha\in\Delta\setminus\Delta_L$ \cite[\S1.3, p.~478]{BJ}; the list of minimal rank cases is \cite[Examples~1.4.4, pp.~480--481]{BJ}. This gives the proposition, by Theorem~\ref{ia-thm:wonderful}(i). For $G=H\times H$, $\theta$ is the exchange, $L$ is the torus and the spherical roots are the $(\alpha,-\alpha)$, $\alpha$ simple; this gives (i) of the corollary.

(ii) Theorem~\ref{ia-thm:B} applies to the diagonal torus. Its fixed locus is smooth, complete and stable under $T_H\times T_H$, so each of its connected components contains a point $w\cdot z$, and the weights of the diagonal torus on $T_xX$ are constant for $x$ in a connected component of the fixed locus. So the tangent weights are the nonzero restrictions $\beta$, $\beta'$, $\beta+\beta'$ of the elements of the set of (i). Finally $(1-w)M$ is generated by the $\alpha-w\alpha=\alpha+(-w\alpha)$, as $M=\ZZ\Phi$.
\end{proof}

\section{Hilbert schemes of points of the plane}\label{ia-ss:hilb}

Let $T=\mathbb G_m^2$ act on $\mathbb{A}^2$ by $(t_1,t_2)\cdot(a,b)=(t_1a,t_2b)$, $M=\ZZ^2$, and on $H_n=\Hilb^n(\mathbb{A}^2)$, smooth of dimension $2n$ \cite{Fo}. The Hilbert--Chow morphism $H_n\to\operatorname{Sym}^n\mathbb{A}^2$ is proper and equivariant, and $\operatorname{Sym}^n\mathbb{A}^2$ is an affine $T$-variety whose coordinate ring is positively graded with $k$ in degree $0$; so condition \textup{(Fix)} of Theorem~\ref{ia-thm:B} holds by Proposition~\ref{ia-lem:F}. The fixed points are the monomial ideals $I_\lambda$, $\lambda\vdash n$, where, with $R=k[x,y]$, $\lambda$ is the set of $(i,j)\in\NN^2$ with $x^iy^j\notin I_\lambda$, its row $i$ is the set of $(i,j)\in\lambda$, of length $b_i$, and for $s=(i,j)\in\lambda$ the arm $a(s)$ and the leg $l(s)$ are the numbers of $(i,j')\in\lambda$ with $j'>j$ and of $(i',j)\in\lambda$ with $i'>i$. For $k=\mathbb C$, the weights of $T_{I_\lambda}H_n=\operatorname{Hom}_R(I_\lambda,R/I_\lambda)$ are computed in \cite[Lemma~3.2, p.~348]{ES}.

\begin{theorem}[The poset of pure magnets of $\Hilb^n(\mathbb{A}^2)$]\label{ia-thm:hilb}
\begin{enumerate}
\item Over every field $k$, the weights of $T_{I_\lambda}H_n=\operatorname{Hom}_R(I_\lambda,R/I_\lambda)$, with multiplicities, are $(l(s)+1,-a(s))$ and $(-l(s),a(s)+1)$, $s\in\lambda$.
\item The action of $T$ on $\Hilb^n(\mathbb{A}^2)$ is mono-join-dense by
\[
\Omega_n=\{(i,-j),\ (-j,i)\ :\ i\geq1,\ j\geq0,\ i+j\leq n\},
\]
a set of $n(n+1)$ elements. A magnet is pure if and only if it is generated by the elements of $\Omega_n$ it contains, $E(N)=\mon{N\cap\Omega_n}$ for every magnet $N$, and the join-irreducible pure magnets are the $n(n+1)$ rays $\NN\omega$, $\omega\in\Omega_n$.
\end{enumerate}
\end{theorem}

\begin{proof}
(i) In the monomial bases, the graded pieces of $\operatorname{Hom}_R(I_\lambda,R/I_\lambda)$ are kernels of integer matrices; so over any field their dimensions are at least those over $\mathbb Q$, which are those over $\mathbb C$, given by \cite[Lemma~3.2, p.~348]{ES}: with $b_j$ as above, the term of indices $i\leq j$ and $s$ there corresponds to the box $s'=(i-1,s)$, with $a(s')=b_{i-1}-s-1$ and $l(s')=j-i$, and the monomial of exponents $(p,q)$ there to the weight $(-p,-q)$. Both sums are $2n$ \cite{Fo}; hence the dimensions are equal, and the weights are the same in every characteristic.

(ii) Theorem~\ref{ia-thm:B}, by (i). A box with arm $a$ and leg $l$ has hook length $a+l+1\leq n$, and every pair $(a,l)$ with $a+l+1\leq n$ occurs in some $\lambda\vdash n$: for $l=0$ in the one-row partition, and for $l\geq1$ in a partition with $r+1$ rows of length $a+1$ followed by $l$ rows of nonincreasing lengths between $1$ and $a+1$, $r\geq0$, at the box of row $r$ and column $0$; their sizes fill the intervals $[(r+1)(a+1)+l,(r+1+l)(a+1)]$, which leave no gap between consecutive $r$, as $(r+2)(a+1)+l\leq(r+1+l)(a+1)+1$ for $l\geq1$, so they cover all integers $\geq a+l+1$. By Subsection~\ref{ia-sec:mjd}, $E(N)=\mon{N\cap\Omega_n}$, the rays $\NN\omega$, $\omega\in\Omega_n$, are pure, and every pure magnet $P$ is the sum of the $\NN\omega$, $\omega\in P\cap\Omega_n$; so a nonzero pure magnet which is not such a ray is the sum of pure magnets strictly contained in it. A pure magnet $P\subsetneq\NN\omega$ does not contain $\omega$, so $P\cap\Omega_n\subseteq\{c\omega:c\geq2\}$ and the sum of these $P$ lies in $\{c\omega:c\neq1\}$; so $\NN\omega$ is join-irreducible.
\end{proof}

\section{Cotangent bundles of Grassmannians and quiver varieties}\label{ia-ss:quiver}

Let $\mathbb G_m^n$ act on $k^n$ with weights $e_1,\dots,e_n$ and let a further factor $\mathbb G_m$ scale the fibres of $X=T^*\mathrm{Gr}(r,n)$, $0<r<n$, with weight $\hbar$, so that $T=\mathbb G_m^n\times\mathbb G_m$ and $M=\ZZ^n\oplus\ZZ\hbar$. The fixed points are the coordinate subspaces $V_S$, with tangent weights $e_j-e_i$ and $e_i-e_j+\hbar$, $i\in S$, $j\notin S$. Condition \textup{(Fix)} holds: a nonempty closed stable subspace $Z$ contains, with a point $z$, the limit at $0$ of its orbit under the scaling of the fibres, so $Z$ meets the zero section, and this intersection, a nonempty closed stable subspace of the projective variety $\mathrm{Gr}(r,n)$, contains a fixed point (Proposition~\ref{ia-lem:F}, $\mathrm{Gr}(r,n)$ being proper).

\begin{theorem}[The poset of pure magnets of $T^*\mathrm{Gr}(r,n)$]\label{ia-thm:TGr}
The action on $T^*\mathrm{Gr}(r,n)$ is mono-join-dense by $\Omega=\{e_i-e_j,\ e_i-e_j+\hbar:i\neq j\}$, and $E(N)=\mon{N\cap\Omega}$ for every magnet $N$.
\end{theorem}

\begin{proof}
Theorem~\ref{ia-thm:B}, condition \textup{(Fix)} holding as above; every pair $i\neq j$ occurs as $i\in S$, $j\notin S$ for some $S$, as $0<r<n$; and $E(N)=\mon{N\cap\Omega}$ by Subsection~\ref{ia-sec:mjd}.
\end{proof}

\emph{Remark.} Let $k=\mathbb C$, let $\mathfrak M=\mathfrak M_\theta(v,w)$ be a Nakajima quiver variety \cite{Na94,Na98}, assumed smooth, with its projective morphism $\pi\colon\mathfrak M\to\mathfrak M_0$ to the affine quotient, and let $T$ be a torus acting on $\mathfrak M$ and on $\mathfrak M_0$, with $\pi$ equivariant, and containing the dilations of the representation space, so that $\mathcal O(\mathfrak M_0)$ is positively graded with $k$ in degree $0$. Then condition \textup{(Fix)} holds by Proposition~\ref{ia-lem:F}, and by Theorem~\ref{ia-thm:B} the action is mono-join-dense by the tangent weights at the fixed points.

\section{Toric varieties}\label{ia-ss:toric}

Let $X_\Sigma$ be the toric variety over $k$ of a fan $\Sigma$ in $M^\vee_{\mathbb R}$, $M=\ZZ^r$, covered by the stable open affine subschemes $U_\sigma=\Spec k[S_\sigma]$, $S_\sigma=\sigma^\vee\cap M$, $\sigma$ maximal \cite{CLS}; they form an atlas \ref{a-atlas}. Assume that every maximal cone has dimension $r$. Then $S_\sigma$ is finitely generated and $\units{S_\sigma}=0$; let $H_\sigma$ be its set of irreducible elements.

\begin{theorem}[The poset of pure magnets of toric varieties]\label{ia-thm:toric}
The action of $T$ on $X_\Sigma$ is mono-join-dense by $\Omega=\bigcup_\sigma H_\sigma$: a magnet is pure if and only if it is generated by the elements of $\Omega$ it contains, and $E(N)=\mon{N\cap\Omega}$ for every magnet $N$. For every magnet $N$, $X_\Sigma^N$ is the union of the open subschemes $U_\sigma^N$, $\sigma$ maximal, where $U_\sigma^N$ is the closed subscheme $V(\chi^h:h\in H_\sigma\setminus N)$ of $U_\sigma$.
\end{theorem}

\begin{proof}
The fixed point of $U_\sigma$ has maximal ideal $\m$ spanned by the $\chi^s$, $s\in S_\sigma\setminus\{0\}$, and $\m^2$ is spanned by the $\chi^s$ with $s$ reducible; so the $\chi^h$, $h\in H_\sigma$, generate $k[S_\sigma]$ and form a basis of $\m/\m^2$, and $U_\sigma$ is a centred chart. Apply Theorem~\ref{ia-thm:A}; $E(N)=\mon{N\cap\Omega}$ by Subsection~\ref{ia-sec:mjd}. By the proof of Theorem~\ref{ia-thm:A}, $U_\sigma^N=V(\chi^h:h\in H_\sigma\setminus N)$, and the $U_\sigma^N\to X_\Sigma^N$ are open immersions covering $X_\Sigma^N$ \ref{a-zariski}.
\end{proof}

\section{The Cox presentation}\label{ia-ss:cox}

Let $X_\Sigma$ be a toric variety without torus factors, $\Cl=\Cl(X_\Sigma)$ (which may have torsion; the results of \cite{AM}, \cite{Su} used below hold for diagonalizable groups), $G=\D(\Cl)$ acting on $\mathbb{A}^{\Sigma(1)}$ with $\deg x_\rho=[D_\rho]$, and $\widehat X=\mathbb{A}^{\Sigma(1)}\setminus Z(\Sigma)$, the union of the open sets $\widehat U_\sigma=\{x_\rho\neq0,\ \rho\notin\sigma(1)\}$, so that $X_\Sigma=\widehat X/\!\!/G$ \cite{Co}. For a cone $\sigma$ put $Z_\sigma=\sum_{\rho\notin\sigma(1)}\ZZ[D_\rho]\subseteq\Cl$; then $\Cl/Z_\sigma=\Cl(U_\sigma)$.

\begin{theorem}[The poset of pure magnets of the Cox presentation]\label{ia-thm:cox}
Let $N\subseteq\Cl$ be a magnet.
\begin{enumerate}
\item The attractor $\widehat X^N$ is the union, over the maximal cones $\sigma$ with $Z_\sigma\subseteq N$, of the pieces
\[
\{x:\ x_\rho\neq0\ (\rho\notin\sigma(1)),\ x_\rho=0\ (\rho\in\sigma(1),\ [D_\rho]\notin N)\},
\]
$E(N)=\sum_{\sigma\ \mathrm{maximal},\ Z_\sigma\subseteq N}\big(Z_\sigma+\mon{[D_\rho]:\rho\in\sigma(1),\ [D_\rho]\in N}\big)$, and the family of the $Z_\sigma$ and $Z_\sigma+\NN[D_\rho]$, $\sigma$ maximal, $\rho\in\sigma(1)$, is join-dense.
\item If $\Sigma$ is simplicial, then $E(N)=\sum_{\sigma\ \mathrm{maximal},\ Z_\sigma\subseteq N}Z_{\tau_\sigma(N)}$, where $\tau_\sigma(N)$ is the face of $\sigma$ whose rays are the $\rho\in\sigma(1)$ with $[D_\rho]\notin N$, and $\widehat X^N$ is the fixed locus of $\D(\Cl/E(N))$; every pure magnet is a subgroup: the pure magnets are $0$ and the sums of the groups $Z_\tau=\ker(\Cl\to\Cl(U_\tau))$, $\tau\in\Sigma$. If $X_\Sigma$ is smooth, $\widehat X^N=\emptyset$ for $N\neq\Cl$, and the pure magnets are $0$ and $\Cl$.
\end{enumerate}
\end{theorem}

\begin{proof}
(i) The coordinate ring of $\widehat U_\sigma$ is spanned by the monomials $x^a$, $a\in\ZZ^{\Sigma(1)}$, $a_\rho\geq0$ for $\rho\in\sigma(1)$, of degree $\sum_\rho a_\rho[D_\rho]$. If $Z_\sigma\not\subseteq N$, some unit $x_\rho^{\pm1}$, $\rho\notin\sigma(1)$, has degree not in $N$, and $\widehat U_\sigma^N=\emptyset$; if $Z_\sigma\subseteq N$, a monomial of degree not in $N$ is divisible by some $x_\rho$ with $\rho\in\sigma(1)$ and $[D_\rho]\notin N$, so $\widehat U_\sigma^N$ is the piece of $\sigma$ \ref{a-affine}. This gives the first assertion, by \ref{a-zariski} for the atlas $(\widehat U_\sigma)_{\sigma\ \mathrm{maximal}}$ \ref{a-atlas}. Let $P$ be the right-hand side of the formula for $E(N)$; $P\subseteq N$ and the pieces are the same for $P$ and $N$. If $\widehat X^L=\widehat X^N$ and $\sigma$ is maximal with $Z_\sigma\subseteq N$, the point with $x_\rho=1$ for $\rho\notin\sigma(1)$ and $x_\rho=0$ otherwise lies in the piece of a maximal $\sigma'$ with $Z_{\sigma'}\subseteq L$; then $\sigma(1)\subseteq\sigma'(1)$, so $\sigma=\sigma'$ and $Z_\sigma\subseteq L$. Adding $x_\rho=1$ for one $\rho\in\sigma(1)$ with $[D_\rho]\in N$ gives a point in the piece of a maximal $\sigma''$ with $Z_{\sigma''}\subseteq L$; if $\sigma''=\sigma$ then $[D_\rho]\in L$, and otherwise $\rho\notin\sigma''(1)$, so $[D_\rho]\in Z_{\sigma''}\subseteq L$. So $P\subseteq L$. The formula writes $E(N)$ as a sum of members of the family; conversely, if $N$ is a sum of members, each summand $Z_\sigma$ or $Z_\sigma+\NN[D_\rho]$ has $Z_\sigma\subseteq N$ and $[D_\rho]\in N$, so it lies in the term of $\sigma$ in the formula, hence $E(N)\supseteq N$ and $N=E(N)$ is pure.

(ii) If $\sigma$ is simplicial, $Z_\sigma$ has finite index, so a magnet containing it is a group, and $Z_\sigma+\sum_{\rho\in F}\ZZ[D_\rho]=Z_\tau$ for the face $\tau$ with rays $\sigma(1)\setminus F$. For $F$ the set of $\rho\in\sigma(1)$ with $[D_\rho]\in N$, this turns the term of $\sigma$ in (i) into $Z_{\tau_\sigma(N)}$; so $E(N)$ is a subgroup, and $\widehat X^N=\widehat X^{E(N)}$ is the fixed locus of $\D(\Cl/E(N))$ \ref{a-subgroup}. Conversely, every $\tau\in\Sigma$ is a face of a maximal cone $\sigma$, and $Z_\tau=Z_\sigma+\sum_{\rho\in\sigma(1)\setminus\tau(1)}\NN[D_\rho]$, as $Z_\sigma$ has finite index; so every sum of groups $Z_\tau$ is a sum of members of the join-dense family of (i), hence pure by (i). If $\sigma$ is smooth, $Z_\sigma=\Cl$; so if $X_\Sigma$ is smooth and $N\neq\Cl$, no maximal $\sigma$ has $Z_\sigma\subseteq N$, and $\widehat X^N=\emptyset$ by (i).
\end{proof}

\section{Pl\"ucker cones}\label{ia-ss:plucker}

In this section $k$ is a field or $\ZZ$. Let $X\subseteq\Lambda^d k^n$, $1\leq d\leq n$, be the affine cone over $\Gr(d,n)$, $T=\mathbb G_m^n$, with Pl\"ucker coordinates $p_I$ of degree $e_I=\sum_{i\in I}e_i$.

\begin{proposition}[The poset of pure magnets of Pl\"ucker cones]\label{ia-prop:plucker}
For every magnet $N$, $X^N=X\cap\{p_J=0:\ e_J\notin N\}$. The action is mono-join-dense by $\Omega=\{e_I:|I|=d\}$, $E(N)=\mon{e_J:\ e_J\in N}$, and the pure magnets are the $\mon{e_J:J\in\mathcal B}$, for the $2^{\binom nd}$ sets $\mathcal B$ of $d$-subsets of $\{1,\dots,n\}$, which are pairwise distinct.
\end{proposition}

\begin{proof}
The coordinate ring of $X$ is generated by the $p_I$, and a monomial in the $p_I$ of degree not in $N$ has a factor $p_J$ with $e_J\notin N$; so the ideal $J_N$ of \ref{a-affine} is generated by these $p_J$. If $e_J\in N\setminus L$, the point $e_{j_1}\wedge\dots\wedge e_{j_d}$, $J=\{j_1<\dots<j_d\}$, at which $p_J$ is $1$ and the other $p_I$ vanish, lies in $X^N(k)$ and not in $X^L(k)$. So the action is mono-join-dense by $\Omega$. A nonnegative integral combination of the $e_I$ equal to some $e_J$ has one term, by the sum of the coordinates; so $\mon{e_J:J\in\mathcal B}\cap\Omega=\{e_J:J\in\mathcal B\}$, every subset of $\Omega$ is stable, and Subsection~\ref{ia-sec:mjd} gives the rest, the $e_I$ being pairwise distinct.
\end{proof}

\begin{theorem}[Murphy's law for attractors of Pl\"ucker cones]\label{ia-thm:murphy}
Every singularity type of finite type over $\ZZ$, in the sense of \cite{Va}, appears, at a point outside the vertex, on an attractor $X\cap\{p_J=0,\ J\in\mathcal C\}$ of the torus action on the Pl\"ucker cone $X$ over $\ZZ$ of some $\Gr(3,m)$, $\mathcal C$ a set of $3$-subsets of $\{1,\dots,m\}$.
\end{theorem}

\begin{proof}
By Mn\"ev's theorem in the form \cite[Thm.~3.1, p.~576]{Va}, every singularity type of finite type over $\ZZ$ appears on an incidence scheme $I$ of points $p_1,\dots,p_m$ and lines of $\PP^2$. Each marked line contains at least three marked points and the marked points are distinct, so the lines are determined by the points, and $I$ is the locally closed subscheme of $(\PP^2)^m$ defined by: $p_1,\dots,p_4$ is the standard frame; $\det(p_a,p_b,p_c)=0$ for the triples of a set $\mathcal C$ (three points on a common marked line); and open conditions. Let $X_0\subseteq X$ be the open subscheme of the Pl\"ucker cone of $\Gr(3,m)$ where $p_{123},p_{124},p_{134},p_{234}$ are invertible and no column of a representing $3\times m$ matrix vanishes. Sending a matrix to its columns gives a smooth surjective morphism from $X_0$ to the space of configurations of $m$ points of $\PP^2$ with $p_1,\dots,p_4$ a frame, modulo $\mathrm{PGL}_3$, that is to the space of configurations with $p_1,\dots,p_4$ standard. The inverse image of $I$ is an open subscheme of $X\cap\{p_J=0,\ J\in\mathcal C\}$, which is the attractor of $N=\mon{e_J:J\notin\mathcal C}$ (Proposition~\ref{ia-prop:plucker}). So the attractor contains an open subscheme smooth and surjective over $I$. As smooth morphisms preserve singularity types, every singularity type appearing on $I$ appears on the attractor, at a point of $X_0$, hence outside the vertex.
\end{proof}

The attractors of $\Gr(d,n)$ itself are smooth \cite[Cor.~11.2, p.~172]{AM}, \cite[Cor.~8.2, p.~28]{Su}; the Pl\"ucker cone is smooth outside its vertex, so, by Theorem~\ref{ia-thm:murphy} or by the following example, the smoothness of $X$ in \cite[Cor.~11.2, p.~172]{AM} cannot be weakened to smoothness outside the vertex. For $d=2$, $n=4$ and $N=\mon{e_{12},e_{23},e_{34}}$, $X^N=\{p_{12}p_{34}=0\}\subseteq\mathbb A^3$, with coordinates $p_{12},p_{23},p_{34}$, whose singular locus is the line $\{p_{12}=p_{34}=0\}$.

\section{Deformation spaces}\label{ia-ss:deformation}

Let $B$ be a locally Noetherian scheme and $Z_n\subseteq\dots\subseteq Z_1\subseteq Z_0$ closed immersions of schemes smooth over $B$, as in \cite[Assumption~5.1]{DM}, with $Z_0=\Spec A$ affine; let $I_l\subseteq A$ be the ideal of $Z_l$, and $I_0=0$. Put $f_l=e_l+\dots+e_n\in\ZZ^n$, $t^m=t_1^{m_1}\cdots t_n^{m_n}$, and
\[
R=A[t_1,\dots,t_n]\big[I_1t^{-f_1},\dots,I_nt^{-f_n}\big]\subseteq A[t_1^{\pm1},\dots,t_n^{\pm1}],\qquad D=\Spec R ,
\]
the multi-centered deformation space of Dubouloz and the author \cite[Def.~5.2]{DM}, a multi-centered dilatation \cite{MD}; for $n=1$ it is the deformation to the normal cone \cite[Ex.~5.3]{DM}, and for $n=2$ the double deformation space of Rost, as re-interpreted in \cite[Rem.~5.4, Ex.~5.9]{DM}. With $t_i$ of degree $e_i$ and $I_lt^{-f_l}$ of degree $-f_l$, $R=\bigoplus_mR_mt^m$, $R_m\subseteq A$, is graded, so $T=\D(\ZZ^n)_A$ acts on $D$ over the base $S=\Spec A$. For $K\subseteq\{1,\dots,n\}$ the $K$-stratum is $V(t_s:s\in K)$ \cite[\S5.3]{DM}; for $K=\{1,\dots,n\}$ it is the exceptional stratum. Put $c_0(m)=0$, $c_i(m)=\max(0,-m_1,\dots,-m_i)$, and $\Omega=\{e_1,\dots,e_n,-f_1,\dots,-f_n\}$.

\begin{theorem}[The poset of pure magnets of deformation spaces]\label{ia-thm:deformation-pure}\label{ia-obs:deformation}\label{ia-prop:exceptional}
Assume that $Z_n\neq\emptyset$ and that $Z_l$ has positive codimension in $Z_{l-1}$ at every point of $Z_n$, for $1\leq l\leq n$.
\begin{enumerate}
\item For every magnet $N$, the ideal of $D^N$ is generated by the $t_i$ with $e_i\notin N$ and the $I_lt^{-f_l}$ with $-f_l\notin N$. The action is mono-join-dense by $\Omega$; the pure magnets are the $\mon E$, for the subsets $E\subseteq\Omega$ such that $-f_l\in E$ and $e_l\in E$ imply $-f_{l+1}\in E$ for $1\leq l<n$, and $N\mapsto N\cap\Omega$ is an isomorphism from the poset of pure magnets onto the poset of these subsets.
\item For every $K$, the $K$-stratum is the attractor of the pure magnet $\mon{\Omega\setminus\{e_s:s\in K\}}$, and the fixed locus $D^0$ is $Z_n$.
\item The exceptional stratum is the attractor of the free magnet $N=\mon{-f_1,\dots,-f_n}$, and its limit map $\lambda_N\colon D^N\to D^0=Z_n$ is the vector bundle $\mathbb V\big(\bigoplus_{l=1}^nC_{Z_l/Z_{l-1}}|_{Z_n}\big)$ of \cite[Thm.~5.12(ii)]{DM}, of rank the codimension of $Z_n$ in $Z_0$, $T$ acting on the summand of index $l$ with weight $-f_l$; here $C_{Z_l/Z_{l-1}}$ is the conormal module of $Z_l$ in $Z_{l-1}$.
\end{enumerate}
\end{theorem}

\begin{proof}
\emph{Graded pieces.} As an $A$-module, $R$ is spanned by the $t^a\prod_l(I_lt^{-f_l})^{b_l}$, $a,b\in\NN^n$, of degree $m$ with $m_i=a_i-c_i$, $c_i=b_1+\dots+b_i$, and with coefficient ideal $\prod_lI_l^{c_l-c_{l-1}}$. The admissible nondecreasing sequences $c$ are those with $c_i\geq-m_i$ and $c_i\geq0$, the least of which is $c(m)$; raising $c$ by one at the largest index where it is below another admissible sequence replaces a factor $I_{i+1}$ by $I_i$, or adds a factor $I_n$, so the ideal decreases. Hence $R_m=\prod_lI_l^{\,c_l(m)-c_{l-1}(m)}$ for every $m\in\ZZ^n$. With $a_l=c_l(m)-c_{l-1}(m)$ and $b=m+c(m)$, we have $a,b\in\NN^n$, $m=\sum_ib_ie_i+\sum_la_l(-f_l)$ and $R_mt^m=t^b\prod_l(I_lt^{-f_l})^{a_l}$.

\emph{Conormal modules.} The immersions $Z_l\subseteq Z_{l-1}$ are regular, being closed immersions between schemes smooth over $B$ \cite[\S5, after Assumption~5.1]{DM}; so $C_{Z_l/Z_{l-1}}|_{Z_n}=I_l/(I_{l-1}+I_nI_l)$, as $I_l^2\subseteq I_nI_l$, is locally free of rank the codimension of $Z_l$ in $Z_{l-1}$, hence nonzero, and $I_n\neq A$.

(i) If $m\notin N$, some $e_i$ with $b_i>0$ or some $-f_l$ with $a_l>0$ is not in $N$, as $N$ is a monoid; so $R_mt^m$ lies in the ideal of the statement, whose generators have degrees outside $N$, and \ref{a-affine} gives the first assertion. So $N\cap\Omega=L\cap\Omega$ implies $D^N=D^L$. Let $\omega\in(N\cap\Omega)\setminus L$. The generator of degree $\omega$ lies in the ideal of $D^L$, and the ideal of $D^N$ lies in the ideal $\mathfrak J$ generated by the generators of degree different from $\omega$. By the graded pieces, the part of degree $\omega$ of $\mathfrak J$ is $I_nt^{e_s}$ if $\omega=e_s$, which does not contain $t_s$, and $(I_{s-1}+I_nI_s)t^{-f_s}$ if $\omega=-f_s$, which does not contain $I_st^{-f_s}$. So $D^N\neq D^L$, and the action is mono-join-dense by $\Omega$. By Subsection~\ref{ia-sec:mjd}, it remains to show that the condition on $E$ is equivalent to $\mon E\cap\Omega=E$. It is necessary, as $-f_{l+1}=-f_l+e_l$. Conversely, let $\omega=\sum_ib_ie_i+\sum_la_l(-f_l)\in\Omega$, with $b_i,a_l\in\NN$, $b_i=0$ if $e_i\notin E$ and $a_l=0$ if $-f_l\notin E$; the coordinate of index $i$ of $\omega$ is $b_i-\sum_{l\leq i}a_l$. If $\omega=e_j$, then $b_j\geq1$, so $e_j\in E$. If $\omega=-f_k$, let $k_1$ be the least index with $a_{k_1}>0$; then $k_1\leq k$, $b_i\geq1$ for $k_1\leq i<k$, and the condition applied for $l=k_1,\dots,k-1$ gives $-f_k\in E$.

(ii) The set $\Omega\setminus\{e_s:s\in K\}$ satisfies the condition of (i), and by (i) the ideal of the attractor of $\mon{\Omega\setminus\{e_s:s\in K\}}$ is generated by the $t_s$, $s\in K$. The ideal of $D^0$ contains all $R_mt^m$, $m\neq0$, and its part of degree $0$ is $\sum_iI_i+\sum_lI_l=I_n$, as $R_{-e_i}=I_i$ and $R_{f_l}=A$; so $D^0=\Spec A/I_n=Z_n$.

(iii) By (ii), the exceptional stratum is $D^N=\Spec\mathcal A$, $\mathcal A=R/(t_1,\dots,t_n)R=\bigoplus_{m\in N}\mathcal A_m$, with $\mathcal A_0=A/I_n$. The component of degree $m$ of $(t_1,\dots,t_n)R$ is $\sum_sR_{m-e_s}t^m$, and $R_{-f_l}=I_l$, while $R_{-f_l-e_s}=I_s$ for $s<l$ and $R_{-f_l-e_s}=I_lI_s$ for $s\geq l$; so $\mathcal A_{-f_l}=I_l/(I_{l-1}+I_nI_l)=C_{Z_l/Z_{l-1}}|_{Z_n}$. As $R$ is generated over $A[t_1,\dots,t_n]$ by the $I_lt^{-f_l}$, the ideal $\mathcal I=\bigoplus_{m\neq0}\mathcal A_m$ is generated by the $\mathcal A_{-f_l}$, and $(\mathcal I^2)_{-f_l}=0$, since $-f_l$ is not a sum of two nonzero elements of $N$; so $\mathcal I/\mathcal I^2=\bigoplus_l\mathcal A_{-f_l}$, and the graded homomorphism $\phi\colon\operatorname{Sym}_{\mathcal A_0}\bigoplus_l\mathcal A_{-f_l}\to\mathcal A$ induced by the inclusions is surjective. The formation of $R$, $\mathcal A$ and $\phi$ commutes with localization of $A$; to show that $\phi$ is injective we cover $\Spec A$ by principal open subsets mapping into affine open subschemes of $B$, and so we may assume $B$ affine. Then $D$ is affine over $B$, and smooth over $B$, being smooth over $\mathbb A^n_B$ \cite[Prop.~5.5]{DM}; the ideal of $D^N$ given by \ref{a-affine} depends only on the grading. The proof of \cite[Thm.~12.4, pp.~179--180]{AM}, over the base $B$ and for the fine and sharp magnet $N$, shows that the homomorphism $\operatorname{Sym}_{\mathcal A_0}(\mathcal I/\mathcal I^2)\to\mathcal A$ defined by a graded section of $\mathcal I\to\mathcal I/\mathcal I^2$, here $\phi$, is an isomorphism. As $N$ is sharp, $\mathcal I$ is the ideal of $D^0=\Spec\mathcal A_0$ in $D^N$, and by \ref{a-face} $\lambda_N$ maps a point of $D^N$, a graded homomorphism $\psi\colon\mathcal A\to\Lambda[N]$ for an $A$-algebra $\Lambda$, to $\pi_{N,0}\circ\psi$, which vanishes on $\mathcal I$ and agrees with $\psi$ on $\mathcal A_0$; so $\lambda_N$ is given by the inclusion $\mathcal A_0\subseteq\mathcal A$. The ranks of the locally free modules $\mathcal A_{-f_l}$ add up to the codimension of $Z_n$ in $Z_0$.
\end{proof}

\section{The Cremona group}\label{ia-sec:cremona}

In this section $k$ is an algebraically closed field, $n\geq1$, $M=\ZZ^n$, $T=\D(M)_k=\mathbb G_m^n$, and $\mathrm{Cr}_n=\operatorname{Bir}(\PP^n_k)$. We write $x=(x_1,\dots,x_n)$ for the coordinates of $T\subseteq\mathbb A^n\subseteq\PP^n$, $x^a=x_1^{a_1}\cdots x_n^{a_n}$ for $a\in M$, and $f=(f_1,\dots,f_n)$, $f_i\in k(x)$, for an element of $\mathrm{Cr}_n(k)$. We put $g_i=f_i/x_i$, so that $f^*(x^a)=x^a\prod_ig_i^{a_i}$. Subsection~\ref{ia-ss:rays} computes the attractors of rays.

\subsection{Attractors}
For $n\geq2$ there is no structure of algebraic space, even of infinite dimension, on $\mathrm{Cr}_n(k)$ for which families correspond to morphisms \cite[Thm.~1 and the paragraph after it, p.~1174]{BF}; we use the functor of families of $\mathrm{Cr}_n$. For an integral $k$-scheme $Y$, a \emph{$Y$-family} is a $Y$-birational map $F$ of $Y\times\PP^n$ which induces an isomorphism $U\to V$ between open subschemes whose projections to $Y$ are surjective; for varieties, such as $\A(N)$ for a finitely generated magnet $N$, this is \cite[Def.~2.1, p.~1175]{BF}, and for an arbitrary magnet we use it over the integral scheme $\A(N)$. The torus $T$ acts on $\PP^n$ by $t\cdot[x_0:x_1:\dots:x_n]=[x_0:t_1x_1:\dots:t_nx_n]$, that is, through the diagonal torus of $\mathrm{PGL}_{n+1}$, and on $\mathrm{Cr}_n$ by conjugation, $t\cdot f=t\circ f\circ t^{-1}$. Definition~3.1 of \cite{AM} makes sense for functors with an action \cite[Rem.~3.3, p.~141]{AM}. We work with $k$-points: for a magnet $N$, an element $f\in\mathrm{Cr}_n(k)$ lies in $(\mathrm{Cr}_n)^N(k)$ if the family $t\mapsto t\cdot f$ over $T$ is the pull-back, along $T\to\A(N)$, of a $T$-equivariant $\A(N)$-family. This family is unique, since $\A(N)$ is integral, $\D(N^\gp)$ is a dense open subscheme of it and $T\to\D(N^\gp)$ is faithfully flat; likewise an equivariant $(\A(N)\times Y)$-family, $Y$ integral, is determined by its restriction to $\{1\}\times Y$, so $(\mathrm{Cr}_n)^N\to\mathrm{Cr}_n$ is a monomorphism on integral $k$-schemes. Composing equivariant families, as in the proof of \cite[Prop.~3.14, p.~143]{AM}, makes $(\mathrm{Cr}_n)^N(k)$ a subgroup of $\mathrm{Cr}_n(k)$, and restriction to the closed orbit $\A(\units N)$ defines the limit map $\lambda_N$, as in \ref{a-face}.

Let $\iota\colon\operatorname{Frac}k[M]\to k(x)$ be the isomorphism $\chi^m\mapsto x^{-m}$. For a magnet $N$, the ideal $I_N\subseteq k[N]$ spanned by the $\chi^m$, $m\in N\setminus\units N$, is prime, $k[N]/I_N=k[\units N]$, and $V(I_N)$ is the closed orbit of $\A(N)$. Let $\xi_N$ be its generic point, $\mathcal O_N=\iota(\mathcal O_{\A(N),\xi_N})\subseteq k(x)$, and
\[
\operatorname{res}_N\colon\mathcal O_N\to\iota\big(\operatorname{Frac}k[\units N]\big)\subseteq k(x)
\]
the residue map; on $\iota(k[N])$ it maps $x^{-m}$ to $x^{-m}$ if $m\in\units N$ and to $0$ if $m\notin\units N$.

\begin{lemma}\label{ia-lem:cremona-fixed}
Let $Z\subseteq M$ be a subgroup and $k(x^Z)\subseteq k(x)$ the subfield generated by the $x^z$, $z\in Z$. For $g\in k(x)$, let $g(s^{-1}x)$ be the image of $1\otimes g$ under the automorphism of the total ring of fractions of $k[M/Z]\otimes_kk[x^{\pm1}]$, $k[x^{\pm1}]=k[x_1^{\pm1},\dots,x_n^{\pm1}]$, induced by $\chi^\gamma\otimes x^c\mapsto\chi^{\gamma-[c]}\otimes x^c$, $[c]$ the class of $c\in M$ in $M/Z$. Then $f\in\mathrm{Cr}_n(k)$ is fixed by the subgroup scheme $\D(M/Z)$ of $T$, that is $g_i(s^{-1}x)=1\otimes g_i$ for all $i$, as $(s\cdot f)_i=x_ig_i(s^{-1}x)$, if and only if $g_i\in k(x^Z)$ for all $i$.
\end{lemma}

\begin{proof}
The $\chi^\gamma\otimes1$, $\gamma\in M/Z$, form a basis of $k[M/Z]\otimes_kk[x^{\pm1}]$ over the domain $k[x^{\pm1}]$, so $1\otimes b$ is a nonzerodivisor for $b\neq0$, and so is its image. Write $g_i=a/b$ with $a,b\in k[x^{\pm1}]$, $b\neq0$, and for $\gamma\in M/Z$ let $a_\gamma$, $b_\gamma$ be the sums of the terms $\alpha_cx^c$, $\beta_cx^c$ of $a$, $b$ with $[c]=\gamma$. The image of $1\otimes a$ is $\sum_\gamma\chi^{-\gamma}\otimes a_\gamma$; so $g_i(s^{-1}x)=1\otimes g_i$ if and only if $a_\gamma b=ab_\gamma$ for all $\gamma$. If this holds, choose $\gamma$ with $b_\gamma\neq0$ and $c\in M$ with $[c]=\gamma$; then $x^{-c}a_\gamma$ and $x^{-c}b_\gamma$ are linear combinations of the $x^z$, $z\in Z$, and $g_i=a_\gamma/b_\gamma=(x^{-c}a_\gamma)/(x^{-c}b_\gamma)\in k(x^Z)$. Conversely, an element of $k(x^Z)$ is a quotient $a/b$ of linear combinations of the $x^z$, $z\in Z$, and then $a=a_0$ and $b=b_0$.
\end{proof}

\begin{theorem}\label{ia-thm:cremona}
Let $N$ be a magnet and $f\in\mathrm{Cr}_n(k)$. Then $f\in(\mathrm{Cr}_n)^N(k)$ if and only if
\begin{enumerate}
\item $g_1,\dots,g_n\in\units{\mathcal O_N}$, and the same holds for $f^{-1}$;
\item the map $\bar f\colon x\mapsto\big(x_1\operatorname{res}_N(g_1),\dots,x_n\operatorname{res}_N(g_n)\big)$ is birational.
\end{enumerate}
In this case $\lambda_N(f)=\bar f$. If $\mathcal O_{\A(N),\xi_N}$ is normal (e.g.\ $\A(N)$ normal), the condition on $f^{-1}$ in \textup{(i)} follows from the others.
\end{theorem}

\begin{proof}
The family $t\mapsto t\cdot f$ is the rational map $F(t,x)=(t,F_t(x))$ of $T\times\PP^n$ with $F_{t,i}(x)=x_i\,h_i(t,x)$, $h_i(t,x)=g_i(t^{-1}x)$; it is equivariant for $s\cdot(t,x)=(st,sx)$. We may assume $g_i\in\iota(\operatorname{Frac}k[N])$ for all $i$. Otherwise $f$ is not fixed by the subgroup scheme $\D(M/N^\gp)$ (Lemma~\ref{ia-lem:cremona-fixed}, as $\iota(\operatorname{Frac}k[N])=k(x^{N^\gp})$), invariance being meant scheme-theoretically, which matters when $M/N^\gp$ has $p$-torsion and $k$ has characteristic $p$; so $t\mapsto t\cdot f$ does not factor through $\D(N^\gp)$, while the pull-back to $T$ of an equivariant $\A(N)$-family does; so $f\notin(\mathrm{Cr}_n)^N(k)$, and (i) fails as $\mathcal O_N\subseteq\iota(\operatorname{Frac}k[N])$. Under this assumption $F$ is a rational map of $\A(N)\times\PP^n$. Let $U$ be the largest open subscheme on which $F$ is an open immersion. It exists: on the images of two opens on which $F$ is an open immersion, the inverses are restrictions of the rational map $F^{-1}$, so they agree on the intersection of the images, $\A(N)\times\PP^n$ being separated; hence $F$ is injective on the union. It is stable under $T(k)$, as $F$ is equivariant, hence stable since $k$ is algebraically closed, and since $\A(N)\times\PP^n\to\A(N)$ is universally open, $C=\A(N)\setminus\operatorname{pr}(U)$ is closed and stable. A stable ideal of $k[N]$ is spanned by monomials, and if it is proper it contains no $\chi^u$ with $u\in\units N$, so it lies in $I_N$. Hence $C\neq\emptyset$ implies $\xi_N\in C$, and $F$ is an $\A(N)$-family if and only if the generic point $\eta$ of the fibre over $\xi_N$ lies in $U$. This holds if and only if $F$ and $F^{-1}$, the family of $f^{-1}$, are regular at $\eta$ and the fibre $F_{\xi_N}$ is birational; then $F(\eta)=\eta$.

Since the $x_i$ are invertible at $\eta$, $F$ is regular at $\eta$ with $F(\eta)=\eta$ if and only if the $h_i$ lie in $\mathcal O_\eta$ and $F_{\xi_N}$ is dominant. Let $T$ act on $\A(N)$ through $T\to\D(N^\gp)$. The automorphism $\theta(t,x)=(x^{-1}\cdot t,x)$ of $\A(N)\times T$ preserves $V(I_N)\times T$, so $\theta(\eta)=\eta$, and $h_i=h_i^0\circ\operatorname{pr}_1\circ\theta$ with $h_i^0(t)=g_i(t^{-1})$, an element of $\operatorname{Frac}k[N]$ with $\iota(h_i^0)=g_i$. The local homomorphism $\mathcal O_{\A(N),\xi_N}\to\mathcal O_\eta$ is flat, hence faithfully flat, so $h_i\in\mathcal O_\eta$ if and only if $h_i^0\in\mathcal O_{\A(N),\xi_N}$, that is, $g_i\in\mathcal O_N$. The fibre is $F_{\xi_N}(x)=(x_i\operatorname{res}(h_i))_i$; if some residue is zero it is not dominant, so the $g_i$ are units. By equivariance, $F$ over $V(I_N)$ is the orbit of its fibre at the unit of $\D(\units N)$, which is $\lambda_N(f)$ \ref{a-face}; by the formula $h_i=h_i^0\circ\operatorname{pr}_1\circ\theta$, this fibre is $x\mapsto(x_i\operatorname{res}_N(g_i))_i=\bar f$. As $T\to V(I_N)$, $s\mapsto s\cdot e$, is surjective, $\xi_N=s\cdot e$ for a point $s$ of $T$ with values in a field extension $K$ of $k(\xi_N)$, and by equivariance $(F_{\xi_N})_K=s\circ\bar f_K\circ s^{-1}$; birationality being invariant under field extension, $F_{\xi_N}$ is birational if and only if $\bar f$ is.

If $\mathcal O_{\A(N),\xi_N}$ is normal, so is $\mathcal O_\eta$. If $F$ is regular at $\eta$, $F(\eta)=\eta$ and $\bar f$ is birational, then $F$ is birational and quasi-finite at $\eta$, since $F$ lies over $\A(N)$, so the points mapping to $\eta$ lie in the fibre over $\xi_N$, where $F_{\xi_N}$ is birational and $\eta$ is the only one, so it is an open immersion near $\eta$ by Zariski's Main Theorem ($F$ is of finite presentation over $\A(N)$).
\end{proof}

For a magnet $N$, let $k[x^{-N}]=\iota(k[N])$ be the space of Laurent polynomials $\sum_{m\in N}c_mx^{-m}$, and for such an $a=\sum_mc_mx^{-m}$ put $a^0=\sum_{m\in\units N}c_mx^{-m}$.

\begin{corollary}\label{ia-cor:cremona-explicit}
Let $N$ be a magnet and $f\in\mathrm{Cr}_n(k)$. Then $f\in(\mathrm{Cr}_n)^N(k)$ if and only if
\begin{enumerate}
\item $f_i=x_ia_i/b_i$ with $a_i,b_i\in k[x^{-N}]$, $a_i^0\neq0$ and $b_i^0\neq0$, for $i=1,\dots,n$, and the same holds for $f^{-1}$;
\item the map $x\mapsto\big(x_1a_1^0/b_1^0,\dots,x_na_n^0/b_n^0\big)$ is birational.
\end{enumerate}
In this case this map is $\lambda_N(f)$, and the condition on $f^{-1}$ can be dropped when $\mathcal O_{\A(N),\xi_N}$ is normal, as in Theorem~\ref{ia-thm:cremona}. For a subgroup $Z\subseteq M$, $(\mathrm{Cr}_n)^Z(k)$ is the centralizer of the subgroup scheme $\D(M/Z)$, the set of the $f$ with $f_i/x_i\in k(x^Z)$ for all $i$; in particular $(\mathrm{Cr}_n)^0(k)=T(k)$.
\end{corollary}

\begin{proof}
The local ring $\mathcal O_{\A(N),\xi_N}$ is the localization of $k[N]$ at $I_N$, so $\mathcal O_N$ is the set of quotients $a/b$ with $a,b\in k[x^{-N}]$ and $b^0\neq0$; such a quotient is a unit if and only if moreover $a^0\neq0$, and $\operatorname{res}_N(a/b)=a^0/b^0$, since $a-a^0$ and $b-b^0$ lie in $\iota(I_N)$. Theorem~\ref{ia-thm:cremona} gives the result. For a subgroup $Z$, $\A(Z)$ is its own closed orbit and is normal, $I_Z=0$, $a^0=a$, $\mathcal O_Z=\iota(\operatorname{Frac}k[Z])=k(x^Z)$ and $\operatorname{res}_Z$ is the identity; so the conditions reduce to $g_i\in k(x^Z)$, as $g_i\neq0$. These are the $f$ fixed by $\D(M/Z)$, by Lemma~\ref{ia-lem:cremona-fixed}. For $Z=0$, $k(x^0)=k$.
\end{proof}

\subsection{\texorpdfstring{$\mathrm{Cr}_n$}{Cr\_n}}
A monomial map $\mu_w$, $w\in\mathrm{GL}_n(\ZZ)$, normalizes $T$, and conjugation by $\mu_w$ maps $(\mathrm{Cr}_n)^P(k)$ onto $(\mathrm{Cr}_n)^{w(P)}(k)$ for every magnet $P$, where $w$ acts on $M$ by the automorphism induced by $\mu_w$.

\begin{corollary}[The poset of pure magnets of $\mathrm{Cr}_n$]\label{ia-cor:cremona-pure}
Let $n\geq2$. For magnets $L,N\subseteq\ZZ^n$, $(\mathrm{Cr}_n)^L(k)\subseteq(\mathrm{Cr}_n)^N(k)$ if and only if $L\subseteq N$. In particular, if $(\mathrm{Cr}_n)^L(k)=(\mathrm{Cr}_n)^N(k)$ then $L=N$: every magnet is pure for the action of $T$ on $\mathrm{Cr}_n$, already on $k$-points, and $E(N)=N$.
\end{corollary}

\begin{proof}
If $L\subseteq N$, an $\A(L)$-family pulls back along $\A(N)\to\A(L)$, as in \ref{a-mono}. Conversely, let $(\mathrm{Cr}_n)^L(k)\subseteq(\mathrm{Cr}_n)^N(k)$ and $m\in L\setminus\{0\}$. Conjugating by a monomial map, we may assume $m=de_1$ with $d\geq1$. Let
\[
f=\big(x_1,\ x_2(1+x_1^{-d}),\ x_3,\dots,x_n\big),\qquad f^{-1}=\big(x_1,\ x_2(1+x_1^{-d})^{-1},\ x_3,\dots,x_n\big),
\]
with $g_2=1+x^{-m}$ and $g_i=1$ for $i\neq2$. Let $P$ be a magnet. If $m\in P$, then $g_2^{\pm1}$ are units of $\mathcal O_P$ with residues $1$ or $g_2^{\pm1}$, and $\bar f\in\{\mathrm{id},f\}$; so $f\in(\mathrm{Cr}_n)^P(k)$ by Theorem~\ref{ia-thm:cremona}. If $g_2\in\mathcal O_P$, then $x^{-m}=a/b$ with $a,b\in\iota(k[P])$ and $b\notin\iota(I_P)$; the polynomial $b$ has a monomial $x^{-u}$, $u\in\units P$, with nonzero coefficient, and comparing the monomial $x^{-m-u}$ in $x^{-m}b=a$ gives $m+u\in P$, so $m\in P$. Hence $f\in(\mathrm{Cr}_n)^P(k)$ if and only if $m\in P$, and $P=L,N$ gives $m\in N$.
\end{proof}

\subsection{Rays}\label{ia-ss:rays}
\begin{proposition}\label{ia-prop:cremona-ray}
Let $m\in M\setminus\{0\}$ and $u=x^{-m}$. Then $(\mathrm{Cr}_n)^{\NN m}(k)$ is the set of maps $x\mapsto x\cdot\varphi(u)=(x_1\varphi_1(u),\dots,x_n\varphi_n(u))$ with $\varphi_i\in k[u]_{(u)}$, $\varphi_i(0)\neq0$, such that $\prod_i\varphi_i(u)^{m_i}=\alpha+\beta u$ for some $\alpha,\beta\in k$; and $\lambda_{\NN m}(f)=(\varphi_1(0)x_1,\dots,\varphi_n(0)x_n)$. So $(\mathrm{Cr}_n)^{\NN m}(k)=T(k)\ltimes\ker\lambda_{\NN m}$, the kernel being the set of these maps with $\varphi_i(0)=1$ for all $i$.
\end{proposition}

\begin{proof}
Here $\A(\NN m)=\mathbb A^1$, its closed orbit is the origin, $\mathcal O_{\NN m}=k[u]_{(u)}$, and $\operatorname{res}$ is evaluation at $0$; so Theorem~\ref{ia-thm:cremona} gives $g_i=\varphi_i(u)\in\units{k[u]_{(u)}}$ and $\bar f\in T(k)$. Put $\Pi=\prod_i\varphi_i(u)^{m_i}$. Since $f^*u=u/\Pi$, $f$ maps fibres of $u$ to fibres of $u$, inducing $\bar u\colon u\mapsto u/\Pi(u)$ on the $u$-line, and acts on them by translations of $T$. If $\bar u$ is birational, so is $f$, with inverse $y\mapsto y\cdot\varphi\big(\bar u^{-1}(u(y))\big)^{-1}$. Conversely, $(\mathrm{Cr}_n)^{\NN m}(k)$ is a subgroup, so $f^{-1}$ has the same form, and the map it induces on the $u$-line is inverse to $\bar u$. As $\Pi(0)\neq0$, $\bar u$ fixes $0$, so it is a M\"obius transformation if and only if $\bar u(u)=u/(\alpha+\beta u)$ with $\alpha,\beta\in k$, that is, $\Pi=\alpha+\beta u$; then $\alpha=\Pi(0)\neq0$. The limit map $\lambda_{\NN m}$ is a homomorphism (restriction to $\A(\units{(\NN m)})$ commutes with composition) and a retraction \ref{a-face} onto $(\mathrm{Cr}_n)^0(k)=T(k)$ (Corollary~\ref{ia-cor:cremona-explicit}), as $\units{(\NN m)}=0$; this gives the decomposition.
\end{proof}

\subsection{Total magnets and valuations}
Call a magnet $N$ \emph{total} if $N\cup(-N)=M$. Then $\Gamma_N=M/\units N$ is a totally ordered group, with $[m]\geq0$ if and only if $m\in N$, and
\[
v_N\Big(\sum_ac_ax^a\Big)=\min\{[-a]:c_a\neq0\}
\]
defines a monomial valuation $v_N\colon k(x)^\times\to\Gamma_N$.

\begin{corollary}\label{ia-cor:cremona-val}
Let $N$ be a total magnet. Then $\mathcal O_N$ is the valuation ring of $v_N$, and
\[
(\mathrm{Cr}_n)^N(k)=\{f\in\mathrm{Cr}_n(k):\ v_N\circ f^*=v_N\}.
\]
For $h\in k(x)^\times$, the initial form $\operatorname{in}_N(h)=x^c\operatorname{res}_N(x^{-c}h)$, with $c\in M$ such that $v_N(x^c)=v_N(h)$, does not depend on $c$; for a Laurent polynomial $h$ it is the sum of the terms of $h$ of minimal valuation. For $f\in(\mathrm{Cr}_n)^N(k)$, $\lambda_N(f)$ is the map induced by $f$ on initial forms: $\lambda_N(f)^*(\operatorname{in}_Nh)=\operatorname{in}_N(f^*h)$ for every $h\in k(x)^\times$; in particular $\lambda_N(f)^*(x_i)=\operatorname{in}_N(f_i)$.
\end{corollary}

\begin{proof}
Let $a,b$ be Laurent polynomials with $v_N(a)\geq v_N(b)$, and $x^c$ a term of $b$ of minimal valuation. Then $x^{-c}b=b_0+b_+$ with $0\neq b_0\in\iota(k[\units N])$ and $b_+\in\iota(I_N)$, and $x^{-c}a\in\iota(k[N])$; so $a/b=x^{-c}a/(x^{-c}b)$ lies in $\mathcal O_N$. The converse inclusion is clear. Let $\kappa=\iota(\operatorname{Frac}k[\units N])$; then $v_N(\kappa^\times)=0$, and $\operatorname{res}_N$ is the identity on $\kappa$. If $v_N(x^c)=v_N(h)$, then $x^{-c}h\in\units{\mathcal O_N}$, and the other choices of $c$ are the $c+u$, $u\in\units N$, with $x^{-u}\in\kappa$; so $\operatorname{in}_N(h)\in x^c\kappa^\times$ does not depend on $c$, and $\operatorname{in}_N$ is multiplicative. For a Laurent polynomial $h$ with sum $h_0$ of its terms of minimal valuation $v_N(x^c)$, $x^{-c}h_0\in\iota(k[\units N])$ and $x^{-c}(h-h_0)\in\iota(I_N)$, so $\operatorname{in}_N(h)=h_0$.

Let $g_1,\dots,g_n\in\units{\mathcal O_N}$, so that $\bar f^*(x_i)=x_i\operatorname{res}_N(g_i)=\operatorname{in}_N(f_i)$ and $\bar f^*$ is defined on Laurent polynomials. For $h$, $h_0$, $c$ as above, $x^{-c}f^*h_0$ is a linear combination of the $x^{a-c}\prod_ig_i^{a_i}$, $x^{a-c}\in\kappa$, so it lies in $\mathcal O_N$ with residue $x^{-c}\bar f^*h_0$, while $x^{-c}f^*(h-h_0)$ has positive valuation, as $v_N(f^*x^a)=v_N(x^a)$; hence $\operatorname{res}_N(x^{-c}f^*h)=x^{-c}\bar f^*h_0$. If $\bar f$ is dominant, this residue is nonzero, so $v_N(f^*h)=v_N(h)$ and $\operatorname{in}_N(f^*h)=\bar f^*(\operatorname{in}_Nh)$; both identities are multiplicative in $h$, so they hold for every $h=p/q\in k(x)^\times$, $p,q$ Laurent polynomials. By Theorem~\ref{ia-thm:cremona} this applies to $f\in(\mathrm{Cr}_n)^N(k)$, with $\bar f=\lambda_N(f)$.

Conversely, let $v_N\circ f^*=v_N$. Then $v_N(g_i)=v_N(f^*x_i)-v_N(x_i)=0$, so $g_i\in\units{\mathcal O_N}$, and the same holds for $f^{-1}$, as $v_N\circ(f^{-1})^*=v_N$. For a Laurent polynomial $h$, $x^{-c}f^*h$ is a unit of $\mathcal O_N$, so its residue $x^{-c}\bar f^*h_0$ is nonzero and $v_N(\bar f^*h_0)=v_N(h)$. A nonzero Laurent polynomial is the sum of its parts formed by the terms of a given valuation; their images under $\bar f^*$ are nonzero, of distinct valuations, so their sum is nonzero, and $\bar f$ is dominant; likewise $\overline{f^{-1}}$. By the previous paragraph, $x_i=\operatorname{in}_N\big((f^{-1})^*f^*x_i\big)=\overline{f^{-1}}{}^*\bar f^*(x_i)$, so $\bar f\circ\overline{f^{-1}}=\mathrm{id}$, and symmetrically $\overline{f^{-1}}\circ\bar f=\mathrm{id}$; so $\bar f$ is birational, and $f\in(\mathrm{Cr}_n)^N(k)$ by Theorem~\ref{ia-thm:cremona}.
\end{proof}

\begin{theorem}\label{ia-ex:cremona-line}
Let $n=2$, $N=\{m:m_1+m_2\geq0\}$ and $L\subseteq\PP^2$ the line at infinity. Then $(\mathrm{Cr}_2)^N(k)$ is the decomposition group $\operatorname{Dec}(\PP^2,L)$ of the birational maps which restrict to a birational map of $L$, studied in \cite{BPV,HZ}, $\lambda_N(f)$ replaces each $f_i$ by the quotient of the homogeneous parts of top degree of its numerator and denominator, and, with $\operatorname{Ine}(\PP^2,L)$ the inertia group of the elements of $\operatorname{Dec}(\PP^2,L)$ restricting to the identity of $L$,
\[
\operatorname{Dec}(\PP^2,L)=(\mathrm{Cr}_2)^{\units N}(k)\ltimes\ker\lambda_N,\qquad\operatorname{Ine}(\PP^2,L)=\{x\mapsto\varphi(x_2/x_1)\,x:\varphi\in k(t)^\times\}\ltimes\ker\lambda_N,
\]
where $(\mathrm{Cr}_2)^{\units N}(k)$ is the group of the maps $x\mapsto\big(x_1\varphi_1(x_2/x_1),\,x_2\varphi_2(x_2/x_1)\big)$, $\varphi_1,\varphi_2\in k(t)^\times$, such that $t\mapsto t\varphi_2(t)/\varphi_1(t)$ is a M\"obius transformation, and $\ker\lambda_N$ is the group of the $f\in\mathrm{Cr}_2(k)$ with $f_i=x_i$ or $\deg(f_i/x_i-1)<0$ for $i=1,2$, the degree of $p/q$, $p,q\in k[x_1,x_2]\setminus\{0\}$, being $\deg p-\deg q$.
\end{theorem}

\begin{proof}
We have $v_N(x^a)=-(a_1+a_2)$, so $v_N$ is the valuation along the line at infinity $L\subseteq\PP^2$, and a birational map preserves it if and only if it restricts to a birational map of $L$; Corollary~\ref{ia-cor:cremona-val} and Theorem~\ref{ia-thm:cremona} give the first two assertions. Here $\units N=\ZZ(e_1-e_2)$, so $k(x^{\units N})=k(u)$, $u=x_2/x_1$, and by Corollary~\ref{ia-cor:cremona-explicit}, $(\mathrm{Cr}_2)^{\units N}(k)$ is the set of the $f\in\mathrm{Cr}_2(k)$ of the form $\big(x_1\varphi_1(u),x_2\varphi_2(u)\big)$, $\varphi_i\in k(t)^\times$, the maps whose components are homogeneous of degree one; as $f^*u=u\varphi_2(u)/\varphi_1(u)$, a map of this form is birational if and only if $t\mapsto t\varphi_2(t)/\varphi_1(t)$ is: $f$ maps fibres of $u$ to fibres of $u$, inducing $\bar u\colon t\mapsto t\varphi_2(t)/\varphi_1(t)$ on the $u$-line; if $\bar u$ is birational, $f$ has inverse $y\mapsto y\cdot\varphi\big(\bar u^{-1}(u(y))\big)^{-1}$; conversely, $(\mathrm{Cr}_2)^{\units N}(k)$ is a subgroup, so $f^{-1}$ has the same form and induces the inverse of $\bar u$. By Corollary~\ref{ia-cor:cremona-val}, $\mathcal O_N$ is the valuation ring of $v_N$, and $v_N(p/q)=\deg q-\deg p$; so $g\in\mathcal O_N$ has $\operatorname{res}_N(g)=1$ if and only if $g=1$ or $\deg(g-1)<0$, and such a $g$ is a unit of $\mathcal O_N$. As $\A(N)\cong\mathbb G_m\times\mathbb A^1$ is normal, Theorem~\ref{ia-thm:cremona} gives $\ker\lambda_N$. The limit map is a homomorphism (restriction to $\A(\units N)$ commutes with composition) and a retraction \ref{a-face}, and $f$ acts on $L$ as $\lambda_N(f)$, through the residue field of $v_N$. This gives the decompositions; this refines the split exact sequence $\operatorname{Ine}(\PP^2,L)\to\operatorname{Dec}(\PP^2,L)\to\mathrm{PGL}_2$ of \cite[Prop.~4.1.1, p.~68]{BPV} (stated for $k=\CC$).
\end{proof}

\begin{corollary}\label{ia-cor:cremona-ine}
$\operatorname{Ine}(\PP^2,L)$ is generated by its elements of degree $1$ and $2$.
\end{corollary}

It follows from \cite[Thm.~1.1, p.~3665]{HZ} and answers the second part of \cite[Question~4.1.2, p.~68]{BPV}.

\begin{proof}
By \cite[Thm.~1.1, p.~3665]{HZ}, $\operatorname{Dec}(\PP^2,L)$ is generated by $\operatorname{Dec}(\PP^2,L)\cap\mathrm{PGL}_3$ and one quadratic map. Write $g\in\operatorname{Ine}(\PP^2,L)$ as $g=d_r\cdots d_1$ with $d_j\in\operatorname{Dec}(\PP^2,L)$ of degree at most $2$, let $\rho\colon\operatorname{Dec}(\PP^2,L)\to\mathrm{PGL}_2$ be the action on $L$, and choose affine maps $a_j$ (these lie in $\operatorname{Dec}(\PP^2,L)$, and $\rho$ maps them onto $\mathrm{PGL}_2$) with $\rho(a_j)=\rho(d_j\cdots d_1)$ for $0<j<r$, and $a_0=a_r=\mathrm{id}$, possible as $\rho(g)=1$; then $g=(a_r^{-1}d_ra_{r-1})\cdots(a_1^{-1}d_1a_0)$, and each factor lies in $\operatorname{Ine}(\PP^2,L)$ and has the degree of $d_j$.
\end{proof}

\section{Transversality of the examples}\label{sec:transexamples}

\begin{proposition}\label{tr-prop:table}
The following table states whether the action is transversal. In \textup{(1)} the base is a field or $\ZZ$, in \textup{(4)} and \textup{(5)} it is the base $S$ of Theorem~\ref{ia-thm:GB}, in \textup{(9)} that of Proposition~\ref{tr-prop:example}, and in the other rows it is a field $k$, with the hypotheses of the cited statements.
\begin{center}
\small
\begin{tabular}{@{}l>{\raggedright\arraybackslash}p{0.74\textwidth}c@{}}
\hline
& Action & Transversal\\
\hline
\textup{(1)} & $T$ on the Pl\"ucker cone of $\Gr(d,n)$ (Proposition~\ref{ia-prop:plucker}) & yes\\
\textup{(2)} & $\D(\Cl)$ on $\widehat X$, for a simplicial fan (Theorem~\ref{ia-thm:cox}(ii)) & yes\\
\textup{(3)} & $T$ on $\mathrm{PGL}_2/\operatorname{Norm}(T)$ and on $\mathrm{SL}_2/T$, $\operatorname{char}k\neq2$ (Proposition~\ref{ia-ex:conic}) & yes\\
\textup{(4)} & $T$ on $G/B$, every irreducible component of $\Phi$ of type $A$ (Theorem~\ref{ia-thm:GB}) & yes\\
\textup{(5)} & $T$ on $G/B$, $\Phi$ with a component of type $B_n$ or $C_n$ with $n\geq3$, $F_4$ or $G_2$ (Theorem~\ref{ia-thm:GB}(ii)) & no\\
\textup{(6)} & $T\times T$ on $\operatorname{End}(k^n)$, $G=\mathrm{GL}_n$ (Theorem~\ref{ia-thm:monoid}(ii)) & yes\\
\textup{(7)} & $T\times T$ on the image of $\operatorname{End}(k^2)$ in $\operatorname{End}(\operatorname{Sym}^2k^2)$, $\operatorname{char}k=0$ (Theorem~\ref{ia-thm:monoid}(i),(ii)) & no\\
\textup{(8)} & $T$ on $\Hilb^n(\mathbb A^2)$, $n\geq2$ (Theorem~\ref{ia-thm:hilb}) & no\\
\textup{(9)} & $T$ on $\A(\mon{e_0,\dots,e_n})_S$, $n\leq2$; $n\geq3$ (Proposition~\ref{tr-prop:example}) & yes; no\\
\textup{(10)} & $T$ on $G=\mathrm{GL}_n$ by conjugation \cite[\S15, p.~45]{Su} & yes\\
\textup{(11)} & $T$ on $G$ by conjugation, $\Phi$ with a component as in \textup{(5)} & no\\
\textup{(12)} & $T$ on $G/P$, every irreducible component of $\Phi_P$ of type $A$ (Theorem~\ref{ia-thm:GP}) & yes\\
\textup{(13)} & $T$ on $G/P$, $\Phi_P$ with a component as in \textup{(5)} & no\\
\hline
\end{tabular}
\end{center}
\end{proposition}

In \textup{(1)}, \textup{(4)}, \textup{(6)}, \textup{(10)} and \textup{(12)} every attractor is obtained by attractors of $\mathbb G_m$ only, and in \textup{(2)} by fixed points only.

\begin{proof}
(1) For a $d$-subset $J$ let $f_J(m)=(d-1)\sum_im_i-d\sum_{i\in J}m_i$. Then $f_J(e_I)=d(d-1-|I\cap J|)\geq0$ for $I\neq J$, and $f_J(e_J)=-d$. Apply Lemma~\ref{tr-lem:test}(i).

(2) Every attractor is the attractor of a pure magnet, and every pure magnet is a subgroup.

(3) Every attractor is the attractor of a pure magnet; the pure magnets are subgroups and the magnets $\pm\NN\alpha=\ZZ\alpha\cap N_f$, for a homomorphism $f\colon M\to\ZZ$ with $\pm f(\alpha)>0$.

(4) The action is mono-join-dense by $\Phi$ (Theorem~\ref{ia-thm:GB}(ii)). Write the roots of each irreducible component as $\varepsilon_i-\varepsilon_j$, $i\neq j$ in a finite set of indices. Let $N$ be a magnet, $Q=N\cap\Phi$ and $\gamma=\varepsilon_a-\varepsilon_b\in\Phi\setminus Q$. Let $R$ be the set of indices $i$ of the component of $\gamma$ such that $i=a$ or there are indices $a=i_0,i_1,\dots,i_s=i$ with $\varepsilon_{i_{l-1}}-\varepsilon_{i_l}\in Q$ for all $l$. Then $b\notin R$: otherwise $\gamma$ is a sum of elements of $Q$, so $\gamma\in N$. Let $f$ be the linear form on $\QQ\Phi$ which is $v\mapsto-\sum_{i\in R}v_i$ on the component of $\gamma$ and $0$ on the other components, extended to $M\otimes\QQ$ and multiplied by a positive integer so that $f(M)\subseteq\ZZ$. For $\varepsilon_i-\varepsilon_j\in Q$, $i\in R$ implies $j\in R$; so $f(Q)\subseteq\NN$, and $f(\gamma)<0$. Apply Lemma~\ref{tr-lem:test}(i).

(5) We use the usual coordinates $\varepsilon_i$ of the root system, and, for $G_2$, simple roots $a$ (short) and $b$ (long). Let
\[
(D,\omega)=\begin{cases}
(\{\varepsilon_1+\varepsilon_2,\ \varepsilon_1-\varepsilon_2,\ \varepsilon_1+\varepsilon_3,\ \varepsilon_3\},\ \varepsilon_1)&\text{for }B_n\ (n\geq3)\text{ and }F_4,\\
(\{2\varepsilon_1,\ 2\varepsilon_2,\ \varepsilon_1+\varepsilon_3,\ \varepsilon_3-\varepsilon_2\},\ \varepsilon_1+\varepsilon_2)&\text{for }C_n\ (n\geq3),\\
(\{b,\ a+b,\ 3a+b\},\ 2a+b)&\text{for }G_2,
\end{cases}
\]
and $N=\mon D$. In each case $\omega$ is a root, $\omega\in\ZZ D$ and $2\omega\in\mon D$: $\varepsilon_1=(\varepsilon_1+\varepsilon_3)-\varepsilon_3$ and $2\varepsilon_1=(\varepsilon_1+\varepsilon_2)+(\varepsilon_1-\varepsilon_2)$; $\varepsilon_1+\varepsilon_2=(\varepsilon_1+\varepsilon_3)-(\varepsilon_3-\varepsilon_2)$ and $2(\varepsilon_1+\varepsilon_2)=2\varepsilon_1+2\varepsilon_2$; $2a+b=2(a+b)-b$ and $2(2a+b)=(a+b)+(3a+b)$. And $\omega\notin N$: in the first two cases the coefficient of $\varepsilon_3$ shows that an expression of $\omega$ as a sum of elements of $D$ uses only the first two elements, and in their sums the sum of the coefficients of $\varepsilon_1$ and $\varepsilon_2$ is even, respectively the coefficients of $\varepsilon_1$ and of $\varepsilon_2$ are even; for $G_2$, $xb+y(a+b)+z(3a+b)=2a+b$ gives $y+3z=2$ and $x+y+z=1$, so $z=0$, $y=2$, $x=-1$. As $D\subseteq Q=N\cap\Phi$ and $\omega\notin Q$, apply Lemma~\ref{tr-lem:test}(ii) with $\Omega=\Phi$.

(6) Here $M\times M=\ZZ^n\times\ZZ^n$, the action is mono-join-dense by $\Omega=\{(e_i,-e_j)\}$. For $f_{ij}(a,b)=\sum_la_l-a_i+b_j$, $f_{ij}(e_p,-e_q)=1-\delta_{pi}-\delta_{qj}$, which is $-1$ for $(p,q)=(i,j)$ and at least $0$ otherwise. Apply Lemma~\ref{tr-lem:test}(i).

(7) This monoid, denoted $\fM$ as in Section~\ref{ia-ss:monoid}, is the closed submonoid of $\operatorname{End}(V)$, $V=\operatorname{Sym}^2k^2$, image of $\operatorname{End}(k^2)$ under $a\mapsto\operatorname{Sym}^2a$ (closed, as this map is homogeneous and $\operatorname{Sym}^2a=0$ implies $a=0$), with unit group the image $G$ of $\mathrm{GL}_2$, which contains the homotheties, and $V$ is an irreducible $G$-module with weights $2e_1$, $e_1+e_2$, $2e_2$. By Theorem~\ref{ia-thm:monoid}(i),(ii), the action is mono-join-dense by the set $\Omega$ of the nine pairs $(\mu,-\nu)$ of these weights. Let $\omega=(e_1+e_2,-2e_1)$ and $N=\mon{\Omega\setminus\{\omega\}}$. Then $2\omega=(2e_1,-2e_1)+(2e_2,-2e_1)$ and $\omega=(2e_1,-2e_1)-(2e_1,-2e_2)+(e_1+e_2,-2e_2)$. And $\omega\notin N$: the sum of the coordinates of the first component is $2$ on every element of $\Omega$, so a sum of elements of $\Omega$ equal to $\omega$ has one term. Apply Lemma~\ref{tr-lem:test}(ii) with $Q=\Omega\setminus\{\omega\}$.

(8) Let $N=\mon{(0,1),(-1,1),(2,0)}$ and $\omega=(1,0)$; these four elements are in $\Omega_n$ as $n\geq2$. Then $\omega=(0,1)-(-1,1)$ and $2\omega=(2,0)$. And $\omega\notin N$: $x(0,1)+y(-1,1)+z(2,0)=(1,0)$ gives $x+y=0$, so $x=y=0$ and $2z=1$. As $Q=N\cap\Omega_n$ contains $(0,1)$, $(-1,1)$, $(2,0)$ and not $\omega$, apply Lemma~\ref{tr-lem:test}(ii).

(9) This is Proposition~\ref{tr-prop:example}.

(10), (11) Here $G$ is a split connected reductive group over a field $k$, with the split maximal torus $T$ acting by conjugation. Let $N$ and $L$ be magnets. If $G^N=G^L$, then $N\cap\Phi=L\cap\Phi$ \cite[Prop.~15.9(i), p.~48]{Su}; and $E(N)=\mon{N\cap\Phi}+\sum_w(1-w)M$, the sum over the $w\in W$ with $(1-w)M\subseteq N$ \cite[Thm.~15.13, p.~49]{Su}.

For (10), $M=\ZZ^n$ and, for a permutation $w$, the group $(1-w)M$ is generated by the roots $e_i-e_{w(i)}$, $w(i)\neq i$. So $E(N)=\mon{N\cap\Phi}$ for every magnet $N$, and the action is mono-join-dense by $\Phi$ (if $N\cap\Phi=L\cap\Phi$ then $E(N)=E(L)$, so $G^N=G^L$; the converse is \cite[Prop.~15.9(i), p.~48]{Su}). The proof of (4) applies.

For (11), let $D$, $\omega$ and $N=\mon D$ be as in (5), and assume that $G^N=G^L$ with $L=Z\cap N_{f_1}\cap\dots\cap N_{f_r}$. Then $L\cap\Phi=N\cap\Phi$ contains $D$; as in the proof of Lemma~\ref{tr-lem:test}(ii), $\omega\in L\cap\Phi$, so $\omega\in N$, a contradiction.

(12), (13) The action of $T$ on $G/P$ is mono-join-dense by $\Phi_P$ (Theorem~\ref{ia-thm:GP}(ii)), a union of irreducible components of $\Phi$. The proofs of (4) and (5) apply with $\Phi$ replaced by $\Phi_P$.
\end{proof}

\section*{Statements and Declarations}

\noindent\textbf{Competing interests.} The author has no competing interests to declare that are relevant to the content of this article.

\noindent\textbf{Funding.} No funding was received for conducting this study.

\noindent\textbf{Data availability.} No datasets were generated or analysed during the current study.

\noindent\textbf{Declaration.} This work was realized and written by the author, with the assistance of tools for editing (Claude). Lean and autoformalization were also used; the formalization of this paper is not complete, and the results are not claimed to be formalized. Algebraic magnetism was introduced in \cite{AM}, \cite{LT15}, \cite{Ob} by the author.

\end{document}